\documentclass{amsart}

\IfFileExists{lmodern.sty}{\usepackage[T1]{fontenc}\usepackage{lmodern}}{\usepackage[OT1]{fontenc}}
\usepackage[utf8]{inputenc}
\usepackage[american]{babel}
\usepackage{amsmath,amssymb,amsthm,amsfonts}
\usepackage[a4paper, margin=2.5cm]{geometry}
\usepackage{array,booktabs,adjustbox}
\usepackage{enumitem}
\usepackage{listings}
\usepackage{longtable}
\usepackage{float}
\usepackage{placeins}
\usepackage{needspace}
\usepackage{mathrsfs}
\usepackage{microtype}
\usepackage{xcolor}
\usepackage[sort,nocompress]{cite}
\usepackage[hidelinks,hypertexnames=false]{hyperref}
\usepackage{orcidlink}

\theoremstyle{plain}
\newtheorem{theorem}{Theorem}[section]
\newtheorem{lemma}[theorem]{Lemma}
\newtheorem{proposition}[theorem]{Proposition}
\newtheorem{corollary}[theorem]{Corollary}
\theoremstyle{definition}

\theoremstyle{remark}
\newtheorem{example}[theorem]{Example}
\newtheorem{remark}[theorem]{Remark}

\newenvironment{plist}
  {\begin{list}{}{\setlength{\leftmargin}{2.4em}\setlength{\labelwidth}{2.2em}%
   \setlength{\labelsep}{.4em}\setlength{\itemsep}{2pt}%
   \setlength{\topsep}{3pt}\setlength{\parsep}{0pt}}}
  {\end{list}}

\makeatletter
\g@addto@macro\normalsize{%
  \setlength{\abovedisplayskip}{3pt plus 2pt minus 1pt}%
  \setlength{\belowdisplayskip}{3pt plus 2pt minus 1pt}%
  \setlength{\abovedisplayshortskip}{0pt plus 1pt}%
  \setlength{\belowdisplayshortskip}{2pt plus 1pt minus 1pt}%
  \setlength{\jot}{2pt}%
}
\makeatother
\newcommand{\fulltablecaption}[2]{%
  \par\smallskip\refstepcounter{table}\label{#1}%
  \noindent\textbf{Table~\thetable.}\enspace #2\par\smallskip}

\makeatletter
\let\originalsetauthors\@setauthors
\def\@setauthors{\originalsetauthors
  \begin{center}\footnotesize
  \textsuperscript{a}Center for Mathematics, Computing and Cognition (CMCC), Universidade Federal do ABC (UFABC), Avenida dos Estados 5001, Santo Andr\'e, SP 09280-560, Brazil\par
  \smallskip
  \textsuperscript{b}School of Mathematics and Computer Science, Damghan University, Damghan, Iran\par
  \smallskip
  \textsuperscript{*}Corresponding author: \href{mailto:farangis.johari@ufabc.edu.br}{farangis.johari@ufabc.edu.br}\par
  \end{center}}
\makeatother

\begin{document}
\raggedbottom

\title[Nilpotent Lie algebras with minimal derived subalgebra dimension]{Structure, Capability, and Schur Multipliers of Nilpotent Lie Algebras with Minimal Derived Subalgebra Dimension}
\author[F. Johari]{Farangis Johari\textsuperscript{a,*}\,\orcidlink{0000-0002-2173-0323}}

\author[P. Niroomand]{Peyman Niroomand\textsuperscript{b}\,\orcidlink{0000-0001-6411-4574}}

\date{}

\begin{abstract}
{Let $L$ be an $n$-dimensional nilpotent Lie algebra of class $c\geq3$, with derived subalgebra $\gamma_2(L)=[L,L]$ and second center $Z_2(L)$. We consider the extremal class $\mathcal L(n,c)$ defined by $\dim\gamma_2(L)=c-1$ and its subclass $\mathcal C(n,c)$ characterized by $\dim(L/Z_2(L))=c-1$. Over an arbitrary field, we establish a structural classification of $\mathcal C(n,c)$ into four families, determined by maximal class factors and abelian direct summands. For members admitting an almost abelian ideal of maximal class, we obtain explicit presentations and enumerate their isomorphism types and capable members. Moreover, we prove that capability is equivalent to $t$-capability for every positive integer $t$ within this subclass, with $Z_t^*(L)=Z^*(L)$ for every $t\geq1$, where $Z_t^*(L)$ and $Z^*(L)$ denote the epicenter of order $t$ and the epicenter, respectively. In contrast, explicit counterexamples show that this equivalence fails in the general case. Finally, we derive exact formulas for Schur multiplier dimensions and sharp upper bounds in characteristic different from two. The theoretical results are complemented by computations in GAP over finite fields.}
\end{abstract}

\maketitle
\enlargethispage{4pt}

\section{Introduction}
The size of the derived subalgebra constrains the structure of a nilpotent Lie algebra. We investigate the extremal case in which its dimension is minimal for the prescribed nilpotency class, and relate the resulting structure to capability and the Schur multiplier.

\noindent\textbf{Notation.}
Throughout the paper, $\mathbb{F}$ is an arbitrary field, and, unless otherwise stated, all Lie algebras are finite-dimensional over $\mathbb{F}$. The bracket is alternating, including in characteristic two. We use the following notation.
\begin{itemize}[leftmargin=2em,itemsep=0pt,topsep=3pt]
\item $\gamma_{j}(L)$: the $j$th term of the lower central series of $L$, with $\gamma_{1}(L)=L$ and $\gamma_{j+1}(L)=[\gamma_{j}(L),L]$ for $j\geq1$. In particular, $\gamma_{2}(L)=[L,L]$.
\item $Z(L)$: the center of $L$; $Z_j(L)$: the $j$th term of the upper central series, with $Z_0(L)=0$ and $Z_{j+1}(L)/Z_j(L)=Z(L/Z_j(L))$ for $j\geq0$.
\item $\operatorname{cl}(L)$: the nilpotency class of $L$, so $\operatorname{cl}(L)=c$ if $\gamma_{c}(L)\ne0$ and $\gamma_{c+1}(L)=0$.
\item $\mathcal L(n,c)$: the class of $n$-dimensional nilpotent Lie algebras of class $c\geq2$ with $\dim\gamma_{2}(L)=c-1$; $\mathcal L(n,c,1)$: its subclass with one-dimensional center.
\item $\mathcal C(n,c)$: the subclass of $\mathcal L(n,c)$ with $c\geq3$ and $\dim(L/Z_2(L))=c-1$.
\item $\mathcal C_{\mathrm{aa}}(n,c)$: the members of $\mathcal C(n,c)$ containing an almost abelian ideal of maximal class $c$. An almost abelian Lie algebra is a non-abelian Lie algebra admitting an abelian ideal of codimension one \cite{AvetisyanAA}.
\item $A(r)$: the abelian Lie algebra of dimension $r\geq0$, with $A(0)=0$.
\item $H(k)$: the Heisenberg Lie algebra of dimension $2k+1$, with $k\geq1$, basis $a_1,b_1,\ldots,a_k,b_k,z$ and non-zero brackets $[a_i,b_i]=z$ for $1\leq i\leq k$.
\item $F_d$: for $d\geq3$, the standard filiform Lie algebra over $\mathbb F$ with basis $x,y_1,\ldots,y_{d-1}$ and non-zero brackets $[x,y_i]=y_{i+1}$ for $1\leq i\leq d-2$. All other brackets are zero up to alternation. We also set $F_2=A(2)$.
\item For subspaces $U,V$, $U+V$ denotes their vector space sum. For Lie algebras, $I\oplus K$ denotes the direct sum of commuting ideals with zero intersection, and $I\rtimes K$ the semidirect product with ideal $I$ and complementary subalgebra $K$.
\item $I\dotplus K$: the central product of commuting ideals $I,K$ with central intersection. Externally, it is $(I\oplus K)/\{(u,-\varphi(u)):u\in D_I\}$, where $\varphi:D_I\to D_K$ identifies the specified central subspaces.
\item $L\wedge L$: the non-abelian exterior square of $L$, the quotient of the non-abelian tensor square $L\otimes L$ by the ideal generated by the elements $u\otimes u$ with $u\in L$. Here $\otimes$ denotes the non-abelian tensor product, whereas $\otimes_{\mathbb F}$ denotes the ordinary tensor product of vector spaces.
\item $\mathcal M(L)$: the Schur multiplier of $L$, identified with the kernel of $L\wedge L\to \gamma_{2}(L)$, $u\wedge v\mapsto[u,v]$.
\item $Z^\wedge(L)$: the exterior center of $L$, namely $\{z\in L:z\wedge l=0\text{ for all }l\in L\}$.
\item $Z_t^*(L)$: the epicenter of order $t\geq1$, the smallest ideal $N$ such that $L/N$ is $t$-capable; in particular, $Z_1^*(L)=Z^*(L)=Z^\wedge(L)$.
\item For a real number $r$, $\lfloor r\rfloor$ and $\lceil r\rceil$ denote its floor and ceiling, respectively; $\binom ab$ denotes the binomial coefficient.
\end{itemize}
\noindent For subspaces $U,V\subseteq L$, $[U,V]$ denotes the linear span of their brackets. The symbols $\otimes_{\mathbb F}$, $\Lambda^jU$ and $\wedge_{\mathbb F}$ denote the ordinary tensor product, exterior power and exterior product of vector spaces over $\mathbb F$, respectively. Angle brackets denote linear spans; in particular, $\langle z\rangle=\mathbb Fz$ for a non-zero vector $z$. Iterated commutators are associated to the left. In a presentation $\langle b_1,\ldots,b_d\mid\text{relations}\rangle$, the listed vectors form a basis, and all brackets not specified by the relations or alternation are zero. A non-abelian nilpotent Lie algebra is of maximal class if its dimension is one more than its class.

\noindent\textbf{Background.}
If $L$ is a nilpotent Lie algebra of class $c\geq2$, the strict descent of the non-zero lower central terms implies $\dim\gamma_2(L)\geq c-1$. Equality forces every factor $\gamma_j(L)/\gamma_{j+1}(L)$, for $2\leq j\leq c$, to have dimension one. Lie algebras of maximal class satisfy this condition, but it also holds for Lie algebras of larger dimension. This leads to the question of how maximal class ideals determine the structure of such Lie algebras.

{The study of nilpotent Lie algebras with minimal derived dimension has a natural counterpart in the theory of finite $p$-groups. Blackburn introduced the classes of CF and ECF groups through restrictions on the factors of their lower central series \cite{BlackburnCF}. For a finite $p$-group $G$ of nilpotency class $c$, the condition $|G'|=p^{c-1}$ is the group-theoretic analogue of $\dim\gamma_2(L)=c-1$. Eick and Feichtenschlager investigated CF groups from the viewpoint of coclass theory \cite{EickFeichtenschlagerCF}, while Moravec obtained Schur multiplier bounds in the context of finite $p$-groups of prescribed coclass \cite{MoravecCoclass}. These investigations motivate the study of $\mathcal L(n,c)$ and, in particular, the structural and capability questions for its subclass $\mathcal C(n,c)$.}

Capability is particularly sensitive to central structure. The problem originated in group theory, in the study of central factor groups \cite{BFS}. A Lie algebra $L$ is called capable if $L\cong E/Z(E)$ for some Lie algebra $E$. The non-abelian tensor and exterior products introduced for Lie algebras by Ellis \cite{Ellis} give a criterion for capability: $L$ is capable if and only if $Z^\wedge(L)=0$ (see \cite{SAM,NPR}). See also \cite{Diagonal} for the relation between tensor and exterior products. A Lie algebra is called stem when $Z(L)\subseteq\gamma_2(L)$. A direct stem decomposition separates central abelian direct summands from the structural classification.

In class two, generalized Heisenberg Lie algebras provide useful descriptions of structure and capability \cite{GenHeis}. Capability and Schur multipliers in class two were studied in \cite{NJP}. The closest structural precedents for the present problem are the classification with a two-dimensional derived subalgebra over an arbitrary field \cite{Dim2} and the classification of class four Lie algebras with a three-dimensional derived subalgebra \cite{L4}. These results suggest using maximal class ideals and central products. We retain the condition $\dim\gamma_2(L)=c-1$ while allowing arbitrary $c\geq3$, and impose $\dim(L/Z_2(L))=c-1$ for our structural classification. The class three Lie algebras with derived dimension three studied in \cite{ClassThree} satisfy a different derived dimension condition. Classifications by dimension \cite{DeGraaf,CDS} and capability results in small dimension \cite{SmallCapability} provide complementary comparisons.

For each positive integer $t$, a Lie algebra $L$ is called $t$-capable if $L\cong E/Z_t(E)$ for some Lie algebra $E$. Thus capability is the case $t=1$. The connection between $t$-capability and the $t$-nilpotent multiplier has been studied for direct sums \cite{JNPDirectSum} and, in the case of derived dimension two, for nilpotent Lie algebras \cite{HigherDim2}. Here we study $t$-capability for the classified families and determine $Z_t^*(L)$ for every $t\geq1$ in the almost abelian subclass. Our multiplier formulas concern the ordinary Schur multiplier.

The Schur multiplier estimates in \cite{MultiplierBound,Bosko,MultiplierResults,MaxDerived,Multiplier2024} motivate the second part of our investigation. In particular, the maximal class and coclass estimates in \cite[Corollary~2.5 and Proposition~2.10]{MaxDerived} provide benchmarks for the four families. Our approach expresses their multiplier dimensions in terms of maximal class factors and their central quotients, using the Chevalley--Eilenberg differential and the direct sum identity \cite{FunctorsDim2,JNPDirectSum}. For the standard filiform factors these formulas give explicit values; they also yield sharper bounds for the broader families. Related coclass and maximal derived order estimates for finite $p$-groups can be found in \cite{MoravecCoclass,GroupMaxDerived}.

\noindent\textbf{Main aim.}
{The principal aim of this paper is to investigate the structural and homological properties of the classes $\mathcal L(n,c)$ and $\mathcal C(n,c)$, with particular emphasis on the role of maximal class ideals. We establish a structural classification of $\mathcal C(n,c)$ and investigate its consequences for isomorphism types, capability, $t$-capability, and Schur multipliers. Particular attention is devoted to the subclass admitting an almost abelian ideal of maximal class, identifying the structural conditions under which capability implies $t$-capability for every positive integer $t$ and determining how the maximal class factors control the dimensions of Schur multipliers. To complement the theoretical analysis, we perform computations in GAP over finite fields to examine the structural and homological invariants of the classified Lie algebras.}

\subsection{Main results}
For $c\geq3$ and $n\geq c+1$, the defining conditions give the inclusions
\[
 \mathcal C_{\mathrm{aa}}(n,c)\subseteq\mathcal C(n,c)\subseteq\mathcal L(n,c).
\]
The class $\mathcal C(n,c)$ imposes the additional condition $\dim(L/Z_2(L))=c-1$ on the members of $\mathcal L(n,c)$, while $\mathcal C_{\mathrm{aa}}(n,c)$ further requires an almost abelian ideal of maximal class $c$.

We begin with a classification in terms of maximal class Lie algebras, first for stem members and then for arbitrary members. Throughout the main results, $m=\dim Z(L)$ when $L$ is an $n$-dimensional Lie algebra. For each $c\geq3$, choose one representative $I$ of each isomorphism class of maximal class Lie algebras of dimension $c+1$. Choose elements $x,y$ that generate $I$ as a Lie algebra, and $w\in \gamma_{c-1}(I)$ such that $v=[x,w]\ne0$ and $[y,w]=0$. Thus $Z(I)=\langle v\rangle$. We call $(x,y,w,v)$ an adapted quadruple and $x,y$ adapted generators for $I$. In the following presentations the relations of $I$ are retained, and all unlisted brackets involving additional basis vectors are zero (subject to alternation).

\begin{theorem}\label{t:general-structure}
Let $L\in\mathcal C(n,c)$ be stem. Then $L$ is isomorphic to exactly one of the following representatives, where $I$ varies over the chosen maximal class representatives and $k\geq1$:
\begin{plist}
\item[(1)] $S_1(I)=I$, of dimension $c+1$.
\item[(2)] $S_2(I)=I+\langle z\rangle$, with $z$ a new basis vector and additional relation $[y,z]=v$, of dimension $c+2$. Equivalently, $S_2(I)=I\rtimes\langle z\rangle$, where $\langle z\rangle\cong A(1)$, $[x,z]=0$ and $[\gamma_2(I),z]=0$.
\item[(3)] $S_3(I,k)=I+\langle a_1,b_1,\ldots,a_k,b_k\rangle$, with additional relations $[a_j,b_j]=v$ ($1\leq j\leq k$), of dimension $c+2k+1$. Thus $S_3(I,k)\cong I\dotplus H(k)$.
\item[(4)] $S_4(I,k)=I+\langle z,a_1,b_1,\ldots,a_k,b_k\rangle$, with additional relations $[y,z]=v$ and $[a_j,b_j]=v$ ($1\leq j\leq k$), of dimension $c+2k+2$. Thus $S_4(I,k)\cong S_2(I)\dotplus H(k)$.
\end{plist}
Here the displayed sums of vector spaces are direct. In each central product the one-dimensional centers are identified. The embedded ideal $I$ satisfies $\gamma_{j}(I)=\gamma_{j}(L)$ for $j\geq2$ and $Z(I)=Z(L)$ under the corresponding identification.
\end{theorem}

Adjoining a central abelian direct summand extends the classification to arbitrary members of the class.

\begin{corollary}\label{c:general-nonstem}
Let $L\in\mathcal C(n,c)$ and $m=\dim Z(L)$. There is a stem Lie algebra $T\in\mathcal C(n-m+1,c)$ such that $L\cong T\oplus A(m-1)$. In particular, $L$ is isomorphic to exactly one of
\[
\begin{array}{ll}
 S_1(I)\oplus A(m-1) & (n=c+m),\\
 S_2(I)\oplus A(m-1) & (n=c+m+1),\\
 S_3(I,k)\oplus A(m-1) & (n=c+m+2k),\\
 S_4(I,k)\oplus A(m-1) & (n=c+m+2k+1).
\end{array}
\]
Moreover, $Z(T)=\gamma_{c}(T)=\gamma_{c}(L)$ under the internal decomposition and $Z^*(L)=Z^*(T)$.
\end{corollary}

The following proposition records the converse and confirms that the classification does not depend on auxiliary choices.

\begin{proposition}\label{p:general-converse}
The following assertions hold.
\begin{plist}
\item[(i)] Every representative in Theorem~\ref{t:general-structure} is a stem member of $\mathcal C(n,c)$ of the indicated dimension.
\item[(ii)] Every direct sum in Corollary~\ref{c:general-nonstem}, with the indicated dimension and admissible parameters, belongs to $\mathcal C(n,c)$ and has center of dimension $m$.
\item[(iii)] The isomorphism types are independent of the adapted generators and central identifications.
\item[(iv)] The representatives in each list are pairwise non-isomorphic as the type, the isomorphism class of $I$, and the admissible parameters vary.
\end{plist}
\end{proposition}

When the maximal class ideal can be chosen almost abelian, the preceding structural description becomes an explicit classification up to isomorphism.

\begin{theorem}\label{t:filiform-classification}
Let $L\in\mathcal C_{\mathrm{aa}}(n,c)$ be stem. Then:
\begin{plist}
\item[(i)] $L$ is isomorphic to exactly one of the following Lie algebras, given by their bases and non-zero brackets:
\begin{plist}
\item[(1)] $T_1(c)$, where $n=c+1$:
\[
 T_1(c)=\left\langle x,y_1,\ldots,y_c\ \middle|\ [x,y_i]=y_{i+1}\ (1\leq i\leq c-1)\right\rangle.
\]
\item[(2)] $T_2(c)$, where $n=c+2$:
\[
 T_2(c)=\left\langle x,y_1,\ldots,y_c,z\ \middle|\
 \begin{array}{l}
 [x,y_i]=y_{i+1}\ (1\leq i\leq c-1),\\
 {[y_1,z]=y_c}
 \end{array}\right\rangle.
\]
\item[(3)] $T_3(c,k)$, where $k\geq1$ and $n=c+2k+1$:
\[
 T_3(c,k)=\left\langle
 \begin{array}{l}x,y_1,\ldots,y_c,\\ a_1,b_1,\ldots,a_k,b_k\end{array}\ \middle|\
 \begin{array}{l}
 [x,y_i]=y_{i+1}\ (1\leq i\leq c-1),\\
 {[a_j,b_j]=y_c\ (1\leq j\leq k)}
 \end{array}\right\rangle.
\]
\item[(4)] $T_4(c,k)$, where $k\geq1$ and $n=c+2k+2$:
\[
 T_4(c,k)=\left\langle
 \begin{array}{l}x,y_1,\ldots,y_c,z,\\ a_1,b_1,\ldots,a_k,b_k\end{array}\ \middle|\
 \begin{array}{l}
 [x,y_i]=y_{i+1}\ (1\leq i\leq c-1),\\
 {[y_1,z]=y_c},\\
 {[a_j,b_j]=y_c\ (1\leq j\leq k)}
 \end{array}\right\rangle.
\]
\end{plist}
\item[(ii)] Conversely, each Lie algebra in (i) is a stem member of $\mathcal C_{\mathrm{aa}}(n,c)$ of the stated dimension. The Lie algebras are pairwise non-isomorphic as $c$, the type, and $k$ (when present) vary. More precisely,
\[
\begin{aligned}
 T_1(c)&=S_1(F_{c+1}),& T_2(c)&=S_2(F_{c+1}),\\
 T_3(c,k)&=S_3(F_{c+1},k),& T_4(c,k)&=S_4(F_{c+1},k).
\end{aligned}
\]
\item[(iii)] $L$ is capable if and only if $L\cong T_1(c)$ or $L\cong T_2(c)$.
\end{plist}
\end{theorem}

\Needspace{6\baselineskip}
The multiplication tables determine the central series and central factors of the stem representatives.
\begin{corollary}\label{c:invariants}
Let $T$ be a representative of Theorem~\ref{t:filiform-classification}, and put $s=\dim T$. Let $W$ be the span of the extra basis vectors (those other than $x,y_1,\ldots,y_c$), with $W=0$ in type (1). Then
\begin{plist}
\item[(i)] $\gamma_{j}(T)=\langle y_j,\ldots,y_c\rangle$ for $2\leq j\leq c$, and $\gamma_{c+1}(T)=0$.
\item[(ii)] $Z(T)=\gamma_{c}(T)=\mathbb{F} y_c$ and $T/Z(T)\cong F_c\oplus A(s-c-1)$.
\item[(iii)] $Z_i(T)=\langle y_{c-i+1},\ldots,y_c\rangle+W$ for $2\leq i\leq c-1$, and $Z_c(T)=T$.
\end{plist}
\end{corollary}

The classification of arbitrary members follows by adjoining the central abelian direct summand.
\begin{corollary}\label{c:filiform-nonstem}
Let $L\in\mathcal C_{\mathrm{aa}}(n,c)$ and put $m=\dim Z(L)$. Then:
\begin{plist}
\item[(i)] $L$ is isomorphic to a Lie algebra of the form
\[
\begin{gathered}
 T_1(c)\oplus A(m-1),\qquad T_2(c)\oplus A(m-1),\\
 T_3(c,k)\oplus A(m-1),\qquad T_4(c,k)\oplus A(m-1),\quad k\geq1,
\end{gathered}
\]
with the parameters chosen so that the dimension is $n$.
\item[(ii)] Conversely, all these direct sums belong to the indicated subclass.
\item[(iii)] These representatives are pairwise non-isomorphic as their admissible parameters vary. The first two kinds are capable and the last two are non-capable.
\end{plist}
\end{corollary}

The disjoint sets of possible dimensions of the stem representatives give explicit counting formulas.
\begin{proposition}\label{p:enumeration}
Fix $c\geq3$ and $n\geq c+1$. For the class $\mathcal C_{\mathrm{aa}}(n,c)$, the following hold.
\begin{plist}
\item[(i)] There is exactly one stem isomorphism type.
\item[(ii)] There are exactly $n-c$ isomorphism types in total, one for each center dimension $1\leq m\leq n-c$.
\item[(iii)] Among these types, $\min\{2,n-c\}$ are capable and $\max\{0,n-c-2\}$ are non-capable.
\end{plist}
\end{proposition}

For the broader class $\mathcal C(n,c)$, we obtain the sharp necessary condition $c\leq n-m\leq c+1$ for capability (Lemma~\ref{t324}). In the almost abelian subclass, the following result strengthens the capability criterion to every positive level of the upper central series.
\begin{theorem}\label{t:higher-all}
Let $L\in\mathcal C_{\mathrm{aa}}(n,c)$ and $m=\dim Z(L)$. The following are equivalent:
\begin{plist}
\item[(i)] $L$ is capable;
\item[(ii)] $L$ is $t$-capable for some positive integer $t$;
\item[(iii)] $L$ is $t$-capable for every positive integer $t$;
\item[(iv)] $L\cong T_1(c)\oplus A(m-1)$ or $L\cong T_2(c)\oplus A(m-1)$.
\end{plist}
\end{theorem}

The preceding equivalence also determines $Z_t^*(L)$ for every $t\geq1$.
\begin{corollary}\label{c:epicentre}
Let $L\in\mathcal C_{\mathrm{aa}}(n,c)$. Then, for every positive integer $t$,
\[
 Z_t^*(L)=Z^*(L)=Z^\wedge(L)=
 \begin{cases}0,&L\text{ is capable},\\ \gamma_c(L),&L\text{ is non-capable}.\end{cases}
\]
\end{corollary}
The almost abelian hypothesis in Theorem~\ref{t:higher-all} is essential: Proposition~\ref{p:all-char-counterexamples} exhibits capable Lie algebras that are not $2$-capable over every field.

We conclude the main results with formulas for the Schur multipliers in terms of the maximal class factors. In the subclass with an almost abelian ideal of maximal class, these formulas depend only on the parameters of the presentations.
\begin{theorem}\label{t:mult-main}
Let $c\geq3$ and let $I$ be a maximal class Lie algebra of dimension $c+1$. Put $M=I/Z(I)$. For the stem families of Theorem~\ref{t:general-structure}, the following formulas hold over every field:
\begin{plist}
\item[(i)] $\dim\mathcal M(S_1(I))=\dim\mathcal M(I)$.
\item[(ii)] $\dim\mathcal M(S_2(I))=\dim\mathcal M(I)+2$.
\item[(iii)] $\dim\mathcal M(S_3(I,k))=\dim\mathcal M(M)+4k+\binom{2k}{2}-1$.
\item[(iv)] $\dim\mathcal M(S_4(I,k))=\dim\mathcal M(M)+4k+1+\binom{2k+1}{2}$.
\item[(v)] If $L=T\oplus A(h)\in\mathcal C(n,c)$ with $T$ stem, $s=\dim T$ and $h=\dim Z(L)-1$, then
\[
 \dim\mathcal M(L)=\dim\mathcal M(T)+h(s-c+1)+\binom h2.
\]
\end{plist}
\end{theorem}

For the almost abelian subclass, taking the standard filiform factor gives the following explicit values.

\begin{corollary}\label{c:mult-explicit}
For the representatives of Theorem~\ref{t:filiform-classification}, over every field and for $k\geq1$ when present,
\begin{plist}
\item[(i)] $\dim\mathcal M(T_1(c))=\lfloor c/2\rfloor+1$.
\item[(ii)] $\dim\mathcal M(T_2(c))=\lfloor c/2\rfloor+3$.
\item[(iii)] $\dim\mathcal M(T_3(c,k))=\lfloor(c-1)/2\rfloor+4k+\binom{2k}{2}$.
\item[(iv)] $\dim\mathcal M(T_4(c,k))=\lfloor(c-1)/2\rfloor+4k+2+\binom{2k+1}{2}$.
\end{plist}
\end{corollary}

\par\medskip

The structural invariants, Schur multipliers, and capability properties of the explicit stem representatives are collected in Table~\ref{tab:explicit-summary}. Here $c$ is the nilpotency class and $k\geq1$ is the Heisenberg parameter. All four types have $\gamma_{c}(T)=Z(T)=\mathbb{F} y_c$ and $\dim\gamma_{2}(T)=c-1$.
\par\medskip\noindent\begin{minipage}{\linewidth}
\fulltablecaption{tab:explicit-summary}{Structural invariants, Schur multipliers, and capability of the explicit stem representatives}
{\small\setlength{\tabcolsep}{4pt}\renewcommand{\arraystretch}{1.15}
\centering\adjustbox{max width=\linewidth}{\begin{tabular}{@{}lccccccc@{}}
\toprule
Type & $\dim T$ & $\dim Z_2(T)$ & $T/Z(T)$ & $\dim\mathcal M(T)$ & $Z^*(T)$ & Capable & $t$-capable\\
\midrule
$T_1(c)$ & $c+1$ & $2$ & $F_c$ & $\lfloor c/2\rfloor+1$ & $0$ & Yes & Yes\\
$T_2(c)$ & $c+2$ & $3$ & $F_c\oplus A(1)$ & $\lfloor c/2\rfloor+3$ & $0$ & Yes & Yes\\
$T_3(c,k)$ & $c+2k+1$ & $2k+2$ & $F_c\oplus A(2k)$ & $\lfloor(c-1)/2\rfloor+4k+\binom{2k}{2}$ & $\mathbb{F} y_c$ & No & No\\
$T_4(c,k)$ & $c+2k+2$ & $2k+3$ & $F_c\oplus A(2k+1)$ & $\lfloor(c-1)/2\rfloor+4k+2+\binom{2k+1}{2}$ & $\mathbb{F} y_c$ & No & No\\
\bottomrule
\end{tabular}}\par\medskip\noindent The last column indicates whether the Lie algebra is $t$-capable for every positive integer $t$.}
\end{minipage}\par\medskip

{The organization of the paper is as follows. Section~\ref{sec:prelim} establishes the preliminary results and develops the stem reduction. Building on these results, Section~\ref{sec:structure} provides the structural classification, with particular emphasis on the central series and enumeration of the almost abelian subclass. Section~\ref{sec:capability} further investigates capability, $t$-capability, and Schur multipliers. Finally, Section~\ref{sec:computations} presents the computational results obtained using GAP, while Appendix~\ref{app:gap} contains the corresponding programs. The computational certificates for the counterexamples are included in their proof.}

\section{Preliminaries and stem reduction}\label{sec:prelim}
This section establishes the preliminary results on stem decompositions, central series, and maximal class ideals required for the structural classification. We also recall the relation between capability, exterior products, and Lie algebra homology.

\begin{lemma}[Stem decomposition]\label{c24}
Let $L$ be a finite-dimensional Lie algebra.
\begin{plist}
\item[(i)] There exist a stem ideal $T$ and a central abelian ideal $A$ such that $L=T\oplus A$. Moreover, $Z(T)=Z(L)\cap\gamma_2(L)$.
\item[(ii)] The isomorphism types of $T$ and $A$ are uniquely determined by $L$.
\item[(iii)] If $L$ is nilpotent and non-abelian, then $Z^*(L)=Z^*(T)$ under the natural inclusion of $T$ in $L$. In particular, $L$ is capable if and only if $T$ is capable.
\end{plist}
\end{lemma}
\begin{proof}
\begin{plist}
\item[(i)] Choose a vector space complement $A$ of $Z(L)\cap\gamma_2(L)$ in $Z(L)$. Since $A\cap\gamma_2(L)=0$, there is a vector space complement $T$ of $A$ in $L$ containing $\gamma_2(L)$. As $[L,T]\subseteq\gamma_2(L)\subseteq T$, the subspace $T$ is an ideal. Also, $A\subseteq Z(L)$, so $L=T\oplus A$ as Lie algebras. Consequently,
\[
\gamma_2(T)=\gamma_2(L),\qquad Z(L)=Z(T)\oplus A.
\]
The choice of $A$ and the inclusion $\gamma_2(L)\subseteq T$ give $Z(T)=Z(L)\cap\gamma_2(L)\subseteq\gamma_2(T)$. Thus $T$ is stem.
\item[(ii)] Suppose $L=T\oplus A=T'\oplus A'$, where both $T$ and $T'$ are stem and both $A$ and $A'$ are central abelian ideals. The projection $\pi:L\to T'$ restricts to a Lie algebra homomorphism on $T$. Its kernel satisfies
\[
T\cap A'\subseteq Z(T)\subseteq\gamma_2(T)=\gamma_2(L).
\]
Since $A'\cap\gamma_2(L)=0$, this restriction is injective. The stem property gives
\[
\dim A=\dim A'=\dim Z(L)-\dim(Z(L)\cap\gamma_2(L)).
\]
Hence $\dim T=\dim T'$, so $\pi|_T$ is an isomorphism. The abelian ideals $A$ and $A'$ are also isomorphic.
\item[(iii)] The exterior square of a direct sum has the natural decomposition
\[
L\wedge L\cong (T\wedge T)\oplus(A\wedge A)
\oplus\bigl((T/\gamma_2(T))\otimes_{\mathbb F} A\bigr).
\]
Here the mixed product $u\wedge a$ corresponds to $(u+\gamma_2(T))\otimes a$ for $u\in T$ and $a\in A$. Since $T$ is non-zero and nilpotent, $T/\gamma_2(T)\ne0$. If $z=t+a\in Z^*(L)$, then $z\wedge u=0$ for every $u\in T$. Its mixed component is $-(u+\gamma_2(T))\otimes a$, which forces $a=0$. The projection onto $T\wedge T$ then gives $t\in Z^*(T)$. Conversely, if $t\in Z^*(T)$, then $t\in Z(T)\subseteq\gamma_2(T)$. Thus $t\wedge T=0$ and the mixed component $t\wedge A$ vanishes. Hence $t\in Z^*(L)$. The equality of epicenters proves the assertion about capability.
\end{plist}
\end{proof}

The non-abelian assumption in (iii) cannot be omitted in general: the zero Lie algebra is capable, whereas $A(1)$ is not.

\begin{lemma}\label{l:known-class-two}
\begin{plist}
\item[(a)] A finite-dimensional nilpotent Lie algebra with one-dimensional derived subalgebra is isomorphic to $H(k)\oplus A(l)$ for some $k\geq1$ and $l\geq0$.
\item[(b)] Such a Lie algebra is capable if and only if $k=1$.
\item[(c)] A Lie algebra $L=J\dotplus K$ with $\gamma_2(J)\cap\gamma_2(K)\ne0$ is not capable.
\end{plist}
\end{lemma}
\begin{proof}
\begin{plist}
\item[(a)] This is the classification in \cite[Theorem~3.6]{NPR}. Indeed, if $\gamma_2(L)=\mathbb Fz$, nilpotency implies $[z,L]=0$. The bracket defines a non-zero alternating form on $L/Z(L)$ with values in $\mathbb Fz$. Its radical is zero by the definition of the center, so a symplectic basis has $2k$ vectors. Taking lifts of this basis and a complement to $\mathbb Fz$ in $Z(L)$ gives the stated direct sum.
\item[(b)] By \cite[Theorem~3.5]{NPR}, $H(k)$ is capable exactly when $k=1$. Since $H(k)$ is non-abelian and stem, Lemma~\ref{c24} gives the same criterion for $H(k)\oplus A(l)$.
\item[(c)] This is \cite[Proposition~2.2]{NJP}. To see the criterion directly, take a non-zero $v\in\gamma_2(J)\cap\gamma_2(K)$. As $[J,K]=0$, the exterior square identity $[a,b]\wedge u=a\wedge[b,u]-b\wedge[a,u]$ gives $v\wedge K=0$ using $v\in\gamma_2(J)$, and $v\wedge J=0$ using $v\in\gamma_2(K)$. Since $L=J+K$, we obtain $v\in Z^*(L)$, so $L$ is not capable.
\end{plist}
\end{proof}

In particular, the classification and capability of $\mathcal L(n,2)$ are already known.

The lower central series gives the following elementary characterization of minimal derived dimension.

\begin{lemma}\label{l32}\label{l33}
Let $L$ be an $n$-dimensional nilpotent Lie algebra of class $c\geq2$. Then:
\begin{plist}
\item[(i)] $\dim\gamma_2(L)\geq c-1$.
\item[(ii)] The equality $\dim\gamma_2(L)=c-1$ holds if and only if $\dim\gamma_j(L)=c-j+1$ for every $2\leq j\leq c$, that is, if and only if $L\in\mathcal L(n,c)$.
\end{plist}
\end{lemma}
\begin{proof}
There are $c-1$ non-zero successive factors $\gamma_j(L)/\gamma_{j+1}(L)$ for $2\leq j\leq c$. Equality in (i) holds precisely when each factor has dimension one.
\end{proof}

The intersection and stem criteria are established in \cite[Propositions~2.7 and~2.8]{L4} for arbitrary nilpotency class.

\begin{lemma}\label{l34}\label{l:intersection}\label{p35}\label{c37}
Let $L\in\mathcal L(n,c)$, where $c\geq2$. Then:
\begin{plist}
\item[(i)] $n\geq c+1$. If $L$ is generated by two elements, then $n=c+1$ and $L$ has maximal class.
\item[(ii)] The following intersection identity holds:
\begin{equation}\label{eq:intersection}
 \gamma_2(L)\cap Z_i(L)=\gamma_{c-i+1}(L)\qquad(0\leq i\leq c-1).
\end{equation}
\item[(iii)] $L$ is stem if and only if $Z(L)=\gamma_c(L)\cong A(1)$. Equivalently, $Z(L)\subseteq\gamma_{t+1}(L)$ for every $1\leq t\leq c-1$.
\end{plist}
\end{lemma}
\begin{proof}
For (i), a non-abelian nilpotent Lie algebra has $\dim(L/\gamma_2(L))\geq2$: otherwise $L=\langle x\rangle+\gamma_2(L)$ would imply $\gamma_2(L)\subseteq\gamma_3(L)$, a contradiction. Consequently $n=\dim(L/\gamma_2(L))+c-1\geq c+1$. If two elements generate $L$, their images span the abelianization, so its dimension is exactly two and $n=c+1$. Part (ii) is \cite[Proposition~2.7]{L4}; part (iii) also follows from (ii) at $i=1$ and the inclusions $\gamma_c(L)\subseteq\gamma_{t+1}(L)\subseteq\gamma_2(L)$ for $1\leq t\leq c-1$.
\end{proof}

We recall the standard central series identities for maximal class Lie algebras.

\begin{lemma}[\cite{Bosko,L4}]\label{l:maxclass}
Let $I$ be a Lie algebra of maximal class $c\geq2$. Then:
\begin{plist}
\item[(i)] $\dim(I/\gamma_2(I))=2$, and $\dim\gamma_j(I)=c-j+1$ for $2\leq j\leq c$.
\item[(ii)] $Z(I)=\gamma_c(I)$ and $Z_i(I)=\gamma_{c-i+1}(I)$ for $0\leq i\leq c-1$.
\item[(iii)] If $c\geq3$, then $[\gamma_{c-1}(I),\gamma_2(I)]\subseteq\gamma_{c+1}(I)=0$.
\end{plist}
\end{lemma}
Part (iii) follows from $[\gamma_i(I),\gamma_j(I)]\subseteq\gamma_{i+j}(I)$.

The following lemma describes the stem decomposition of members of $\mathcal L(n,c)$.

\begin{lemma}\label{t31}\label{t323}
Let $L$ be a non-zero finite-dimensional nilpotent Lie algebra of class $c$.
\begin{plist}
\item[(i)] If $\gamma_2(L)\cap Z(L)=\gamma_c(L)$, then $c\geq2$ and $L=T\oplus A$ for a non-abelian stem ideal $T$ and a central abelian ideal $A$. Moreover, $Z(T)=\gamma_c(T)$ and $Z^*(L)=Z^*(T)$.
\item[(ii)] In particular, if $L\in\mathcal L(n,c)$ and $m=\dim Z(L)$, then
\[
 L\cong T\oplus A(m-1),\qquad T\in\mathcal L(n-m+1,c,1).
\]
\end{plist}
\end{lemma}
\begin{proof}
For (i), if $c=1$, then $\gamma_2(L)=0$ but $\gamma_c(L)=L\ne0$, a contradiction. Thus $L$ is non-abelian. By Lemma~\ref{c24}, $L=T\oplus A$ with $T$ stem and $A$ central abelian, and $Z^*(L)=Z^*(T)$. Moreover, $Z(T)=\gamma_2(L)\cap Z(L)=\gamma_c(L)=\gamma_c(T)$. For (ii), the intersection identity \eqref{eq:intersection} gives the hypothesis of (i). Since $Z(T)=\gamma_c(T)=\gamma_c(L)$ has dimension one and $A$ is central, $\dim A=m-1$ and $\gamma_j(T)=\gamma_j(L)$ for $j\geq2$. Thus $\dim T=n-m+1$, $\operatorname{cl}(T)=c$, and $\dim Z(T)=1$, giving $T\in\mathcal L(n-m+1,c,1)$.
\end{proof}

Every member of $\mathcal L(n,c)$ contains an ideal of maximal class.

\begin{proposition}\label{c36}
Let $L$ be a Lie algebra in $\mathcal L(n,c)$ with $c\geq2$. Then $L$ has an ideal $K$ of maximal class $c$ with $\gamma_{j}(K)=\gamma_{j}(L)$ for $2\leq j\leq c$.
\end{proposition}

\begin{proof}
The bracket induces an alternating bilinear form on $L/\gamma_2(L)$ with values in the one-dimensional space $\gamma_2(L)/\gamma_3(L)$. It is well defined because $[\gamma_2(L),L]=\gamma_3(L)$. Choose $u,v\in L$ with $[u,v]\notin\gamma_3(L)$. Their images span a plane on which the form is non-degenerate. Let $W$ be the inverse image of its orthogonal complement. Then, as vector spaces,
\[
 L=\langle u,v\rangle\oplus W,\qquad [u,W],[v,W]\subseteq\gamma_3(L).
\]
Set $K=\langle u,v\rangle+\gamma_2(L)$. The independence of $u$ and $v$ modulo $\gamma_2(L)$ gives $\dim K=c+1$. Since $K$ contains $\gamma_2(L)$, we have $[K,L]\subseteq\gamma_2(L)\subseteq K$, so $K$ is an ideal.

Put $w_2=[u,v]\in\gamma_2(K)\setminus\gamma_3(L)$. The Jacobi identity gives $[w_2,W]\subseteq\gamma_4(L)$. Suppose that $w_j\in\gamma_j(K)\setminus\gamma_{j+1}(L)$ and $[w_j,W]\subseteq\gamma_{j+2}(L)$ for some $2\leq j<c$. By Lemma~\ref{l33}, $\gamma_j(L)=\langle w_j\rangle+\gamma_{j+1}(L)$, and hence $\gamma_{j+1}(L)=[w_j,L]+\gamma_{j+2}(L)$. Using the decomposition of $L$ and the induction hypothesis, we obtain
\[
 \gamma_{j+1}(L)\subseteq \langle [w_j,u],[w_j,v]\rangle+\gamma_{j+2}(L).
\]
As $\gamma_{j+1}(L)/\gamma_{j+2}(L)$ is non-zero, choose $p\in\{u,v\}$ so that $w_{j+1}=[w_j,p]\notin\gamma_{j+2}(L)$. Then $w_{j+1}\in\gamma_{j+1}(K)$, and Jacobi yields
\[
 [w_{j+1},W]\subseteq[\gamma_{j+2}(L),L]+[\gamma_j(L),\gamma_3(L)]\subseteq\gamma_{j+3}(L).
\]
This completes the induction. For each $2\leq j\leq c$, the vectors $w_j,\ldots,w_c$ are independent because their first non-zero components occur in distinct successive lower central factors. They belong to $\gamma_j(K)$ and their number equals $\dim\gamma_j(L)=c-j+1$. Hence $\gamma_j(K)=\gamma_j(L)$ and $K$ has maximal class $c$.
\end{proof}

The following proposition gives a converse to the upper central series identity for maximal class Lie algebras.

\begin{proposition}\label{p38}
Let $c\geq3$ and let $L$ be a stem Lie algebra in $\mathcal L(n,c)$ such that $Z_i(L)=\gamma_{c-i+1}(L)$ for all $1\leq i\leq c-1$. Then $L$ is of maximal class $c$.
\end{proposition}

\begin{proof}
Put $Q=L/\gamma_3(L)=L/Z_{c-2}(L)$. By the hypothesis and Lemma~\ref{l33},
\[
 Z(Q)=Z_{c-1}(L)/Z_{c-2}(L)=\gamma_2(L)/\gamma_3(L)=\gamma_2(Q)\cong A(1).
\]
By Lemma~\ref{l:known-class-two}(a), $Q\cong H(k)\oplus A(l)$; its one-dimensional center forces $l=0$. Moreover,
\[
 Q\cong\frac{L/Z_{c-3}(L)}{Z(L/Z_{c-3}(L))},
\]
where $Z_0(L)=0$ if $c=3$. Hence $Q$ is capable and Lemma~\ref{l:known-class-two}(b) gives $Q\cong H(1)$. Consequently $\dim L=3+\dim\gamma_3(L)=c+1$, as required.
\end{proof}

The next proposition describes the central quotient and determines when its non-abelian stem summand has maximal class.

\begin{proposition}\label{p39}\label{p:intrinsic}
Let $L\in\mathcal L(n,c)$, $c\geq3$, and put $m=\dim Z(L)$. Then
\[
 L/Z(L)\cong M\oplus A(n-m-r),\qquad
 M\in\mathcal L(r,c-1,1),\quad c\leq r\leq n-m,
\]
and $\dim Z_2(L)=n-r+1$. Moreover, the following conditions are equivalent:
\begin{plist}
\item[(i)] $L\in\mathcal C(n,c)$, that is, $\dim(L/Z_2(L))=c-1$.
\item[(ii)] $L/Z(L)\cong M\oplus A(n-m-c)$, where $M\in\mathcal L(c,c-1,1)$ is of maximal class.
\item[(iii)] In the stem decomposition $L=T\oplus A(m-1)$, with $s=n-m+1$, one has $T/Z(T)\cong M\oplus A(s-c-1)$, with $M$ as in (ii).
\end{plist}
In particular, if $L$ is stem and satisfies these conditions, then $m=1$ and $L/Z(L)\cong M\oplus A(n-c-1)$.
\end{proposition}

\begin{proof}
Put $Q=L/Z(L)$. By \eqref{eq:intersection}, $\gamma_2(L)\cap Z(L)=\gamma_c(L)$ has dimension one. Thus $\dim\gamma_2(Q)=c-2$ and $\operatorname{cl}(Q)=c-1$, because $\gamma_{c-1}(L)$ has dimension two and is not contained in $Z(L)$. By Lemma~\ref{t323}, $Q\cong M\oplus A(n-m-r)$ with $M\in\mathcal L(r,c-1,1)$. The dimension bound in Lemma~\ref{l34} gives $r\geq c$, and $r\leq\dim Q=n-m$ because $M$ is a direct summand. By definition, $Z(Q)=Z_2(L)/Z(L)$; on the other hand, the decomposition gives $Z(Q)\cong Z(M)\oplus A(n-m-r)$. Since $\dim Z(M)=1$, we obtain $\dim Z_2(L)=m+1+n-m-r=n-r+1$. 

Consequently $\dim(L/Z_2(L))=r-1$; this equals $c-1$ exactly when $r=c$, proving (i)$\Leftrightarrow$(ii). 

The decomposition $L=T\oplus A(m-1)$ gives $Z(L)=Z(T)\oplus A(m-1)$. Therefore the restriction of the quotient map $L\to Q$ to $T$ is surjective with kernel $Z(T)$, and hence induces $T/Z(T)\cong Q$. Since $s-c-1=n-m-c$, (ii) and (iii) are equivalent. The stem case follows by setting $m=1$.
\end{proof}

For the explicit classification, we need to recognize when a maximal class ideal is almost abelian. The next lemma gives equivalent conditions in the stem summand and its central quotient.
\begin{lemma}\label{l:aa}
Let $L\in\mathcal C(n,c)$ and write $L=T\oplus A(m-1)$ as in Lemma~\ref{t323}, with $m=\dim Z(L)$. The following conditions are equivalent:
\begin{plist}
\item[(i)] $L\in\mathcal C_{\mathrm{aa}}(n,c)$.
\item[(ii)] $L$ contains an ideal isomorphic to $F_{c+1}$.
\item[(iii)] $T/Z(T)=P\oplus R$ with $P$ of maximal class $c-1$ and $R$ abelian, and the full preimage of $P$ in $T$ is isomorphic to $F_{c+1}$ (equivalently, it is almost abelian).
\end{plist}
\end{lemma}
\begin{proof}
If $I$ is an almost abelian ideal of maximal class $c$, write $I=\mathbb F x\oplus B$ as vector spaces, where $B$ is an abelian ideal of $I$ of dimension $c$. The nilpotent operator $\operatorname{ad}x|_B$, where $\operatorname{ad}x(u)=[x,u]$, has rank $c-1$, since $\gamma_{2}(I)=[x,B]$. Its kernel has dimension one, so its Jordan form consists of a single nilpotent block over $\mathbb{F}$. Thus $I\cong F_{c+1}$. The converse is immediate, proving (i)$\Leftrightarrow$(ii).
For (ii)$\Rightarrow$(iii), let $I\cong F_{c+1}$ be an ideal in $L$. Since $\dim\gamma_{2}(I)=c-1=\dim\gamma_{2}(L)$, we have $\gamma_{2}(I)=\gamma_{2}(L)$ and $\gamma_{c}(I)=\gamma_{c}(L)$. Also $I\cap Z(L)=\gamma_{c}(L)$, because $Z(I)=\gamma_{c}(I)$. Since $A(m-1)\cap \gamma_{c}(L)=0$, the projection $L\to T$ along the central abelian summand is injective on $I$ and maps it onto an ideal $J$ of $T$ isomorphic to $I$, with $Z(T)=\gamma_{c}(T)=\gamma_{c}(J)\subseteq J$. Put $Q=T/Z(T)$ and $P=J/Z(T)$. Then $P$ has dimension $c$ and maximal class $c-1$. We have $P\cap Z(Q)=Z(P)$: the inclusion in $Z(P)$ is immediate, and the reverse follows from $Z(P)=\gamma_{c-1}(J)/\gamma_{c}(J)$ and $[\gamma_{c-1}(J),T]=[\gamma_{c-1}(T),T]=\gamma_{c}(T)$ (indeed, $\gamma_j(J)\subseteq\gamma_j(T)$ and both spaces have dimension $c-j+1$ for $2\leq j\leq c$). Passing to the quotient by $Z(T)=\gamma_c(T)$ gives $[\gamma_{c-1}(J)/Z(T),Q]=0$, so $Z(P)\subseteq Z(Q)$. Since $Z_2(L)=Z_2(T)\oplus A(m-1)$, we have $T\in\mathcal C(n-m+1,c)$ and $\dim Q/Z(Q)=c-1=\dim P/Z(P)$. Indeed, $(P+Z(Q))/Z(Q)\cong P/(P\cap Z(Q))=P/Z(P)$ has dimension $c-1=\dim Q/Z(Q)$. Thus $Q=P+Z(Q)$. Taking a vector space complement to $Z(P)$ in $Z(Q)$ gives a central abelian direct summand complementary to $P$. The full preimage of $P=J/Z(T)$ in $T$ is precisely $J$, since $Z(T)\subseteq J$. Thus (iii) holds.
For (iii)$\Rightarrow$(ii), let $Q=P\oplus R$, where $P$ has maximal class $c-1$, and let $J,U$ be the full preimages of $P,R$ in $T$. Since $\dim\gamma_2(P)=c-2=\dim\gamma_2(Q)$, the summand $R$ is abelian. Hence $T=J+U$, $[J,U]\subseteq Z(T)$ and $\gamma_2(U)\subseteq Z(T)$. It follows that $\gamma_2(T)=\gamma_2(J)+Z(T)$, and Jacobi gives $[\gamma_2(J),U]=0$. Consequently
\[
 \gamma_3(T)=[\gamma_2(J)+Z(T),J+U]=\gamma_3(J).
\]
If $\gamma_j(T)=\gamma_j(J)$ for some $j\geq3$, then, since $[\gamma_2(J),U]=0$,
\[
 \gamma_{j+1}(T)=[\gamma_j(J),J+U]=[\gamma_j(J),J]=\gamma_{j+1}(J).
\]
Thus $\gamma_j(T)=\gamma_j(J)$ for all $j\geq3$ by induction. Since $c\geq3$, $\gamma_c(J)=\gamma_c(T)\ne0$; thus $J$ has class $c$ and dimension $c+1$. By the Jordan block argument above, $J$ is almost abelian if and only if $J\cong F_{c+1}$. As $J$ is an ideal of $T$, it is also an ideal of $L$. This proves (ii) and the parenthetical equivalence in (iii).

\end{proof}

\begin{remark}\label{r:non-aa}
The extra almost abelian condition cannot in general be dropped. Consider the Lie algebra
\[
 L=\left\langle x,y_1,y_2,y_3,y_4\ \middle|\ [x,y_i]=y_{i+1}\ (1\leq i\leq3),\ [y_1,y_2]=y_4\right\rangle.
\]
These relations define a Lie algebra: the span of the $y_i$ is a Lie algebra with its sole non-zero basis bracket $[y_1,y_2]=y_4$, and the shift $y_i\mapsto y_{i+1}$ for $i<4$, $y_4\mapsto0$, is a derivation. Its semidirect extension by $x$ therefore satisfies Jacobi. The defining brackets give $\gamma_j(L)=\langle y_j,\ldots,y_4\rangle$ for $2\leq j\leq4$, $\gamma_5(L)=0$, $Z(L)=\mathbb F y_4$ and $Z_2(L)=\langle y_3,y_4\rangle$. Indeed, commuting with $x$ forces the coefficients of $y_1,y_2,y_3$ of a central element to vanish, and commuting with $y_1$ then forces its coefficient of $x$ to vanish. Modulo $\mathbb F y_4$, the remaining brackets are those of $F_4$, whose center is spanned by the image of $y_3$. Thus $L$ has class four and $L/Z(L)\cong F_4$. An abelian ideal of codimension one would contain $\gamma_{2}(L)$ and an element $ax+by_1+v$, with $(a,b)\ne(0,0)$ and $v\in \gamma_{2}(L)$. Its bracket with $y_2$ is $ay_3+by_4\ne0$, a contradiction. Thus this Lie algebra belongs to $\mathcal C(5,4)$ but not to $\mathcal C_{\mathrm{aa}}(5,4)$.
\end{remark}

The epicenter of order $t$ was studied by Salemkar and Riyahi \cite{SalemkarRiyahi}; see also \cite[Section~4]{JNPDirectSum}. The following lemma gives a free presentation criterion and its consequences.

\begin{lemma}\label{lem:higher-free}
Let $L=\mathfrak f/R$ be a free presentation, with $\mathfrak f$ freely generated by $x_1,\ldots,x_d$. Put $R_0=R$, $R_{i+1}=[R_i,\mathfrak f]$, and let $\pi_t:E_t=\mathfrak f/R_t\to L$ be the natural epimorphism, where $t\geq1$. Then:
\begin{plist}
\item[(i)]
\begin{equation}\label{eq:epicenter-free}
Z_t^*(L)=\pi_t(Z_t(E_t)).
\end{equation}
\item[(ii)] For $a\in\mathfrak f$, one has $a+R\in Z_t^*(L)$ if and only if $[a,x_{i_1},\ldots,x_{i_t}]\in R_t$ for all $1\leq i_1,\ldots,i_t\leq d$.
\item[(iii)] If $L$ is $t$-capable, then $L/Z(L)$ is $(t+1)$-capable and $Z_{t+1}^*(L)\subseteq Z(L)$.
\end{plist}
\end{lemma}
\begin{proof}
\begin{plist}
\item[(i)] Since $R/R_t\subseteq Z_t(E_t)$, the quotient of $L$ by $\pi_t(Z_t(E_t))$ is $E_t/Z_t(E_t)$, which is $t$-capable. Conversely, suppose $L/N\cong H/Z_t(H)$. Freeness gives a lift $\varphi:\mathfrak f\to H$ of the quotient map, with $\varphi(R)\subseteq Z_t(H)$ and $H=\varphi(\mathfrak f)+Z_t(H)$. Inductively $\varphi(R_i)\subseteq Z_{t-i}(H)$ for $0\leq i\leq t$, so $\varphi$ factors through $E_t$. If $u\in Z_t(E_t)$, its image has zero $(t+1)$-fold left-normed brackets with elements of $\varphi(\mathfrak f)$. Write each $h_i\in H$ as $h_i=\varphi(f_i)+z_i$, where $f_i\in\mathfrak f$ and $z_i\in Z_t(H)$. Expand $[\bar\varphi(u),h_1,\ldots,h_t]$ by multilinearity. The term involving only $\varphi(f_i)$ vanishes. In any other term, let $r$ be the position of the first $z_r$. The bracket preceding $z_r$ lies in $\gamma_r(H)$. By the standard inclusion $[Z_j(H),\gamma_k(H)]\subseteq Z_{j-k}(H)$, which follows from Jacobi, the bracket with $z_r$ lies in $Z_{t-r}(H)$. The remaining $t-r$ brackets therefore vanish. Hence $\bar\varphi(u)\in Z_t(H)$ and $\pi_t(u)\in N$. Thus $\pi_t(Z_t(E_t))\subseteq N$ for every ideal $N$ such that $L/N$ is $t$-capable. This proves the minimality and the formula.
\item[(ii)] By (i) and $R/R_t\subseteq Z_t(E_t)$, membership is equivalent to $a+R_t\in Z_t(E_t)$. In any Lie algebra generated by a set $X$, an element commuting with $X$ is central, by Jacobi. Induction on $t$ now gives the assertion: the stated brackets vanish exactly when $[a+R_t,x_i+R_t]\in Z_{t-1}(E_t)$ for every $i$, equivalently when the image of $a+R_t$ is central modulo $Z_{t-1}(E_t)$.
\item[(iii)] Write $L\cong H/Z_t(H)$. The upper central series and the third isomorphism theorem give
\[
L/Z(L)\cong (H/Z_t(H))/(Z_{t+1}(H)/Z_t(H))\cong H/Z_{t+1}(H).
\]
The inclusion follows from the minimality of the epicenter of order $t+1$.
\end{plist}
\end{proof}
In particular, $Z_1^*(L)=Z^*(L)=Z^\wedge(L)$, and $Z_s^*(L)\subseteq Z_t^*(L)$ for $1\leq s\leq t$, since $H/Z_t(H)\cong (H/Z_{t-s}(H))/Z_s(H/Z_{t-s}(H))$, so $t$-capability implies $s$-capability.

\subsection{Schur multipliers and Lie algebra homology}
The homology and cohomology of Lie algebras can be computed using the complex introduced by Chevalley and Eilenberg \cite{ChevalleyEilenberg}; see also \cite[Section~7.7]{Weibel}. This approach has been used to determine the Betti numbers of several families of nilpotent Lie algebras. Armstrong and Sigg \cite{ArmstrongSigg} studied nilpotent Lie algebras containing an abelian ideal of codimension one, whereas Nikolayevsky and Tsartsaflis \cite{NikolayevskyTsartsaflis} investigated Lie algebras of maximal class in characteristic two. Further applications can be found in \cite{FialowskiMillionschikov,LampretVavpetic}. Since the Schur multiplier is naturally isomorphic to the second homology of a Lie algebra (see also \cite{Ellis,Multiplier2024}), this approach is useful for computing the multipliers of the families considered here.

Let $L$ be an $n$-dimensional Lie algebra over an arbitrary field $\mathbb{F}$ with ordered basis $\mathcal B=\{e_1,\ldots,e_n\}$. For each non-negative integer $q$, let $\Lambda^q L$ denote the $q$th exterior power of the underlying vector space, with $\Lambda^0 L=\mathbb{F}$ and $\Lambda^1 L=L$. Explicitly, the exterior algebra is the quotient of the tensor algebra $\bigoplus_{q\geq0}L^{\otimes_{\mathbb F}q}$ by the two-sided ideal generated by $u\otimes_{\mathbb F}u$ for $u\in L$; its degree-$q$ component is $\Lambda^qL$. Its product $\wedge_{\mathbb F}$ is multilinear, satisfies $u\wedge_{\mathbb F}u=0$ and $u\wedge_{\mathbb F}v=-v\wedge_{\mathbb F}u$, and is distinct from the non-abelian exterior product of Lie algebras. The ordered exterior basis is
\[
 \mathcal B_q=\{e_{i_1}\wedge_{\mathbb F}\cdots\wedge_{\mathbb F}e_{i_q}:1\le i_1<\cdots<i_q\le n\},
\]
so $\dim\Lambda^qL=\binom nq$. In particular, the dimensions in degrees two and three are $\binom n2$ and $\binom n3$, respectively. Regarding $\mathbb{F}$ as a trivial $L$-module, the Chevalley--Eilenberg chain complex is
\[
 \cdots\xrightarrow{d_4^L}\Lambda^3L\xrightarrow{d_3^L}\Lambda^2L
 \xrightarrow{d_2^L}L\xrightarrow{d_1^L}\mathbb{F}\longrightarrow0,
\]
where $d_1^L=0$ and, with our sign convention, for $q\geq2$,
\begin{align*}
 &d_q^L(x_1\wedge_{\mathbb{F}}\cdots\wedge_{\mathbb{F}}x_q)\\
 &\quad=\sum_{1\leq i<j\leq q}(-1)^{i+j+1}[x_i,x_j]\wedge_{\mathbb{F}}
 x_1\wedge_{\mathbb{F}}\cdots\wedge_{\mathbb{F}}\widehat{x_i}
 \wedge_{\mathbb{F}}\cdots\wedge_{\mathbb{F}}\widehat{x_j}
 \wedge_{\mathbb{F}}\cdots\wedge_{\mathbb{F}}x_q.
\end{align*}
Here $\widehat{x_i}$ indicates omission of $x_i$. The displayed alternating multilinear expression induces a linear map $d_q^L:\Lambda^qL\to\Lambda^{q-1}L$. The Jacobi identity gives $d_{q-1}^L d_q^L=0$ for $q\ge2$. In particular, the maps $d_2^L:\Lambda^2L\to L$ and $d_3^L:\Lambda^3L\to\Lambda^2L$ satisfy
\begin{align*}
 d_2^L(x\wedge_{\mathbb{F}}y)&=[x,y],\\
 d_3^L(x\wedge_{\mathbb{F}}y\wedge_{\mathbb{F}}z)&=[x,y]\wedge_{\mathbb{F}}z-[x,z]\wedge_{\mathbb{F}}y+[y,z]\wedge_{\mathbb{F}}x.
\end{align*}
The homology is $H_q(L,\mathbb F)=\ker d_q^L/\operatorname{im}d_{q+1}^L$ (with $d_0^L=0$). The superscript specifies the Lie algebra and is omitted when there is no ambiguity.

The ordinary and non-abelian exterior squares are related as follows. In the latter, the generators $u\wedge v$ are bilinear and alternating, with the relations
\[
 [u,v]\wedge w-[u,w]\wedge v+[v,w]\wedge u=0,
 \qquad [u\wedge v,a\wedge b]=[u,v]\wedge[a,b].
\]
See \cite{Ellis}. Consequently, as vector spaces,
\begin{equation}\label{eq:exterior-ce}
 L\wedge L\cong\Lambda^2L/\operatorname{im}d_3^L.
\end{equation}
Indeed, the Jacobi relations are precisely the images of the decomposable triples under $d_3^L$. On the quotient the bracket of two classes $\bar\omega,\bar\eta$ is the class of $d_2^L(\omega)\wedge_{\mathbb F}d_2^L(\eta)$. This is well defined since $d_2^Ld_3^L=0$, and its Jacobi identity is the displayed relation applied to the three images under $d_2^L$. Thus the quotient satisfies the defining relations of the non-abelian exterior square and the natural maps in both directions are inverse on the generators. Under this identification, the commutator map $L\wedge L\to\gamma_2(L)$ is induced by $d_2^L$.

\begin{lemma}\label{l:ce-multiplier}
Let $L$ and $K$ be finite-dimensional Lie algebras over an arbitrary field $\mathbb{F}$, and put $n=\dim L$. Then the following hold.
\begin{plist}
\item[(i)] $\operatorname{im}d_2^L=\gamma_2(L)$ and $\operatorname{im}d_3^L\subseteq\ker d_2^L$. Moreover, $\mathcal M(L)\cong H_2(L,\mathbb{F})\cong\ker d_2^L/\operatorname{im}d_3^L$.
\item[(ii)]
\begin{equation}\label{eq:ce-rank}
 \dim\mathcal M(L)=\binom n2-\dim\gamma_2(L)-\operatorname{rank}d_3^L.
\end{equation}
\item[(iii)]
\[
 \mathcal M(L\oplus K)\cong\mathcal M(L)\oplus\mathcal M(K)\oplus
 \left(\frac{L}{\gamma_2(L)}\otimes_{\mathbb{F}}\frac{K}{\gamma_2(K)}\right).
\]
In particular, for an abelian Lie algebra $A(h)$ of dimension $h$,
\begin{equation}\label{eq:mult-direct}
 \dim\mathcal M(L\oplus A(h))=\dim\mathcal M(L)+h\dim(L/\gamma_2(L))+\binom h2.
\end{equation}
\end{plist}
\end{lemma}
\begin{proof}
\begin{plist}
\item[(i)] Since the brackets span $\gamma_2(L)$ and the decomposable wedges span $\Lambda^2L$, the definition gives $\operatorname{im}d_2^L=\gamma_2(L)$. Let $0\to R\to\mathfrak f\to L\to0$ be a free presentation of $L$. Since $\mathfrak f$ is free, $H_2(\mathfrak f,\mathbb{F})=0$ by \cite[Corollary~7.2.5]{Weibel}. The five-term exact sequence associated with the presentation (see \cite[Section~7.5.3]{Weibel}) gives
\[
 0\longrightarrow H_2(L,\mathbb{F})\longrightarrow\frac{R}{[R,\mathfrak f]}
 \longrightarrow\frac{\mathfrak f}{\gamma_2(\mathfrak f)}
 \longrightarrow\frac{L}{\gamma_2(L)}\longrightarrow0.
\]
The map from $R/[R,\mathfrak f]$ is induced by inclusion, so its kernel is $(R\cap\gamma_2(\mathfrak f))/[R,\mathfrak f]$. Hence the Hopf formula gives
\[
 H_2(L,\mathbb{F})\cong\frac{R\cap\gamma_2(\mathfrak f)}{[R,\mathfrak f]}=\mathcal M(L).
\]
On the other hand, the Jacobi identity gives
\[
 d_2^Ld_3^L(x\wedge_{\mathbb{F}}y\wedge_{\mathbb{F}}z)
 =[[x,y],z]-[[x,z],y]+[[y,z],x]=0.
\]
Since decomposable wedges span $\Lambda^3L$, this proves $d_2^Ld_3^L=0$. Thus $\operatorname{im}d_3^L\subseteq\ker d_2^L$. Equivalently, by \eqref{eq:exterior-ce}, the kernel of the commutator map on $L\wedge L$ is $\ker d_2^L/\operatorname{im}d_3^L$. The Chevalley--Eilenberg description of homology \cite[Corollary~7.7.3]{Weibel} proves (i).
\item[(ii)] By (i), $\operatorname{im}d_2^L=\gamma_2(L)$. Also $\dim\Lambda^2 L=\binom n2$. By rank--nullity, $\dim\ker d_2^L=\binom n2-\dim\gamma_2(L)$. Subtracting $\dim\operatorname{im}d_3^L$ and using (i) gives the required formula.
\item[(iii)] The decomposition
\[
 \Lambda^q(L\oplus K)\cong\bigoplus_{i+j=q}\Lambda^iL\otimes_{\mathbb{F}}\Lambda^jK
\]
identifies the chain complex of $L\oplus K$ with the tensor product of the two complexes, since the mixed brackets vanish. The K\"unneth formula over a field therefore yields
\begin{align*}
 H_2(L\oplus K,\mathbb{F})\cong{}&H_2(L,\mathbb{F})\oplus H_2(K,\mathbb{F})\\
 &\oplus\big(H_1(L,\mathbb{F})\otimes_{\mathbb{F}}H_1(K,\mathbb{F})\big).
\end{align*}
The assertion follows from (i) and $H_1(L,\mathbb{F})\cong L/\gamma_2(L)$, in agreement with the direct sum formulas in \cite{JNPDirectSum,MultiplierResults}. Finally, all differentials of $A(h)$ vanish, so $H_1(A(h),\mathbb{F})\cong A(h)$ and $\mathcal M(A(h))\cong\Lambda^2 A(h)$. Taking dimensions proves the last identity.
\end{plist}
\end{proof}

\begin{remark}\label{r:ce-matrices}
Suppose $[e_i,e_j]=\sum_{r=1}^n c_{ij}^r e_r$. Then
\begin{align*}
 d_2^L(e_i\wedge_{\mathbb F}e_j)&=\sum_{r=1}^n c_{ij}^r e_r,\\
 d_3^L(e_i\wedge_{\mathbb F}e_j\wedge_{\mathbb F}e_k)
 &=\sum_{r=1}^n\big(c_{ij}^r e_r\wedge_{\mathbb F}e_k
 -c_{ik}^r e_r\wedge_{\mathbb F}e_j\\
 &\hspace{35mm}+c_{jk}^r e_r\wedge_{\mathbb F}e_i\big).
\end{align*}
The matrices of $d_2^L$ and $d_3^L$ have sizes $n\times\binom n2$ and $\binom n2\times\binom n3$, respectively. Their columns are the coordinates of the images of the ordered exterior basis elements, using $e_i\wedge_{\mathbb F}e_i=0$ and $e_j\wedge_{\mathbb F}e_i=-e_i\wedge_{\mathbb F}e_j$. Thus \eqref{eq:ce-rank} reduces the computation to linear algebra over $\mathbb F$. The construction remains valid in characteristic two because both the exterior product and the Lie bracket are alternating.
\end{remark}

\begin{example}\label{ex:ce-heisenberg}
For $k\geq1$, consider the Heisenberg Lie algebra
\[
 H=H(k)=\left\langle a_1,b_1,\ldots,a_k,b_k,z\ \middle|\ [a_i,b_i]=z\ (1\leq i\leq k)\right\rangle.
\]
With respect to the ordered basis displayed above, $[a_i,b_j]=\delta_{ij}z$ for $1\leq i,j\leq k$, where $\delta_{ij}$ is the Kronecker delta; the brackets $[a_i,a_j]$, $[b_i,b_j]$, $[z,a_i]$ and $[z,b_i]$ vanish. We recover the known multiplier dimension by Lemma~\ref{l:ce-multiplier}.

\smallskip\noindent\textit{Case 1: $k=1$.} Write $a=a_1$ and $b=b_1$. The bases of $\Lambda^2H$ and $\Lambda^3H$ are respectively
\[
 \{a\wedge_{\mathbb F}b,a\wedge_{\mathbb F}z,b\wedge_{\mathbb F}z\},
 \qquad \{a\wedge_{\mathbb F}b\wedge_{\mathbb F}z\}.
\]
The map $d_2^H:\Lambda^2H\to H$ sends these basis elements in degree two to $z,0,0$, respectively, because $[a,b]=z$ and $z$ is central. The map $d_3^H:\Lambda^3H\to\Lambda^2H$ satisfies
\begin{align*}
 d_3^H(a\wedge_{\mathbb F}b\wedge_{\mathbb F}z)
 &=[a,b]\wedge_{\mathbb F}z-[a,z]\wedge_{\mathbb F}b+[b,z]\wedge_{\mathbb F}a\\
 &=z\wedge_{\mathbb F}z=0.
\end{align*}
Relative to the specified bases and $(a,b,z)$ in degree one, the matrices are
\[
 D_2^H=\begin{pmatrix}0&0&0\\0&0&0\\1&0&0\end{pmatrix},\qquad
 D_3^H=\begin{pmatrix}0\\0\\0\end{pmatrix}.
\]
Thus $\operatorname{im}d_2^H=\mathbb Fz$, $\ker d_2^H=\langle a\wedge_{\mathbb F}z,b\wedge_{\mathbb F}z\rangle$ and $\operatorname{im}d_3^H=0$. Lemma~\ref{l:ce-multiplier}(i) gives $\mathcal M(H(1))\cong A(2)$, with the classes of $a\wedge_{\mathbb F}z$ and $b\wedge_{\mathbb F}z$ representing a basis of the multiplier.

\smallskip\noindent\textit{Case 2: $k\ge2$.} Put $V=\langle a_1,b_1,\ldots,a_k,b_k\rangle$. As vector spaces, $H=V\oplus\mathbb Fz$, and
\begin{align*}
 \Lambda^2H&=\Lambda^2V\oplus(z\wedge_{\mathbb F}V),\\
 \Lambda^3H&=\Lambda^3V\oplus(z\wedge_{\mathbb F}\Lambda^2V).
\end{align*}
Here $z\wedge_{\mathbb F}\Lambda^2V$ denotes the image of exterior multiplication by $z$. By definition,
\begin{align*}
 d_2^H(a_i\wedge_{\mathbb F}b_j)&=\delta_{ij}z,\\
 d_2^H(a_i\wedge_{\mathbb F}a_j)&=d_2^H(b_i\wedge_{\mathbb F}b_j)=0,\\
 d_2^H(z\wedge_{\mathbb F}a_i)&=d_2^H(z\wedge_{\mathbb F}b_i)=0.
\end{align*}
Hence $\operatorname{im}d_2^H=\mathbb Fz$ and $\dim\ker d_2^H=\binom{2k+1}{2}-1$. Since $[H,H]=\mathbb Fz$, the definition of $d_3^H$ gives $\operatorname{im}d_3^H\subseteq z\wedge_{\mathbb F}V$. More explicitly,
\begin{align*}
 d_3^H(a_i\wedge_{\mathbb F}b_j\wedge_{\mathbb F}a_\ell)
 &=\delta_{ij}z\wedge_{\mathbb F}a_\ell-\delta_{\ell j}z\wedge_{\mathbb F}a_i,\\
 d_3^H(a_i\wedge_{\mathbb F}b_j\wedge_{\mathbb F}b_\ell)
 &=\delta_{ij}z\wedge_{\mathbb F}b_\ell-\delta_{i\ell}z\wedge_{\mathbb F}b_j.
\end{align*}
Triples consisting only of $a$'s or only of $b$'s have zero image, as do triples containing $z$, since $d_3^H(x\wedge_{\mathbb F}y\wedge_{\mathbb F}z)=[x,y]\wedge_{\mathbb F}z=0$. For each $i$, choose $j\ne i$. Then
\begin{align*}
 d_3^H(a_j\wedge_{\mathbb F}b_j\wedge_{\mathbb F}a_i)&=z\wedge_{\mathbb F}a_i,\\
 d_3^H(a_j\wedge_{\mathbb F}b_j\wedge_{\mathbb F}b_i)&=z\wedge_{\mathbb F}b_i.
\end{align*}
These $2k$ images form a basis of $z\wedge_{\mathbb F}V$, proving the reverse inclusion. Consequently $\operatorname{rank}d_3^H=2k$. Lemma~\ref{l:ce-multiplier}(ii) yields
\[
 \dim\mathcal M(H(k))=\binom{2k+1}{2}-1-2k=2k^2-k-1.
\]
Combining the two cases, over every field,
\[
 \dim\mathcal M(H(k))=\begin{cases}2,&k=1,\\2k^2-k-1,&k\ge2.\end{cases}
\]
\end{example}

\section{Structural classification}\label{sec:structure}\label{sec:filiform}
In this section, we classify the stem Lie algebras in $\mathcal C(n,c)$ in terms of their maximal class ideals. The classification of arbitrary members follows from the stem decomposition. We then determine the isomorphism types of the almost abelian members of $\mathcal C(n,c)$.

\begin{remark}\label{r:role-of-hypotheses}
The hypothesis $\dim\gamma_2(L)=c-1$ fixes the dimensions of the non-zero lower central factors. For a stem member, it also gives $Z(L)=\gamma_c(L)$ by \eqref{eq:intersection}. The additional condition $\dim(L/Z_2(L))=c-1$ ensures, through Proposition~\ref{p:intrinsic}, that the non-abelian stem summand of the central quotient has maximal class. Finally, $c\geq3$ gives $\gamma_c(L)\subseteq\gamma_3(L)$ and $\gamma_{c-1}(L)\subseteq\gamma_2(L)$. These inclusions are used in the decomposition and uniqueness proofs below.
\end{remark}

\subsection{Decomposition around a maximal class ideal}

The next two lemmas separate the abelian and non-abelian possibilities for the complementary subalgebra. They use the central and semidirect product method from \cite[Theorem 3.1]{L4}.

\begin{lemma}\label{t310}
Let $L$ be an $n$-dimensional nilpotent stem Lie algebra of class $c$ ($n\geq c+2$, $c\geq3$) and $\dim\gamma_{2}(L)=c-1$ such that
\begin{plist}
\item[(1)] $L=I+K$ for subalgebras $I,K$ of $L$, where $I$ is a $(c+1)$-dimensional Lie algebra of maximal class;
\item[(2)] $I\cap K\subseteq Z(I)\cap \gamma_{2}(K)$, $[I,K]\subseteq Z(I)$ and $\dim\gamma_{2}(K)\leq1$.
\end{plist}
Then the following assertions hold.
\begin{plist}
\item[(i)] The subalgebra $I$ is an ideal of $L$, $\gamma_j(I)=\gamma_j(L)$ for every $j\geq2$, and $Z(I)=Z(L)=\gamma_c(L)$ is one-dimensional. Moreover, $I$ has generators $x,y_1$ and an element $y_{c-1}\in\gamma_{c-1}(I)\setminus\gamma_c(I)$ such that, for a suitable non-zero $y_c\in Z(L)$,
\[
 [x,y_{c-1}]=y_c,\qquad [y_1,y_{c-1}]=0.
\]
\item[(ii)] If $K$ is abelian, then $[K,I]=Z(L)=Z(I)$, $K\cong A(1)$ and $L=I\rtimes K$, with $n=c+2$.
\end{plist}
\end{lemma}

\begin{proof}
Since $L=I+K$ and $[I,K]\subseteq Z(I)\subseteq I$, we have $[I,L]=[I,I]+[I,K]\subseteq I$, so $I$ is an ideal of $L$. Because $I$ is a $(c+1)$-dimensional Lie algebra of maximal class, it has nilpotency class $c$ and $\dim\gamma_2(I)=c-1$. As $\gamma_2(I)\subseteq\gamma_2(L)$ and $\dim\gamma_2(L)=c-1$, it follows that $\gamma_2(I)=\gamma_2(L)$. Moreover, for all $u\in K$ and $a,b\in I$, we have $[u,a],[u,b]\in Z(I)$, so the Jacobi identity yields
\[
 [u,[a,b]]=[[u,a],b]+[a,[u,b]]=0.
\]
By linearity,
\begin{equation}\label{eq:commute}
 [K,\gamma_2(I)]=0.
\end{equation}
From $\gamma_2(L)=\gamma_2(I)$ and \eqref{eq:commute}, induction on $j\geq2$ gives
\[
 \gamma_{j+1}(L)=[\gamma_j(I),I+K]=[\gamma_j(I),I]=\gamma_{j+1}(I),
\]
so $\gamma_j(L)=\gamma_j(I)$ for every $j\geq2$. Since $L$ is stem, \eqref{eq:intersection} implies $Z(L)=\gamma_c(L)=\gamma_c(I)=Z(I)$, which is one-dimensional; fix a non-zero element $y_c\in Z(L)$, so that $Z(L)=Z(I)=\mathbb{F} y_c$.

Choose $y_{c-1}\in\gamma_{c-1}(I)\setminus\gamma_c(I)$. Because $c\geq3$, we have $\gamma_{c-1}(I)\subseteq\gamma_2(I)$ and $[\gamma_2(I),\gamma_{c-1}(I)]\subseteq\gamma_{c+1}(I)=0$. Hence the linear map $\varphi:I/\gamma_2(I)\to \mathbb{F} y_c$ defined by $\varphi(u+\gamma_2(I))=[u,y_{c-1}]$ is well defined. It is non-zero because $\gamma_{c-1}(I)=\mathbb{F} y_{c-1}+\gamma_c(I)$ and $[I,\gamma_{c-1}(I)]=\gamma_c(I)=\mathbb{F} y_c$. Since $\dim(I/\gamma_2(I))=2$, the kernel of $\varphi$ is one-dimensional. Choose $y_1\in I$ whose image spans $\ker\varphi$ and $x\in I$ such that $\varphi(x+\gamma_2(I))=y_c$. Then $I=\mathbb{F} x\oplus\mathbb{F} y_1\oplus\gamma_2(I)$ as vector spaces. Since the images of $x$ and $y_1$ form a basis of $I/\gamma_2(I)$ and $I$ is nilpotent, they generate $I$ (a subalgebra $U$ with $I=U+\gamma_2(I)$ satisfies $I=U+\gamma_j(I)$ for every $j\geq2$ by induction). Moreover,
\begin{equation}\label{eq:last}
 [x,y_{c-1}]=y_c,\qquad [y_1,y_{c-1}]=0.
\end{equation}

This proves (i). For (ii), suppose that $K$ is abelian. Then $\gamma_2(K)=0$, whence $I\cap K\subseteq Z(I)\cap\gamma_2(K)=0$ and $L=I\rtimes K$. Put $d=\dim K=n-c-1$; by hypothesis $d\geq1$. Let $z_1,\ldots,z_d$ be a basis of $K$. Since $[I,K]\subseteq Z(I)=\mathbb{F} y_c$, we may write
\[
 [x,z_i]=\alpha_i y_c,\qquad [y_1,z_i]=\beta_i y_c\qquad(1\leq i\leq d)
\]
for scalars $\alpha_i,\beta_i\in \mathbb{F}$. Set $z_i'=z_i-\alpha_i y_{c-1}$. Because $y_{c-1}\in\gamma_{c-1}(I)\subseteq\gamma_2(I)$, it follows from \eqref{eq:commute}, \eqref{eq:last}, $[\gamma_2(I),\gamma_{c-1}(I)]=0$, and the commutativity of $K$ that
\[
 [x,z_i']=0,\qquad [y_1,z_i']=\beta_i y_c,\qquad [\gamma_2(I),z_i']=0,\qquad [K,z_i']=0.
\]
If $d\geq2$, there exist scalars $\lambda_1,\ldots,\lambda_d\in \mathbb{F}$, not all zero, such that $\sum_{i=1}^d\lambda_i\beta_i=0$. Set $d_0=\sum_{i=1}^d\lambda_i z_i'$. Then $d_0$ commutes with $x$, $y_1$, $\gamma_2(I)$ and $K$, and hence with all of $L=\mathbb{F} x+\mathbb{F} y_1+\gamma_2(I)+K$. Therefore $d_0\in Z(L)=\mathbb{F} y_c\subseteq I$. Since $y_{c-1}\in I$, this forces
\[
 \sum_{i=1}^d\lambda_i z_i=d_0+\Bigl(\sum_{i=1}^d\lambda_i\alpha_i\Bigr)y_{c-1}\in K\cap I=0,
\]
contradicting the linear independence of $z_1,\ldots,z_d$. Thus $d=1$, $K\cong A(1)$, and $n=c+2$. Moreover, $\beta_1\ne0$, for otherwise the same argument with $\lambda_1=1$ yields $z_1'\in Z(L)\subseteq I$ and $z_1\in K\cap I=0$. Hence $[y_1,z_1]=\beta_1 y_c\ne0$, so $[K,I]=\mathbb{F} y_c=Z(L)=Z(I)$.

\end{proof}

\begin{lemma}\label{l:nonabelian-remainder}
Assume the hypotheses of Lemma~\ref{t310}, and suppose that $K$ is non-abelian. Then, after replacing $I$ by an isomorphic ideal $I_1$ if necessary, exactly one of the following alternatives holds:
\begin{plist}
\item[(i)] $L=I_1\dotplus K_1$, where $K_1\cong H(k)$, $k\geq1$, and $n=2k+c+1$.
\item[(ii)] $L=(I_1\rtimes A)\dotplus K_1$, where $K_1\cong H(k)$, $k\geq1$, $A\cong A(1)$, $[I_1,A]=Z(L)=Z(I_1)=\gamma_{2}(K_1)$, and $n=2k+c+2$.
\end{plist}
In both cases the common center is $Z(L)=\gamma_c(I)=\gamma_c(I_1)=\gamma_2(K_1)$, and $\gamma_j(I_1)=\gamma_j(L)$ for every $j\geq2$.
\end{lemma}

\begin{proof}
The proof of Lemma~\ref{t310}(i) shows that $[K,\gamma_2(I)]=0$; the same lemma also provides suitable generators $x,y_1$ and elements $y_{c-1},y_c$ satisfying \eqref{eq:last}. Since $\dim\gamma_2(K)\leq1$ and $K$ is non-abelian, we have $\dim\gamma_2(K)=1$. Moreover, $\gamma_2(K)\subseteq\gamma_2(L)=\gamma_2(I)\subseteq I$, so $\gamma_2(K)\subseteq I\cap K\subseteq Z(I)\cap\gamma_2(K)$. Comparing dimensions yields
\[
 I\cap K=\gamma_2(K)=Z(I)=Z(L)=\mathbb{F} y_c.
\]
Thus $K$ is a finite-dimensional nilpotent Lie algebra with one-dimensional derived subalgebra $\mathbb{F} y_c$, and $\dim K=\dim L-\dim I+\dim(I\cap K)=n-c$. By \cite[Theorem~3.6]{NPR},
\[
 K=K_1\oplus A,\qquad K_1\cong H(k),\qquad A\cong A(n-2k-c-1)
\]
for some integer $k\geq1$, with $\gamma_2(K_1)=\gamma_2(K)=\mathbb{F} y_c$. Fix a Heisenberg basis $a_1,b_1,\ldots,a_k,b_k,y_c$ of $K_1$ satisfying $[a_i,b_i]=y_c$ ($1\leq i\leq k$) and all other brackets of basis elements zero.

For $p\in\{x,y_1\}$, write $[p,a_i]=\eta_i(p)y_c$ and $[p,b_i]=\delta_i(p)y_c$ ($\eta_i(p),\delta_i(p)\in \mathbb{F}$), and define
\begin{equation}\label{eq:change}
 p'=p+\sum_{i=1}^k\bigl(-\delta_i(p)a_i+\eta_i(p)b_i\bigr).
\end{equation}
Then, for every $1\leq j\leq k$, alternation and the Heisenberg relations give
\[
 [p',a_j]=[p,a_j]+\eta_j(p)[b_j,a_j]=0,\qquad
 [p',b_j]=[p,b_j]-\delta_j(p)[a_j,b_j]=0,
\]
and $[p',y_c]=0$. Thus $[p',K_1]=0$ for $p'\in\{x',y_1'\}$. 

Set
\[
 I_1=\mathbb{F} x'+\mathbb{F} y_1'+\gamma_2(I).
\]
Since $I\cap K=\mathbb{F} y_c\subseteq\gamma_2(I)$, we have $(\mathbb{F} x+\mathbb{F} y_1)\cap(\gamma_2(I)+K)=0$. Because $x'-x,y_1'-y_1\in K_1\subseteq K$, it follows that $(\mathbb{F} x'+\mathbb{F} y_1')\cap(\gamma_2(I)+K)=0$ as well. Consequently, $I_1$ has dimension $2+\dim\gamma_2(I)=c+1$, $I_1\cap K=\gamma_2(I)\cap K=\mathbb{F} y_c$, and $I_1+K=I+K=L$.

By \eqref{eq:commute} and $p'-p\in K_1$, we have $[I_1,K_1]=0$, and for every $v\in\gamma_2(I)$ and $p\in\{x,y_1\}$,
\[
 [p',v]=[p,v]\in\gamma_3(I)\subseteq\gamma_2(I).
\]
Setting $q=[x,y_1]$ and $q'=[x',y_1']$, the definition \eqref{eq:change} and $[I,K]+[K_1,K_1]\subseteq \mathbb{F} y_c$ give $q'-q\in \mathbb{F} y_c\subseteq\gamma_3(I)\subseteq\gamma_2(I)$. Also $[I_1,A]\subseteq[I+K_1,A]=[I,A]\subseteq \mathbb{F} y_c\subseteq\gamma_2(I)$. 

Since $L=I_1+K_1+A$, these inclusions show that $[I_1,L]\subseteq\gamma_2(I)\subseteq I_1$, so $I_1$ is an ideal of $L$ and $\gamma_2(I_1)\subseteq\gamma_2(I)$. Conversely, because $\gamma_2(I)\subseteq I_1$ and $[p',v]=[p,v]$ for all $v\in\gamma_2(I)$, we obtain
\[
 \gamma_3(I)=[\gamma_2(I),I]=[\gamma_2(I),I_1]\subseteq\gamma_2(I_1).
\]
As $q'\in\gamma_2(I_1)$ and $q'-q\in\gamma_3(I)\subseteq\gamma_2(I_1)$, we get $q\in\gamma_2(I_1)$, whence $\gamma_2(I)=\mathbb{F} q+\gamma_3(I)\subseteq\gamma_2(I_1)$. Thus $\gamma_2(I_1)=\gamma_2(I)=\gamma_2(L)$, and induction using \eqref{eq:commute} gives $\gamma_j(I_1)=\gamma_j(I)=\gamma_j(L)$ for all $j\geq2$. In particular, $I_1$ has maximal class $c$ and $Z(I_1)=\gamma_c(I_1)=\mathbb{F} y_c=Z(L)$.

To see that $I\cong I_1$, observe that $\gamma_2(I)=\mathbb{F} q+\gamma_3(I)=\mathbb{F} q'+\gamma_3(I)$ (since $q\notin\gamma_3(I)$ and $q'-q\in\gamma_3(I)$), giving direct sum decompositions of vector spaces
\[
 I=\mathbb{F} x+\mathbb{F} y_1+\mathbb{F} q+\gamma_3(I),\qquad I_1=\mathbb{F} x'+\mathbb{F} y_1'+\mathbb{F} q'+\gamma_3(I).
\]
Define a linear map $\theta:I\to I_1$ by $\theta(x)=x'$, $\theta(y_1)=y_1'$, $\theta(q)=q'$, and $\theta(w)=w$ for all $w\in\gamma_3(I)$. Adjoining the same basis of $\gamma_3(I)$ to each of the two displayed triples gives bases of $I$ and $I_1$, respectively. Thus $\theta$ is well defined and bijective. Since $q'-q\in \mathbb{F} y_c=Z(L)$ and $\theta$ fixes $\gamma_3(I)$ pointwise, we have $\theta(v)-v\in Z(L)$ for every $v\in\gamma_2(I)$.

For the two adapted generators, we have $[\theta(x),\theta(y_1)]=[x',y_1']=q'=\theta([x,y_1])$.

For $p\in\{x,y_1\}$ and $v\in\gamma_2(I)$, since $\theta(p)-p\in K_1$ centralizes $\gamma_2(I)$, $\theta(v)-v\in Z(L)$, and $[p,v]\in\gamma_3(I)$, we obtain
\[
 [\theta(p),\theta(v)]=[p,v]=\theta([p,v]).
\]

For $v,w\in\gamma_2(I)$, we have $[v,w]\in\gamma_3(I)$ and $[\theta(v),\theta(w)]=[v,w]=\theta([v,w])$. By bilinearity and alternation, $\theta:I\to I_1$ is a Lie algebra isomorphism.

Finally, $L=I_1+K_1+A$ with $I_1\cap(K_1+A)=\mathbb{F} y_c$, $[I_1,K_1]=0$, $[K_1,A]=0$, and $[I_1,A]\subseteq \mathbb{F} y_c$. If $A=0$, then $L=I_1\dotplus K_1$ with common center $I_1\cap K_1=\mathbb{F} y_c=Z(L)=Z(I_1)=\gamma_2(K_1)$ and $n=(c+1)+(2k+1)-1=2k+c+1$, which gives (i).

Assume now that $A\ne0$, and put $J=I_1+A$. Since $I_1\cap A\subseteq(I_1\cap K)\cap A=\mathbb{F} y_c\cap A\subseteq K_1\cap A=0$, we have $J=I_1\rtimes A$ and $\dim J=c+1+\dim A\geq c+2$. Moreover, $[J,K_1]=[I_1,K_1]+[A,K_1]=0$, so $J$ and $K_1$ are commuting ideals of $L=J+K_1$. If $u+a\in J\cap K_1$ with $u\in I_1$ and $a\in A$, then $u=(u+a)-a\in I_1\cap(K_1+A)=\mathbb{F} y_c\subseteq K_1$, forcing $a\in A\cap K_1=0$ and hence $u+a=u\in \mathbb{F} y_c$; thus $J\cap K_1=\mathbb{F} y_c=Z(L)$ and $L=J\dotplus K_1$. Because $[I_1,A]\subseteq \mathbb{F} y_c\subseteq\gamma_2(I_1)$ and $[A,A]=0$, we have $\gamma_2(J)=\gamma_2(I_1)$, and since $[A,\gamma_2(I_1)]=0$ by \eqref{eq:commute}, induction gives $\gamma_j(J)=\gamma_j(I_1)$ for all $j\geq2$. In particular, $\operatorname{cl}(J)=c$ and $\dim\gamma_2(J)=c-1$. Furthermore, since $[J,K_1]=0$ and $L=J+K_1$, every central element of $J$ lies in $Z(L)=\mathbb{F} y_c$, while $\mathbb{F} y_c\subseteq Z(J)$; thus $Z(J)=\mathbb{F} y_c=\gamma_c(J)\subseteq\gamma_2(J)$, so $J$ is stem. Applying Lemma~\ref{t310}(ii) to $J=I_1+A$ yields $A\cong A(1)$, $[I_1,A]=Z(J)=Z(I_1)=Z(L)=\gamma_2(K_1)$, and $\dim J=c+2$. Consequently $L=(I_1\rtimes A)\dotplus K_1$ and $n=(c+2)+(2k+1)-1=2k+c+2$, proving (ii).
\end{proof}

\begin{lemma}\label{t311}
Let $L\in\mathcal C(n,c)$ be stem. Then $L$ admits one of the following decompositions, where $I\in\mathcal L(c+1,c,1)$ is an ideal of maximal class with $\gamma_{j}(I)=\gamma_{j}(L)$ for $j\geq2$ and $Z(I)=Z(L)$:
\begin{plist}
\item[(a)] $L=I$, where $n=c+1$.
\item[(b)] $L=I\rtimes A_1$, where $A_1\cong A(1)$, $[I,A_1]=Z(L)$ and $n=c+2$.
\item[(c)] $L=I\dotplus K_1$, where $K_1\cong H(k)$, $k\geq1$, $Z(L)=Z(I)=\gamma_2(K_1)$, and $n=2k+c+1$.
\item[(d)] $L=(I\rtimes A_1)\dotplus K_1$, where $A_1\cong A(1)$, $K_1\cong H(k)$, $k\geq1$, $[I,A_1]=Z(L)=Z(I)=\gamma_2(K_1)$, and $n=2k+c+2$.
\end{plist}
The common center in each central product is $Z(L)$. For $2\leq i\leq c-1$, the upper central terms in (b), (c) and (d) are respectively $Z_i(I)+A_1$, $Z_i(I)+K_1$ and $Z_i(I)+A_1+K_1$.
\end{lemma}

\begin{proof}
\begin{plist}
\item[(i)] \emph{Construction of the maximal class ideal.} Since $L$ is stem, \eqref{eq:intersection} gives $Z(L)=\gamma_c(L)$, which has dimension one by Lemma~\ref{l33}. The condition $\dim(L/Z_2(L))=c-1$ now allows us to apply Proposition~\ref{p:intrinsic}, giving
\begin{equation}\label{eq:H}\tag{H}
 L/Z(L)\cong M\oplus A(n-c-1),\qquad M\in\mathcal L(c,c-1,1).
\end{equation}
If $n=c+1$, then $L$ itself has maximal class $c$, giving (a) with $I=L$.

Assume now that $n\geq c+2$, and write
\[
 L/Z(L)=(I_1/Z(L))\oplus(I_2/Z(L)),
\]
where $I_1$ and $I_2$ are the full preimages in $L$ of the summands in \eqref{eq:H} isomorphic to $M$ and $A(n-c-1)$, respectively. Then $I_1$ and $I_2$ are ideals of $L$ containing $Z(L)$ such that $L=I_1+I_2$, $I_1\cap I_2=Z(L)$, $\dim I_1=\dim M+\dim Z(L)=c+1$, $[I_1,I_2]\subseteq Z(L)$, and $\gamma_2(I_2)\subseteq Z(L)$.

From $L=I_1+I_2$ and $[I_1,I_2]+\gamma_2(I_2)\subseteq Z(L)$ we obtain $\gamma_2(L)\subseteq\gamma_2(I_1)+Z(L)$. Conversely, $I_1\subseteq L$ gives $\gamma_2(I_1)\subseteq\gamma_2(L)$, and since $L$ is stem, \eqref{eq:intersection} gives $Z(L)=\gamma_c(L)\subseteq\gamma_2(L)$. Hence $\gamma_2(L)=\gamma_2(I_1)+Z(L)$. Because $[I_1,I_2]\subseteq Z(L)$, the Jacobi identity yields $[\gamma_2(I_1),I_2]=0$. Therefore
\[
 \gamma_3(L)=[\gamma_2(I_1)+Z(L),I_1+I_2]=[\gamma_2(I_1),I_1]=\gamma_3(I_1),
\]
and induction on $j\geq3$ gives $\gamma_j(L)=\gamma_j(I_1)$ for all $j\geq3$. Since $c\geq3$, it follows that $Z(L)=\gamma_c(L)=\gamma_c(I_1)\subseteq\gamma_2(I_1)$, and substituting into $\gamma_2(L)=\gamma_2(I_1)+Z(L)$ gives $\gamma_2(L)=\gamma_2(I_1)$. In particular, $\operatorname{cl}(I_1)=c$, $\dim\gamma_2(I_1)=c-1$, $\dim I_1=c+1$, and $Z(I_1)=\gamma_c(I_1)=Z(L)$, so $I_1\in\mathcal L(c+1,c,1)$ is an ideal of maximal class $c$.

\item[(ii)] \emph{Decomposition of the remaining factor.} If $I_2$ is abelian, let $A_1$ be a vector space complement to $Z(L)$ in $I_2$. Then $A_1$ is an abelian subalgebra of $L$, $L=I_1+A_1$, $I_1\cap A_1\subseteq(I_1\cap I_2)\cap A_1=Z(L)\cap A_1=0$, and $[I_1,A_1]\subseteq Z(I_1)$. Applying Lemma~\ref{t310}(ii) to $L=I_1+A_1$ yields $A_1\cong A(1)$, $[I_1,A_1]=Z(L)=Z(I_1)$, $L=I_1\rtimes A_1$, and $n=c+2$, which gives (b).

If $I_2$ is non-abelian, then $0\ne\gamma_2(I_2)\subseteq Z(L)$ and $\dim Z(L)=1$ force $\gamma_2(I_2)=Z(L)=I_1\cap I_2=Z(I_1)\cap\gamma_2(I_2)$ and $\dim\gamma_2(I_2)=1$. Applying Lemma~\ref{l:nonabelian-remainder} with $I=I_1$ and $K=I_2$ gives (c) or (d), where the resulting isomorphic maximal class ideal still satisfies $\gamma_j(I)=\gamma_j(L)$ for $j\geq2$ and $Z(I)=Z(L)$.

\item[(iii)] \emph{Upper central series.} Finally, let $B$ denote $A_1$, $K_1$ or $A_1+K_1$ in cases (b), (c) and (d), respectively. In each case $L=I+B$, $[I,B]\subseteq Z(L)$, $\gamma_2(B)\subseteq Z(L)$, and $I\cap B\subseteq Z(L)$. Put $\overline I=I/Z(L)=I/Z(I)$ and $\overline B=(B+Z(L))/Z(L)$. If $u+Z(L)=b+Z(L)$ with $u\in I$ and $b\in B$, then $u-b\in Z(L)\subseteq I$, whence $b\in I\cap B\subseteq Z(L)$ and $b+Z(L)=0$. Thus $L/Z(L)=\overline I\oplus\overline B$ with $\overline B$ abelian. For every $2\leq i\leq c-1$, since $i-1\geq1$ and $\overline B$ is abelian, we have $Z_{i-1}(\overline B)=\overline B$, and hence
\[
 Z_i(L)/Z(L)=Z_{i-1}(L/Z(L))=Z_{i-1}(\overline I)\oplus Z_{i-1}(\overline B)
 =(Z_i(I)/Z(I))\oplus\overline B=(Z_i(I)+B)/Z(L).
\]
Taking full preimages in $L$ gives $Z_i(L)=Z_i(I)+B$, as claimed.
\end{plist}
\end{proof}

\subsection{Normalization and recovery of the maximal class factor}
The mixed brackets in the four decompositions determine the normalized presentations. The class-four instances of the central product forms were obtained in \cite[Theorems 3.1 and 3.5]{L4}.

\begin{lemma}\label{l:relative-normalization}
Let $I$ be a maximal class Lie algebra of dimension $c+1$, $c\geq3$. The presentations $S_i(I)$ for $i\in\{1,2\}$ and $S_i(I,k)$ for $i\in\{3,4\}$ in Theorem~\ref{t:general-structure} define stem Lie algebras in $\mathcal C(n,c)$ and are independent of the choices used in their construction, up to isomorphism. Every decomposition in Lemma~\ref{t311} with maximal class factor $I$ is isomorphic to the corresponding normalized presentation.
\end{lemma}

\begin{proof}
\emph{Existence and membership in $\mathcal C(n,c)$.} Choose $w\in\gamma_{c-1}(I)\setminus\gamma_c(I)$. Since $c\geq3$, we have $[\gamma_2(I),\gamma_{c-1}(I)]\subseteq\gamma_{c+1}(I)=0$, so the linear map $I/\gamma_2(I)\to\gamma_c(I)$ given by $u+\gamma_2(I)\mapsto[u,w]$ is well defined; it is non-zero because $\gamma_{c-1}(I)=\mathbb{F} w+\gamma_c(I)$ and $[I,\gamma_{c-1}(I)]=\gamma_c(I)$. As $\dim(I/\gamma_2(I))=2$ and $\dim\gamma_c(I)=1$, its kernel is one-dimensional. Choose $x,y\in I$ whose images form a basis of $I/\gamma_2(I)$ with $[y,w]=0$, and set $v=[x,w]\ne0$, so that $Z(I)=\gamma_c(I)=\mathbb{F} v$. Since their images span $I/\gamma_2(I)$ and $I$ is nilpotent, $x,y$ generate $I$.

For $S_1(I)=I$, membership in $\mathcal C(c+1,c)$ and the stem property are immediate because $I/Z(I)$ has maximal class $c-1$. For $S_2(I)=I+\mathbb{F} z$ (as a direct sum of vector spaces), use the decomposition $I=\mathbb{F} x+\mathbb{F} y+\gamma_2(I)$ to define a linear map $D:I\to I$ by $D(x)=0$, $D(y)=-v$, and $D(\gamma_2(I))=0$. For any $a,b\in I$, we have $[a,b]\in\gamma_2(I)$ and $D(a),D(b)\in \mathbb{F} v=Z(I)$, so $D([a,b])=0=[D(a),b]+[a,D(b)]$. Thus $D$ is a derivation of $I$, and the semidirect product $S_2(I)=I\rtimes \mathbb{F} z$ with $[z,u]=D(u)$ (equivalently, $[y,z]=v$, $[x,z]=0$ and $[\gamma_2(I),z]=0$) is a well-defined Lie algebra over $\mathbb{F}$ in every characteristic. Since $[I,z]=\mathbb{F} v\subseteq\gamma_2(I)$ and $[\gamma_2(I),z]=0$, we have $\gamma_2(S_2(I))=\gamma_2(I)$ and inductively $\gamma_j(S_2(I))=\gamma_j(I)$ for all $j\geq2$. To determine its center, clearly $\mathbb{F} v\subseteq Z(S_2(I))$. Conversely, if $u+\lambda z\in Z(S_2(I))$ with $u\in I$ and $\lambda\in \mathbb{F}$, then reducing modulo $\mathbb{F} v$ yields $u+\mathbb{F} v\in Z(I/\mathbb{F} v)=Z_2(I)/\mathbb{F} v=\gamma_{c-1}(I)/\mathbb{F} v$, so $u\in\gamma_{c-1}(I)=\mathbb{F} w+\mathbb{F} v$. Because $[y,w]=[y,v]=0$, commuting with $y$ gives $0=[y,u+\lambda z]=\lambda v$, forcing $\lambda=0$ and hence $u\in Z(I)=\mathbb{F} v$. Therefore $Z(S_2(I))=\mathbb{F} v=\gamma_c(S_2(I))$, so $S_2(I)$ is stem, and $S_2(I)/\mathbb{F} v\cong(I/\mathbb{F} v)\oplus A(1)$ yields $S_2(I)\in\mathcal C(c+2,c)$ by Proposition~\ref{p:intrinsic}.

For $S_3(I,k)=I\dotplus H(k)$ and $S_4(I,k)=S_2(I)\dotplus H(k)$, let $J$ be $I$ or $S_2(I)$, respectively, and let $z_H$ be the central basis element of $H(k)$. Each central product is the quotient of the direct sum $J\oplus H(k)$ by the one-dimensional central ideal $\mathbb{F}(v-z_H)$, so it is a Lie algebra over $\mathbb{F}$. If the class of $u+h$ ($u\in J$, $h\in H(k)$) is central, then $[u,J]\subseteq J\cap\mathbb{F}(v-z_H)=0$ and $[h,H(k)]\subseteq H(k)\cap\mathbb{F}(v-z_H)=0$. Conversely, central elements of the two factors have central images. Thus $u\in Z(J)=\mathbb{F} v$ and $h\in Z(H(k))=\mathbb{F} z_H$ characterize the central classes; hence the center is the identified line $\mathbb{F} v$. Moreover, $\gamma_2(J\dotplus H(k))=\gamma_2(J)+\gamma_2(H(k))=\gamma_2(I)+\mathbb{F} v=\gamma_2(I)$, and because $[\gamma_2(I),H(k)]=0$, induction gives $\gamma_j(J\dotplus H(k))=\gamma_j(I)$ for all $j\geq2$. Thus $S_3(I,k)$ and $S_4(I,k)$ are stem of class $c$ with derived dimension $c-1$, and modulo $\mathbb{F} v$ they are isomorphic to $(I/\mathbb{F} v)\oplus A(2k)$ and $(I/\mathbb{F} v)\oplus A(2k+1)$, respectively, so Proposition~\ref{p:intrinsic} places them in $\mathcal C(n,c)$.

\smallskip
\noindent\emph{Normalization and independence of choices.} Let $J=I\rtimes \mathbb{F} z$ be any stem Lie algebra with $[I,z]=Z(I)=Z(J)=\mathbb{F} v$, and let $(x,y,w,v)$ be any adapted choice for $I$. Write $[x,z]=\alpha v$ and $[y,z]=\beta v$ with $\alpha,\beta\in \mathbb{F}$. Since $[I,z]\subseteq Z(I)$, the Jacobi identity gives $[\gamma_2(I),z]=0$. Set $z_1=z-\alpha w$. Because $w\in\gamma_{c-1}(I)\subseteq\gamma_2(I)$, we have $[\gamma_2(I),z_1]=0$, $[x,z_1]=\alpha v-\alpha[x,w]=0$, and $[y,z_1]=\beta v-\alpha[y,w]=\beta v$. If $\beta=0$, then $z_1$ commutes with $x$, $y$, $\gamma_2(I)$ and $z_1$, whence $z_1\in Z(J)=\mathbb{F} v\subseteq I$, contradicting $z\notin I$. Thus $\beta\ne0$, and replacing $z$ by $z'=\beta^{-1}z_1$ yields $J=I+\mathbb{F} z'$ with $[x,z']=0$, $[y,z']=v$, and $[\gamma_2(I),z']=0$.

In particular, every stem Lie algebra of type (b) in Lemma~\ref{t311} is isomorphic to $S_2(I)$: the map fixing $I$ and sending the added generator of $S_2(I)$ to $z'$ is bijective because $z'\notin I$ and both Lie algebras are vector space sums of $I$ and a line. It preserves brackets within $I$ and between $I$ and the added generator by the normalized relations, and the bracket of the added generator with itself is zero. In type (d), the semidirect factor $J=I\rtimes A_1$ is stem with $Z(J)=Z(I)=Z(L)=\mathbb{F} v$ (as in Lemma~\ref{t310}), and since $w\in\gamma_2(I)$ centralizes $K_1$, the replacement $z'=\beta^{-1}(z-\alpha w)$ preserves $[z',K_1]=0$, normalizing the Lie algebra to $S_4(I,k)$. Furthermore, if $S_2'(I)$ is constructed using another adapted quadruple $(x',y',w',v')$ for $I$, then by the first part of the proof $S_2'(I)$ is a stem semidirect product of $I$ by a one-dimensional subalgebra with $Z(S_2'(I))=Z(I)$; applying the preceding normalization in $S_2'(I)$ relative to $(x,y,w,v)$ shows that $S_2'(I)\cong S_2(I)$. Thus the isomorphism type of $S_2(I)$ is independent of the adapted generators.

In a central product $J\dotplus H(k)$ ($J\in\{I,S_2(I)\}$), any two identifications of $Z(H(k))=\mathbb{F} z_H$ with $Z(J)=\mathbb{F} v$ differ by a non-zero scalar $\mu\in \mathbb{F}$, identifying $z_H$ with $\mu v$ instead of $v$. The linear automorphism $\sigma$ of $H(k)$ defined by $\sigma(a_j)=\mu a_j$, $\sigma(b_j)=b_j$ ($1\leq j\leq k$), and $\sigma(z_H)=\mu z_H$ satisfies $[\sigma(a_j),\sigma(b_j)]=\mu z_H=\sigma([a_j,b_j])$ and preserves all zero brackets. Consequently, $\mathrm{id}_J\oplus\sigma^{-1}$ maps $\mathbb{F}(v-z_H)$ onto $\mathbb{F}(v-\mu^{-1}z_H)$, inducing an isomorphism between the two central products. Finally, if $\psi:I\to\widetilde I$ is an isomorphism of maximal class Lie algebras, then $(\psi(x),\psi(y),\psi(w),\psi(v))$ is an adapted quadruple for $\widetilde I$; extend $\psi$ by sending each added basis vector to its counterpart in the construction using the transported quadruple. This extension maps a basis to a basis, preserves the brackets within $I$ because $\psi$ is an isomorphism, and preserves the mixed and added brackets because their only non-zero values are $v$, which is sent to $\psi(v)$. Alternation and bilinearity then give isomorphisms $S_i(I)\cong S_i(\widetilde I)$ and $S_i(I,k)\cong S_i(\widetilde I,k)$. By the independence already established, the isomorphism types depend only on the isomorphism class of $I$.

\end{proof}

The following lemma shows that the maximal class factor can be recovered from any of the normalized representatives.

\begin{lemma}\label{l:relative-uniqueness}
Let $I$ be a maximal class Lie algebra of dimension $c+1$, $c\geq3$. Every ideal of maximal class $c$ in any of the four representatives $S_1(I)$, $S_2(I)$, $S_3(I,k)$ and $S_4(I,k)$ is isomorphic to $I$.
\end{lemma}
\begin{proof}
Let $S$ be any of the four Lie algebras $S_1(I)$, $S_2(I)$, $S_3(I,k)$, $S_4(I,k)$, and write $S=I+W$ with $I\cap W=0$, where $W$ is the linear span of the added basis vectors (with $W=0$ for $S_1(I)$). Let $\pi:S\to I$ be the linear projection onto $I$ along $W$. By the defining relations, $[W,\gamma_2(I)]=0$ and $[W,S]\subseteq \mathbb{F} v\subseteq\gamma_3(I)$ (since $c\geq3$).

Let $I'$ be any ideal of $S$ of maximal class $c$. Then $\dim\gamma_2(I')=c-1=\dim\gamma_2(S)$, so $\gamma_2(I')=\gamma_2(S)=\gamma_2(I)$. For $2\leq j\leq c$, we have $\gamma_j(I')\subseteq\gamma_j(S)=\gamma_j(I)$, and both spaces have dimension $c-j+1$ by Lemma~\ref{l33}. For $j>c$ both terms vanish. Hence $\gamma_j(I')=\gamma_j(I)$ for all $j\geq2$. Choose $u_1,u_2\in I'$ whose images form a basis of the two-dimensional space $I'/\gamma_2(I')$, and put $q=[u_1,u_2]$. Since $I'=\mathbb{F} u_1+\mathbb{F} u_2+\gamma_2(I')$, we obtain $\gamma_2(I')=\mathbb{F} q+\gamma_3(I')$; because $\dim(\gamma_2(I')/\gamma_3(I'))=1$, it follows that $q\notin\gamma_3(I')$.

Set $p_i=\pi(u_i)\in I$ for $i=1,2$, and put $q_0=[p_1,p_2]\in\gamma_2(I)$. Writing $u_i=p_i+w_i$ with $w_i\in W$, we find
\[
 q-q_0=[p_1,w_2]+[w_1,p_2]+[w_1,w_2]\in[W,S]\subseteq \mathbb{F} v\subseteq\gamma_3(I).
\]
Thus $q_0\equiv q\pmod{\gamma_3(I)}$, which implies $q_0\notin\gamma_3(I)$ and $\gamma_2(I)=\mathbb{F} q_0+\gamma_3(I)$. In particular, $p_1$ and $p_2$ are linearly independent modulo $\gamma_2(I)$: if their images were dependent, one would be a scalar multiple of the other (interchanging the indices if necessary), and alternation would force $q_0=[p_1,p_2]\in[\gamma_2(I),I]=\gamma_3(I)$, a contradiction. We therefore obtain direct sum decompositions of vector spaces
\[
 I'=\mathbb{F} u_1+\mathbb{F} u_2+\mathbb{F} q+\gamma_3(I),\qquad I=\mathbb{F} p_1+\mathbb{F} p_2+\mathbb{F} q_0+\gamma_3(I).
\]
Define a linear map $\theta:I'\to I$ by $\theta(u_1)=p_1$, $\theta(u_2)=p_2$, $\theta(q)=q_0$, and $\theta(r)=r$ for all $r\in\gamma_3(I)$. By the two vector space decompositions, $\theta$ sends the basis consisting of $u_1,u_2,q$ and a basis of $\gamma_3(I)$ to the corresponding basis consisting of $p_1,p_2,q_0$ and the same basis of $\gamma_3(I)$. Hence it is bijective.

To verify bracket preservation, note that for every $r\in\gamma_2(I)=\mathbb{F} q+\gamma_3(I)$, we have $\theta(r)-r\in \mathbb{F}(q_0-q)\subseteq \mathbb{F} v=Z(S)$. By definition, $[\theta(u_1),\theta(u_2)]=q_0=\theta([u_1,u_2])$. For $i\in\{1,2\}$ and $r\in\gamma_2(I)$, using $u_i-p_i=w_i\in W$, $[W,\gamma_2(I)]=0$, $\theta(r)-r\in Z(S)$, and $[u_i,r]\in\gamma_3(I)$, we obtain
\[
 [\theta(u_i),\theta(r)]=[p_i,r]=[u_i,r]=\theta([u_i,r]).
\]
Similarly, for $r_1,r_2\in\gamma_2(I)$, we have $[r_1,r_2]\in\gamma_3(I)$ and $[\theta(r_1),\theta(r_2)]=[r_1,r_2]=\theta([r_1,r_2])$. By bilinearity and alternation, $\theta:I'\to I$ is a Lie algebra isomorphism.
\end{proof}

\subsection{Classification relative to maximal class factors}
\begin{proof}[Proof of Theorem~\ref{t:general-structure}]
\noindent\emph{Existence.} Let $L\in\mathcal C(n,c)$ be stem. By Lemma~\ref{t311}, $L$ admits one of the four structural decompositions (a)--(d) with a maximal class ideal $I$ of class $c$ satisfying $\gamma_j(I)=\gamma_j(L)$ for $j\geq2$ and $Z(I)=Z(L)$. By Lemma~\ref{l:relative-normalization}, $L$ is isomorphic to $S_1(I)$, $S_2(I)$, $S_3(I,k)$ or $S_4(I,k)$, and replacing $I$ by the chosen representative of its isomorphism class does not alter the isomorphism type of $L$. The normalization lemma also shows that these presentations are independent of the choice of representative and adapted generators.

\smallskip\noindent\emph{Uniqueness.} To prove that the stem representatives are pairwise non-isomorphic, observe first that the nilpotency class $c$ is an isomorphism invariant. For a fixed $c\geq3$, the possible dimensions of the four families are respectively
\[
 \{c+1\},\quad \{c+2\},\quad \{c+2k+1:k\geq1\},\quad \{c+2k+2:k\geq1\}.
\]
These four sets are pairwise disjoint (by their minimum values and parity), and within each of the last two families the dimension determines $k$ uniquely. Hence any isomorphism between two representatives forces them to have the same type and the same parameter $k$ when present.

Under such an isomorphism, the image of the embedded maximal class ideal $I$ of the first Lie algebra is an ideal of maximal class $c$ in the second Lie algebra; Lemma~\ref{l:relative-uniqueness} therefore implies that the two maximal class factors are isomorphic, so they coincide with the same chosen representative.

\end{proof}

\begin{proof}[Proof of Corollary~\ref{c:general-nonstem}]
Let $L\in\mathcal C(n,c)$ be arbitrary and put $m=\dim Z(L)$. By Lemma~\ref{t323}, we have an internal direct decomposition $L=T\oplus A$, where $T\in\mathcal L(n-m+1,c,1)$ is a stem ideal, $A\cong A(m-1)$ is central abelian, $Z(T)=\gamma_c(T)=\gamma_c(L)$, and $Z^*(L)=Z^*(T)$. Because $A\subseteq Z(L)$, we have $Z_2(L)=Z_2(T)\oplus A$, whence
\[
 \dim(T/Z_2(T))=\dim\bigl((T\oplus A)/(Z_2(T)\oplus A)\bigr)=\dim(L/Z_2(L))=c-1.
\]
Thus $T\in\mathcal C(n-m+1,c)$. Applying Theorem~\ref{t:general-structure} to $T$ and adjoining $A(m-1)$ yields the four listed forms, whose dimensions are obtained by adding $m-1$ to the corresponding stem dimensions.

Suppose two such direct sums are isomorphic. Their center dimensions coincide, and the uniqueness of the stem summand (Lemma~\ref{c24}) implies that their stem summands are isomorphic. Theorem~\ref{t:general-structure} therefore determines the type, maximal class factor and parameter $k$ (when present) uniquely.
\end{proof}

\begin{proof}[Proof of Proposition~\ref{p:general-converse}]
\begin{plist}
\item[(i)] Lemma~\ref{l:relative-normalization} verifies that each normalized stem representative has the stated dimension, lower central series and one-dimensional center. It therefore belongs to $\mathcal C(n,c)$ and is stem.
\item[(ii)] If $T\in\mathcal C(s,c)$ is such a stem representative and $m\geq1$, then $L=T\oplus A(m-1)$ has dimension $n=s+m-1$, class $c$, derived subalgebra $\gamma_2(L)=\gamma_2(T)$ of dimension $c-1$, center $Z(L)=Z(T)\oplus A(m-1)$ of dimension $m$, and second center $Z_2(L)=Z_2(T)\oplus A(m-1)$. Hence $\dim(L/Z_2(L))=\dim(T/Z_2(T))=c-1$, so $L\in\mathcal C(n,c)$.
\item[(iii)] Independence of the adapted generators and of the chosen central identifications is proved in Lemma~\ref{l:relative-normalization}; extending the resulting isomorphisms by the identity on $A(m-1)$ gives the same conclusion for the direct sums.
\item[(iv)] Pairwise non-isomorphism of the stem representatives follows from Theorem~\ref{t:general-structure}. For arbitrary members, the center dimension determines $m$, and Corollary~\ref{c:general-nonstem} recovers the unique stem summand. Thus the type, the isomorphism class of $I$, and $k$ when present are all determined by the isomorphism type of $L$.
\end{plist}
\end{proof}

\medskip

\begin{example}\label{ex:non-aa-extensions}
Consider the maximal class Lie algebra
\[
 I=\left\langle x,y_1,y_2,y_3,y_4\ \middle|\
 [x,y_1]=y_2,\ [x,y_2]=y_3,\ [x,y_3]=y_4,\ [y_1,y_2]=y_4\right\rangle.
\]
As shown in Remark~\ref{r:non-aa}, $I\in\mathcal C(5,4)\setminus\mathcal C_{\mathrm{aa}}(5,4)$. The choice $w=y_3$ and $v=y_4$ is adapted. The two extensions corresponding to the second and third structural families are
\[
 S_2(I)=\left\langle x,y_1,y_2,y_3,y_4,z\ \middle|\
 \begin{array}{l}
 [x,y_1]=y_2,\ [x,y_2]=y_3,\ [x,y_3]=y_4,\\
 {[y_1,y_2]=y_4,\ [y_1,z]=y_4}
 \end{array}\right\rangle
\]
and
\[
 S_3(I,1)=\left\langle x,y_1,y_2,y_3,y_4,a,b\ \middle|\
 \begin{array}{l}
 [x,y_1]=y_2,\ [x,y_2]=y_3,\ [x,y_3]=y_4,\\
 {[y_1,y_2]=y_4,\ [a,b]=y_4}
 \end{array}\right\rangle.
\]
Thus $S_2(I)\in\mathcal C(6,4)$ and $S_3(I,1)\in\mathcal C(7,4)$. In both cases the center is $\mathbb F y_4$ and the derived subalgebra is $\langle y_2,y_3,y_4\rangle$. Their central quotients are $F_4\oplus A(1)$ and $F_4\oplus A(2)$, respectively. Lemma~\ref{l:relative-uniqueness} shows that neither extension contains an ideal isomorphic to $F_5$. Hence neither belongs to the almost abelian subclass.
\end{example}

\subsection{The almost abelian stem families}
We now specialize Theorem~\ref{t:general-structure} to the standard filiform factor and derive the explicit classification of stem members.
Lemma~\ref{l:aa} identifies the factors that occur in the explicit subclass.

\begin{proof}[Proof of Theorem~\ref{t:filiform-classification}]

\begin{plist}
\item[(i)] First consider the standard filiform Lie algebra $F_{c+1}$ ($c\geq3$) with basis $x,y_1,\ldots,y_c$ and non-zero brackets $[x,y_i]=y_{i+1}$ for $1\leq i\leq c-1$. Its lower central series is $\gamma_j(F_{c+1})=\langle y_j,\ldots,y_c\rangle$ for $2\leq j\leq c$, with $\gamma_{c+1}(F_{c+1})=0$ and $Z(F_{c+1})=\gamma_c(F_{c+1})=\mathbb{F} y_c$. Since $\langle y_1,\ldots,y_c\rangle$ is abelian, the elements $x,y_1$ generate $F_{c+1}$, and $w=y_{c-1}\in\gamma_{c-1}(F_{c+1})\setminus\gamma_c(F_{c+1})$ satisfies $[x,w]=y_c\ne0$ and $[y_1,w]=0$. Thus $(x,y_1,y_{c-1},y_c)$ is an adapted choice for $I=F_{c+1}$ in Theorem~\ref{t:general-structure}. With this choice, the four normalized presentations of Theorem~\ref{t:general-structure} for $I=F_{c+1}$ coincide precisely with the four presentations listed in the theorem:
\[
 T_1(c)=S_1(F_{c+1}),\quad T_2(c)=S_2(F_{c+1}),\quad
 T_3(c,k)=S_3(F_{c+1},k),\quad T_4(c,k)=S_4(F_{c+1},k).
\]

Now let $L\in\mathcal C_{\mathrm{aa}}(n,c)$ be stem. Since $\mathcal C_{\mathrm{aa}}(n,c)\subseteq\mathcal C(n,c)$, Theorem~\ref{t:general-structure} implies that $L$ is isomorphic to $S_1(I)$, $S_2(I)$, $S_3(I,k)$, or $S_4(I,k)$ for some maximal class representative $I$ of dimension $c+1$ (and $k\geq1$ in the last two cases). Because $L\in\mathcal C_{\mathrm{aa}}(n,c)$, Lemma~\ref{l:aa} guarantees that $L$ contains an ideal isomorphic to $F_{c+1}$. Its image under the isomorphism is an ideal of maximal class $c$ in the corresponding representative $S_i(I)$ or $S_i(I,k)$. By Lemma~\ref{l:relative-uniqueness}, every maximal class ideal of class $c$ in that Lie algebra is isomorphic to $I$, whence $I\cong F_{c+1}$. By the independence of the normalized presentations from the choice of representative of the isomorphism class of $I$ (Lemma~\ref{l:relative-normalization}), $L$ is isomorphic to $T_1(c)$, $T_2(c)$, $T_3(c,k)$, or $T_4(c,k)$.

\item[(ii)] Conversely, by Theorem~\ref{t:general-structure} and Lemma~\ref{l:relative-normalization}, each Lie algebra $T$ in the list is a well-defined stem Lie algebra in $\mathcal C(n,c)$ of the stated dimension, and it contains the ideal $\langle x,y_1,\ldots,y_c\rangle\cong F_{c+1}$; hence $T\in\mathcal C_{\mathrm{aa}}(n,c)$ by Lemma~\ref{l:aa}. Since the four families are $S_1(F_{c+1})$, $S_2(F_{c+1})$, $S_3(F_{c+1},k)$, and $S_4(F_{c+1},k)$, Theorem~\ref{t:general-structure} shows that they are pairwise non-isomorphic as $c$, the type, and the admissible parameter $k$ vary.

\item[(iii)] Finally, by Theorem~\ref{t328}, $T_1(c)$ and $T_2(c)$ are capable, whereas by Theorem~\ref{t312} the Lie algebras $T_3(c,k)$ and $T_4(c,k)$ are non-capable because their dimensions are at least $c+3$. The resulting invariants are summarized in Table~\ref{tab:explicit-summary}.
\end{plist}
\end{proof}

\begin{proof}[Proof of Corollary~\ref{c:invariants}]
\begin{plist}
\item[(i)] The defining brackets give $\gamma_2(T)=\langle y_2,\ldots,y_c\rangle$. Bracketing successively with $x$ gives the asserted lower central series because the extra basis vectors centralize $\gamma_2(T)$ and the $y_i$ commute with one another. In particular, $\gamma_{c+1}(T)=0$.
\item[(ii)] To determine $Z(T)$, write an arbitrary element $u\in T$ as
\[
 u=\lambda x+\sum_{i=1}^c\nu_i y_i+\mu z+\sum_{j=1}^k(\alpha_j a_j+\beta_j b_j)
\]
(omitting the terms absent in the given type). If $u\in Z(T)$, then $[x,u]=\sum_{i=1}^{c-1}\nu_i y_{i+1}=0$ forces $\nu_1=\cdots=\nu_{c-1}=0$. Next, $[y_1,u]=-\lambda y_2+\mu y_c=0$; since $c\geq3$, the basis vectors $y_2$ and $y_c$ are distinct, so $\lambda=0$ and (when $z$ is present) $\mu=0$. Finally, whenever $a_j,b_j$ are present, $[a_j,u]=\beta_j y_c=0$ and $[b_j,u]=-\alpha_j y_c=0$ force $\alpha_j=\beta_j=0$ for $1\leq j\leq k$. Hence $Z(T)\subseteq \mathbb{F} y_c$, and the reverse inclusion is immediate, giving $Z(T)=\gamma_c(T)=\mathbb{F} y_c$. Modulo $\mathbb{F} y_c$, all brackets involving $W$ vanish and the images of $x,y_1,\ldots,y_{c-1}$ span a copy of $F_c$, so $T/Z(T)\cong F_c\oplus A(s-c-1)$, where $s=\dim T$.
\item[(iii)] Since $[W,T]\subseteq Z(T)$, we have $W\subseteq Z_2(T)$ and hence $W\subseteq Z_i(T)$ for every $i\geq2$. Write $\overline T=T/Z(T)=\overline I\oplus\overline W$, where $\overline I=\langle\bar x,\bar y_1,\ldots,\bar y_{c-1}\rangle\cong F_c$ has maximal class $c-1$ and $\overline W=(W+Z(T))/Z(T)\cong A(s-c-1)$ is abelian. For $2\leq i\leq c-1$, we have $1\leq i-1\leq c-2$, so the upper central series identity for maximal class Lie algebras gives
\[
 Z_{i-1}(\overline I)=\gamma_{(c-1)-(i-1)+1}(\overline I)=\gamma_{c-i+1}(\overline I)=\langle\bar y_{c-i+1},\ldots,\bar y_{c-1}\rangle,
\]
while $Z_{i-1}(\overline W)=\overline W$. Consequently,
\[
 Z_i(T)/Z(T)=Z_{i-1}(T/Z(T))=Z_{i-1}(\overline I)\oplus\overline W
 =\bigl(\langle y_{c-i+1},\ldots,y_c\rangle+W\bigr)/Z(T).
\]
Taking full preimages in $T$ yields $Z_i(T)=\langle y_{c-i+1},\ldots,y_c\rangle+W$ for $2\leq i\leq c-1$. Since $\operatorname{cl}(T)=c$, we have $Z_c(T)=T$.
\end{plist}
\end{proof}

\medskip
The case of class three gives a short illustration of the presentations and their invariants.

\begin{example}\label{ex:class-three-presentations}
For $c=3$ and $k=1$, the four stem representatives are
\begin{align*}
T_1(3)&=\langle x,y_1,y_2,y_3\mid [x,y_1]=y_2,\ [x,y_2]=y_3\rangle,\\
T_2(3)&=\langle x,y_1,y_2,y_3,z\mid [x,y_1]=y_2,\ [x,y_2]=y_3,\ [y_1,z]=y_3\rangle,\\
T_3(3,1)&=\langle x,y_1,y_2,y_3,a_1,b_1\mid [x,y_1]=y_2,\ [x,y_2]=y_3,\ [a_1,b_1]=y_3\rangle,\\
T_4(3,1)&=\langle x,y_1,y_2,y_3,z,a_1,b_1\mid [x,y_1]=y_2,\ [x,y_2]=y_3,\ [y_1,z]=y_3,\ [a_1,b_1]=y_3\rangle.
\end{align*}
Their dimensions are $4,5,6,7$, and Corollary~\ref{c:mult-explicit} gives multiplier dimensions $2,4,6,10$, respectively. The first two Lie algebras are capable and the last two are non-capable. The presentation also distinguishes Lie algebras of the same total dimension after central summands are added. For example, $T_2(3)\oplus A(2)$ and $T_4(3,1)$ both have dimension seven, but their centers have dimensions three and one, respectively, so they are not isomorphic.
\end{example}

\subsection{Arbitrary members and enumeration}
The stem decomposition allows us to classify all members of the subclass and then count their isomorphism types.

\begin{proof}[Proof of Corollary~\ref{c:filiform-nonstem}]

\begin{plist}
\item[(i)] Let $L\in\mathcal C_{\mathrm{aa}}(n,c)$ and put $m=\dim Z(L)$. By Lemma~\ref{t323}, $L$ admits an internal direct decomposition $L=T\oplus A$, where $T\in\mathcal L(n-m+1,c,1)$ is a stem ideal, $A\cong A(m-1)$ is central abelian, and $Z^*(L)=Z^*(T)$. Since $Z_2(L)=Z_2(T)\oplus A$, we have $\dim(T/Z_2(T))=\dim(L/Z_2(L))=c-1$, so $T\in\mathcal C(n-m+1,c)$. Moreover, by Lemma~\ref{l:aa}, $L$ contains an ideal $I\cong F_{c+1}$, and as shown in the proof of Lemma~\ref{l:aa}, the projection $L\to T$ along $A$ maps $I$ isomorphically onto an ideal of $T$; hence $T\in\mathcal C_{\mathrm{aa}}(n-m+1,c)$. Applying Theorem~\ref{t:filiform-classification} to $T$ shows that $L$ is isomorphic to one of the four listed direct sums of dimension $n$.

\item[(ii)] Conversely, if $T$ is any stem representative of Theorem~\ref{t:filiform-classification} of dimension $s$ and $m\geq1$ satisfies $s+m-1=n$, then $L=T\oplus A(m-1)$ has dimension $n$, class $c$, derived subalgebra $\gamma_2(L)=\gamma_2(T)$ of dimension $c-1$, center $Z(L)=Z(T)\oplus A(m-1)$ of dimension $m$, and second center $Z_2(L)=Z_2(T)\oplus A(m-1)$. Thus $\dim(L/Z_2(L))=\dim(T/Z_2(T))=c-1$. Because the ideal $F_{c+1}$ of $T$ remains an ideal of $L$, Lemma~\ref{l:aa} yields $L\in\mathcal C_{\mathrm{aa}}(n,c)$.

\item[(iii)] For uniqueness, suppose $T\oplus A(m-1)\cong T'\oplus A(m'-1)$, where $T$ and $T'$ are stem representatives from Theorem~\ref{t:filiform-classification}. The total dimension, nilpotency class, and center dimension are isomorphism invariants, so the two Lie algebras have the same $n$, $c$ and $m$. By Lemma~\ref{c24}, the stem summands satisfy $T\cong T'$, and Theorem~\ref{t:filiform-classification} forces $T$ and $T'$ to be the same representative (same type and same parameter $k$ when present). Finally, since $Z^*(L)=Z^*(T)$, capability of $L$ is equivalent to capability of $T$; by Theorem~\ref{t:filiform-classification}, the first two families are capable and the last two are non-capable.
\end{plist}
\end{proof}

\begin{remark}\label{r:quotient-versus-ideal}
The condition that the central quotient have a standard filiform summand is weaker than requiring an almost abelian maximal class ideal in the original Lie algebra. Indeed, the Lie algebra $I$ in Example~\ref{ex:non-aa-extensions} satisfies $I/Z(I)\cong F_4$, but the additional bracket $[y_1,y_2]=y_4$ prevents its maximal class ideal from being almost abelian. Thus $I\in\mathcal C(5,4)\setminus\mathcal C_{\mathrm{aa}}(5,4)$. This explains why the almost abelian hypothesis cannot be read solely from the isomorphism type of $L/Z(L)$.
\end{remark}

The enumeration depends only on the dimension of the stem summand.
\begin{proof}[Proof of Proposition~\ref{p:enumeration}]

\begin{plist}
\item[(i)] The four dimension sets of the stem representatives in Theorem~\ref{t:filiform-classification}, namely $\{c+1\}$, $\{c+2\}$, $\{c+2k+1:k\geq1\}$, and $\{c+2k+2:k\geq1\}$, partition the integers $s\geq c+1$, with exactly one stem isomorphism type in each dimension $s$. In particular, for $s=n\geq c+1$ there is exactly one stem isomorphism type in $\mathcal C_{\mathrm{aa}}(n,c)$.

\item[(ii)] By Corollary~\ref{c:filiform-nonstem}, every member $L\in\mathcal C_{\mathrm{aa}}(n,c)$ with $\dim Z(L)=m$ is uniquely of the form $T\oplus A(m-1)$, where $T\in\mathcal C_{\mathrm{aa}}(s,c)$ is stem of dimension $s=n-m+1$. Since $s$ ranges over the integers satisfying $c+1\leq s\leq n$, the admissible center dimensions are precisely $1\leq m\leq n-c$, and each value of $m$ determines $s$ and hence a unique isomorphism type. This gives $n-c$ isomorphism types in total.

\item[(iii)] Among these, the capable types are precisely those with $s=c+1$ or $s=c+2$ (corresponding to $T_1(c)$ and $T_2(c)$), provided $s\leq n$. Thus there is $1$ capable type when $n=c+1$ and $2$ capable types when $n\geq c+2$, i.e., $\min\{2,n-c\}$ capable types and $(n-c)-\min\{2,n-c\}=\max\{0,n-c-2\}$ non-capable types.
\end{plist}
\end{proof}

\begin{remark}\label{r:class-three}
For $c=3$, every four-dimensional maximal class Lie algebra over $\mathbb F$ is isomorphic to $F_4$. To see this, choose $u\in\gamma_2(L)\setminus\gamma_3(L)$ and then choose $x\in L$ so that $v=[x,u]\ne0$ spans $\gamma_3(L)$. Since $[\gamma_2(L),\gamma_2(L)]\subseteq\gamma_4(L)=0$, we have $x\notin\gamma_2(L)$. Choose $y$ so that the images of $x,y$ form a basis of $L/\gamma_2(L)$. After replacing and rescaling $y$ if necessary, we may assume $[x,y]=u$ modulo $\mathbb Fv$; replacing $u$ by $[x,y]$ removes that central term. If $[y,u]=\lambda v$, replacing $y$ by $y-\lambda x$ gives $[y,u]=0$. The resulting basis has precisely the non-zero brackets $[x,y]=u$ and $[x,u]=v$, which is the presentation of $F_4$. Therefore the maximal class factor occurring in Theorem~\ref{t:general-structure} is necessarily standard filiform, so
\[
 \mathcal C(n,3)=\mathcal C_{\mathrm{aa}}(n,3).
\]
Consequently, Corollary~\ref{c:filiform-nonstem} classifies every member of $\mathcal C(n,3)$ over an arbitrary field, not merely the almost abelian subclass.
\end{remark}

\section{Capability and Schur Multipliers}\label{sec:capability}
We study capability and $t$-capability for members of $\mathcal C(n,c)$, with a complete characterization for the almost abelian subclass. We also determine the Schur multipliers of the four stem families and obtain sharp upper bounds in characteristic different from two.

\subsection{Capability and $t$-capability}
The central product criterion rules out capability in the last two cases of Lemma~\ref{t311}.

\begin{theorem}\label{t312}
Let $T\in\mathcal C(n,c)$ be stem and $n\geq c+3$. Then $T\cong I\dotplus K$ or $T\cong(I\rtimes A)\dotplus K$, where $K\cong H(k)$, $k\geq1$, $I$ is an ideal of maximal class $c$, $\gamma_{2}(I)=\gamma_{2}(T)$, $Z(T)=Z(I)=\gamma_{c}(I)=\gamma_{2}(K)$, and in the second case $A\cong A(1)$ and $[A,I]=Z(T)$. Moreover, $T$ is non-capable.
\end{theorem}

\begin{proof}
Since $T\in\mathcal C(n,c)$ is stem and $n\geq c+3$, Lemma~\ref{t311} rules out types (a) and (b) and yields one of the two central product decompositions $T=J\dotplus K$, where $K\cong H(k)$ ($k\geq1$) and either $J=I$ or $J=I\rtimes A$ with $A\cong A(1)$ and $[A,I]=Z(T)=Z(I)=\gamma_c(I)=\gamma_2(K)$. In both cases $J$ and $K$ are commuting ideals of $T$ whose derived subalgebras satisfy
\[
 0\ne\gamma_c(I)=\gamma_2(K)\subseteq\gamma_2(J)\cap\gamma_2(K).
\]
This is the situation of the central product criterion in \cite[Proposition~2.2]{NJP} (see also \cite[Theorem~3.8]{L4}); we give a direct proof below.

If $T\cong E/Z(E)$ for some Lie algebra $E$, let $\widetilde J$ and $\widetilde K$ denote the full preimages of $J$ and $K$ in $E$. Since $J+K=T$ and both full preimages contain $Z(E)$, their sum is $E$. Since $[J,K]=0$, we have $[\widetilde J,\widetilde K]\subseteq Z(E)$, so the Jacobi identity gives
\[
 [\gamma_2(\widetilde J),\widetilde K]=0\qquad\text{and}\qquad [\gamma_2(\widetilde K),\widetilde J]=0.
\]
Choose a non-zero element $u\in\gamma_2(J)\cap\gamma_2(K)$, and lift $u$ to elements $\tilde u_1\in\gamma_2(\widetilde J)$ and $\tilde u_2\in\gamma_2(\widetilde K)$. Then $\tilde u_1-\tilde u_2\in Z(E)$. Consequently, $\tilde u_1$ commutes with $\widetilde K$ (as $\tilde u_1\in\gamma_2(\widetilde J)$) and also commutes with $\widetilde J$ (as $\tilde u_2\in\gamma_2(\widetilde K)$ and $\tilde u_1-\tilde u_2\in Z(E)$). Since $E=\widetilde J+\widetilde K$, it follows that $\tilde u_1\in Z(E)$, forcing $u=0$, a contradiction.
\end{proof}

For the remaining semidirect form, the exterior square gives a necessary condition on the maximal class ideal.

\begin{proposition}\label{p313}
Let $L=I\rtimes A$ be a stem Lie algebra in $\mathcal L(n,c)$, $c\geq3$, where $I$ is an ideal of maximal class $c$, $A\cong A(1)$ and $[I,A]=Z(L)=Z(I)$. Then:
\begin{plist}
\item[(i)] If $I$ is non-capable, then $Z^*(L)=Z(L)=Z(I)$.
\item[(ii)] If $L$ is capable, then $I$ is capable.
\end{plist}
\end{proposition}

\begin{proof}
\begin{plist}
\item[(i)] Write $A=\mathbb{F} z$ and $Z(I)=\gamma_c(I)=\mathbb{F} y_c$. Suppose that $I$ is non-capable. Since $Z^*(I)\subseteq Z(I)$ and $\dim Z(I)=1$, non-capability of $I$ forces $Z^*(I)=Z(I)=\mathbb{F} y_c$, meaning that $y_c\wedge w=0$ in $I\wedge I$ for all $w\in I$. Applying the canonical homomorphism $I\wedge I\to L\wedge L$ induced by the inclusion $I\hookrightarrow L$, we obtain $y_c\wedge w=0$ in $L\wedge L$ for all $w\in I$.

As in the proof of Lemma~\ref{t310}, choose $y_{c-1}\in\gamma_{c-1}(I)\setminus\gamma_c(I)$ and $x\in I$ such that $[x,y_{c-1}]=y_c$. Since $[I,z]\subseteq Z(I)$, we have $[z,x]\in \mathbb{F} y_c$, and the Jacobi identity gives $[z,\gamma_2(I)]=0$. Because $c\geq3$, we have $y_{c-1}\in\gamma_{c-1}(I)\subseteq\gamma_2(I)$, whence $[z,y_{c-1}]=0$. By the defining relation of the non-abelian exterior square $L\wedge L$ \cite{Ellis},
\[
 z\wedge y_c=z\wedge[x,y_{c-1}]=[z,x]\wedge y_{c-1}-[z,y_{c-1}]\wedge x=0,
\]
since $[z,x]\in \mathbb{F} y_c$ (so $[z,x]\wedge y_{c-1}=0$ as $y_c\wedge I=0$) and $[z,y_{c-1}]=0$. By alternation, $y_c\wedge z=0$ as well. Since $L=I+\mathbb{F} z$, it follows that $y_c\wedge l=0$ for all $l\in L$, so $0\ne y_c\in Z^*(L)$. Since $Z^*(L)\subseteq Z(L)=\mathbb F y_c$, equality follows.
\item[(ii)] If $L$ is capable, then $Z^*(L)=0$. Part (i) excludes non-capability of $I$.
\end{plist}
\end{proof}

By Proposition~\ref{p:intrinsic}, membership in $\mathcal C(n,c)$ is equivalent to the maximal class condition on the stem factor of the central quotient.
The following bound holds for capable Lie algebras.

\begin{lemma}\label{t324}
Let $L\in\mathcal C(n,c)$ be capable and put $m=\dim Z(L)$. Then:
\begin{plist}
\item[(i)]
\[
 c\leq n-m\leq c+1.
\]
\item[(ii)] Its stem summand is either a capable ideal of maximal class $c$ or a capable semidirect product of such an ideal by a one-dimensional abelian Lie algebra as in Lemma~\ref{t311}(b).
\item[(iii)] Both bounds are attained for every $c\geq3$.
\end{plist}
\end{lemma}

\begin{proof}
\begin{plist}
\item[(i)] By Lemma~\ref{t323}, which applies the stem decomposition of Lemma~\ref{c24}, $L$ admits an internal direct decomposition $L=T\oplus A$, where $T\in\mathcal L(n-m+1,c,1)$ is stem, $A\cong A(m-1)$ is central abelian, and $Z^*(L)=Z^*(T)$. In particular, $T$ is capable. Since $Z_2(L)=Z_2(T)\oplus A$, we have
\[
 \dim(T/Z_2(T))=\dim(L/Z_2(L))=c-1,
\]
so $T\in\mathcal C(n-m+1,c)$. By Lemma~\ref{l34} we have $\dim T\geq c+1$, and because $T$ is capable, Theorem~\ref{t312} forces $\dim T\leq c+2$. Substituting $\dim T=n-m+1$ gives $c\leq n-m\leq c+1$.
\item[(ii)] The structural description of $T$ then follows from Lemma~\ref{t311}(a),(b) together with Proposition~\ref{p313}.

\item[(iii)] For every $c\geq3$, the two capable stem Lie algebras $F_{c+1}$ and $F_{c+1}\rtimes A_1$ constructed in Theorem~\ref{t328} have dimensions $c+1$ and $c+2$ and one-dimensional center, so they attain the lower and upper bounds $n-m=c$ and $n-m=c+1$, respectively.
\end{plist}
\end{proof}

For $c=2$, the classification in Section~\ref{sec:prelim} gives $n-m=2$ for every capable member of $\mathcal L(n,2)$. For $c\geq3$, Lemma~\ref{t324} gives a necessary dimension restriction for members of $\mathcal C(n,c)$; Proposition~\ref{p313} gives a necessary condition on the semidirect factor.

\begin{corollary}\label{c325}
Let $L\in\mathcal C(n,c)$. If $\dim(L/Z(L))>c+1$, then $L$ is non-capable.
\end{corollary}

\begin{proof}
This is an immediate consequence of Lemma~\ref{t324}.
\end{proof}

If $t\geq2$ and $L$ is $t$-capable, say $L\cong E/Z_t(E)$, then the quotient identity
\[
 L\cong\frac{E/Z_{t-1}(E)}{Z(E/Z_{t-1}(E))}
\]
implies that $L$ is capable. Moreover, $L\cong(E/Z(E))/Z_{t-1}(E/Z(E))$, so $L$ is also $(t-1)$-capable.

\begin{lemma}\label{p326}
Let $d\geq2$ and let $L\cong F_d$ be a standard filiform Lie algebra of dimension $d$. For every integer $t\geq1$, the standard filiform Lie algebra $F_{d+t}$ satisfies $L\cong F_{d+t}/Z_t(F_{d+t})$. In particular, $L$ is $t$-capable.
\end{lemma}

\begin{proof}
The standard filiform Lie algebra $F_{d+t}$ has basis $x,y_1,\ldots,y_{d+t-1}$, non-zero brackets $[x,y_i]=y_{i+1}$ ($1\leq i\leq d+t-2$), and maximal class $c'=d+t-1$. Since $d\geq2$, we have $1\leq t\leq c'-1$ (with $t=c'-1$ when $d=2$). By the upper central series identity for maximal class Lie algebras (see \cite{Bosko}),
\[
 Z_t(F_{d+t})=\gamma_{c'-t+1}(F_{d+t})=\gamma_d(F_{d+t})=\langle y_d,\ldots,y_{d+t-1}\rangle.
\]
Hence the quotient $F_{d+t}/Z_t(F_{d+t})$ has basis $\bar x,\bar y_1,\ldots,\bar y_{d-1}$ with the only non-zero brackets $[\bar x,\bar y_i]=\bar y_{i+1}$ for $1\leq i\leq d-2$ (all brackets zero when $d=2$, giving $A(2)=F_2$). Thus $F_{d+t}/Z_t(F_{d+t})\cong F_d\cong L$, so $L$ is $t$-capable.
\end{proof}

\begin{corollary}\label{c327}
Every standard filiform Lie algebra of dimension at least two is $t$-capable for all $t\geq1$.
\end{corollary}

\begin{proof}
This follows immediately from Lemma~\ref{p326}.
\end{proof}

For an almost abelian maximal class ideal, the necessary restriction on the stem dimension leads to a complete capability criterion.

\begin{theorem}\label{t328}
Let $L\in\mathcal C_{\mathrm{aa}}(n,c)$ be stem. Then $L$ is capable if and only if one of the following holds:
\begin{enumerate}
\item[(a)] $L\cong F_{c+1}$.
\item[(b)] $L\cong F_{c+1}\rtimes A_1$, where $A_1=\langle z\rangle\cong A(1)$, with presentation
\[
 F_{c+1}\rtimes A_1=
 \left\langle x,y_1,\ldots,y_c,z\ \middle| \begin{array}{l}
 [x,y_i]=y_{i+1}\ (1\leq i\leq c-1),\\
 {[y_1,z]=y_c}
 \end{array}\right\rangle.
\]
All other brackets of basis elements, apart from those determined by alternation, are zero.
\end{enumerate}
\end{theorem}

\begin{proof}
Suppose first that $L\in\mathcal C_{\mathrm{aa}}(n,c)$ is stem and capable. By Theorem~\ref{t312}, we have $n\leq c+2$, so Lemma~\ref{t311} shows that either $L=I$ or $L=I\rtimes A_1$ for a maximal class ideal $I$ of class $c$ and a one-dimensional abelian subalgebra $A_1$ with $[I,A_1]=Z(L)=Z(I)$. On the other hand, since $L\in\mathcal C_{\mathrm{aa}}(n,c)$, Lemma~\ref{l:aa} gives an ideal $J\cong F_{c+1}$ of $L$. By Lemma~\ref{l:relative-normalization}, $L$ is isomorphic to $S_1(I)$ or $S_2(I)$, and by Lemma~\ref{l:relative-uniqueness} every maximal class ideal of class $c$ in either Lie algebra is isomorphic to $I$; hence $I\cong J\cong F_{c+1}$. Choosing the standard filiform basis $x,y_1,\ldots,y_c$ of $I\cong F_{c+1}$ (for which $(x,y_1,y_{c-1},y_c)$ is an adapted choice), Lemma~\ref{l:relative-normalization} yields either $L\cong F_{c+1}$ or $L\cong S_2(F_{c+1})$, which has precisely the stated presentation for $F_{c+1}\rtimes A_1$.

Conversely, $F_{c+1}$ is capable by Lemma~\ref{p326}, and it is clearly stem in $\mathcal C_{\mathrm{aa}}(c+1,c)$. For the second Lie algebra $S=F_{c+1}\rtimes A_1=S_2(F_{c+1})$, Lemma~\ref{l:relative-normalization} and Lemma~\ref{l:aa} show that $S$ is a stem member of $\mathcal C_{\mathrm{aa}}(c+2,c)$. To prove that $S$ is capable, define an alternating bilinear bracket on the $(c+3)$-dimensional $\mathbb{F}$-vector space $H$ with basis $x,y_1,\ldots,y_{c+1},z$ by setting
\[
 [x,y_i]=y_{i+1}\quad(1\leq i\leq c),\qquad
 [y_1,z]=y_c,\qquad [y_2,z]=y_{c+1},
\]
with all other brackets zero, subject to alternation. To verify the Jacobi identity, it suffices to consider triples of distinct basis vectors. Because $\langle y_1,\ldots,y_{c+1}\rangle$ is abelian and all brackets lie inside this subspace, every triple containing at least two elements $y_i,y_j$ satisfies the Jacobi identity automatically. Since $[x,z]=0$, the only remaining triples are $(x,y_i,z)$ ($1\leq i\leq c+1$), for which the Jacobi identity reduces to $[[x,y_i],z]=[x,[y_i,z]]$. For $i=1$, both sides equal $y_{c+1}$; for $i=2$, both sides vanish since $[y_3,z]=0$ and $[x,y_{c+1}]=0$; and for $3\leq i\leq c+1$, both sides vanish immediately. Thus $H$ is a Lie algebra over $\mathbb{F}$ in every characteristic.

Now write an arbitrary element $h\in Z(H)$ as $h=\lambda x+\mu z+\sum_{i=1}^{c+1}\nu_i y_i$. From $[x,h]=\sum_{i=1}^c\nu_i y_{i+1}=0$ we obtain $\nu_1=\cdots=\nu_c=0$. Next, $[y_1,h]=-\lambda y_2+\mu y_c=0$; because $c\geq3$, the basis vectors $y_2$ and $y_c$ are distinct, so $\lambda=\mu=0$. Hence $Z(H)\subseteq \mathbb{F} y_{c+1}$, and the reverse inclusion is immediate, giving $Z(H)=\mathbb{F} y_{c+1}$. In the quotient $H/Z(H)$, the images $\bar x,\bar y_1,\ldots,\bar y_c,\bar z$ form a basis whose only non-zero brackets are $[\bar x,\bar y_i]=\bar y_{i+1}$ ($1\leq i\leq c-1$) and $[\bar y_1,\bar z]=\bar y_c$. Therefore $H/Z(H)\cong F_{c+1}\rtimes A_1$, proving that $F_{c+1}\rtimes A_1$ is capable.
\end{proof}

By Lemma~\ref{t323}, the capability criterion extends to abelian direct sums. The almost abelian ideal condition cannot be replaced by a condition on the central quotient alone, as the example in Section~\ref{sec:structure} and the capable Lie algebra $L_{5,6}$ in \cite[Lemma~3.10]{L4} illustrate.

We extend these central quotient constructions to Lie algebras with an abelian direct summand, with $t$ independent of the nilpotency class $c$.
\begin{proof}[Proof of Theorem~\ref{t:higher-all}]
The equivalence (i)$\Leftrightarrow$(iv) follows from Corollary~\ref{c:filiform-nonstem}, while the implications (iii)$\Rightarrow$(ii)$\Rightarrow$(i) follow from the definition of $t$-capability and the upper central quotient identity noted before Lemma~\ref{p326}.

\smallskip\noindent\emph{Construction of $E$.}
To prove (iv)$\Rightarrow$(iii), fix $t\geq1$ and put $r=m-1\geq0$. Let $B$ be the abelian Lie algebra with basis
\[
 y_1,\ldots,y_{c+t},\qquad w_{j,1},\ldots,w_{j,t+1}\quad(1\leq j\leq r).
\]
There are no $w$-chains when $r=0$. Define $D:B\to B$ by sending each basis vector to its successor in the corresponding chain and sending its last vector to zero. Thus $D(y_i)=y_{i+1}$ for $1\leq i<c+t$, $D(y_{c+t})=0$, $D(w_{j,l})=w_{j,l+1}$ for $1\leq l<t+1$, and $D(w_{j,t+1})=0$. Let $P:B\to B$ be the projection onto the span of the $y$-chain along the sum of the $w$-chains. The chain spans form a direct sum of vector spaces. Both subspaces are $D$-invariant, so $PD=DP$.

In the first case of (iv), let $X=\mathbb{F} x$ be abelian and define $\rho(x)=D$. In the second case, let $X=\mathbb{F} x+\mathbb{F} z$ be a two-dimensional abelian Lie algebra and define
\[
 \rho(x)=D,\qquad \rho(z)=-D^{c-1}P.
\]
Extend $\rho$ linearly to $X$. Since $B$ is abelian, every linear endomorphism of $B$ is a derivation. In the second case,
\[
 [\rho(x),\rho(z)]=-D^cP+D^{c-1}PD=0=\rho([x,z]).
\]
Thus $\rho:X\to\operatorname{Der}(B)$ is a Lie algebra homomorphism in both cases. The semidirect product $E=B\rtimes X$ has bracket
\[
 [b+u,b'+u']=\rho(u)b'-\rho(u')b
 \quad(b,b'\in B,\ u,u'\in X).
\]
This bracket is alternating and satisfies the Jacobi identity in every characteristic. In particular, $[x,b]=D(b)$; when $z$ is present, $[y_i,z]=y_{i+c-1}$ for $i+c-1\leq c+t$ and is zero otherwise, and $[z,w_{j,l}]=0$. All brackets within $B$ and within $X$ vanish. Since $[E,E]\subseteq D(B)$ and $[D^a(B),E]\subseteq D^{a+1}(B)$ for $a\geq1$, nilpotency of $D$ also implies that $E$ is nilpotent.

\smallskip\noindent\emph{Determination of the upper central series.}
For $0\leq h\leq t$, put $B_h=\ker(D^h)$, where $D^0$ is the identity. In terms of the chains, this gives
\[
 B_h=\langle y_i:c+t-h<i\leq c+t\rangle
 \oplus\bigoplus_{j=1}^r\langle w_{j,l}:t+1-h<l\leq t+1\rangle.
\]
The spans of empty sets are zero, so $B_0=0$. For $1\leq h\leq t$, the definition yields $D^{-1}(B_{h-1})=B_h$, where $D^{-1}$ denotes the inverse image of a subspace. Both $D$ and $P$ preserve each $B_h$, and $D(B_h)\subseteq B_{h-1}$. We prove by induction that $Z_h(E)=B_h$ for every $0\leq h\leq t$.

The assertion at $h=0$ follows from $Z_0(E)=0$. Suppose $1\leq h\leq t$ and $Z_{h-1}(E)=B_{h-1}$. For $b\in B_h$, we have $[b,B]=0$ and $[x,b]=D(b)\in B_{h-1}$. If $z$ is present, then $[z,b]=-D^{c-1}Pb=-D^{c-2}PD(b)\in B_{h-1}$, since $D(b)\in B_{h-1}$ and $B_{h-1}$ is invariant under $P$ and $D$. Hence $[B_h,E]\subseteq Z_{h-1}(E)$, proving $B_h\subseteq Z_h(E)$.

Conversely, write $u\in Z_h(E)$ as $u=\alpha x+b$ or $u=\alpha x+\beta z+b$, respectively, with $b\in B$. In the first case $[u,y_1]=\alpha y_2$; in the second it is $\alpha y_2-\beta y_c$. This bracket lies in $B_{h-1}$. For every $1\leq h\leq t$, the $y$-indices in $B_{h-1}$ satisfy $i>c+t-h+1\geq c+1$. In particular, neither $y_2$ nor $y_c$ belongs to that span, and their images are independent modulo $B_{h-1}$ because $c\geq3$. Thus $\alpha=0$ and, in the second case, $\beta=0$. Now $u=b\in B$ and $[x,b]=D(b)\in B_{h-1}$ give $b\in D^{-1}(B_{h-1})=B_h$. This proves the reverse inclusion and completes the induction.

\smallskip\noindent\emph{Identification of the quotient.}
At $h=t$ the formula gives
\[
 Z_t(E)=\langle y_{c+1},\ldots,y_{c+t}\rangle
 \oplus\bigoplus_{j=1}^r\langle w_{j,2},\ldots,w_{j,t+1}\rangle.
\]
This subspace is spanned by distinct basis vectors, so the images of $x,y_1,\ldots,y_c,w_{1,1},\ldots,w_{r,1}$, together with $z$ in the second case, form a basis of $E/Z_t(E)$. The images of the $w_{j,1}$ are central: their brackets with $x$ are killed by the quotient, their brackets with $z$ vanish when $z$ is present, and they commute with $B$. The remaining non-zero brackets are precisely
\[
 [\bar x,\bar y_i]=\bar y_{i+1}\quad(1\leq i<c),
 \qquad [\bar y_1,\bar z]=\bar y_c\quad\text{in the second case}.
\]
Indeed, $[x,y_c]=y_{c+1}\in Z_t(E)$, and for $i\geq2$ each $[y_i,z]$ is either zero or a basis vector of index at least $c+1$, which is killed in the quotient. All remaining brackets are zero by the construction. The linear map sending the displayed quotient basis to the corresponding presentation basis of $T_1(c)\oplus A(r)$ or $T_2(c)\oplus A(r)$ is bijective and preserves every basis bracket, hence is a Lie algebra isomorphism. Consequently $L\cong E/Z_t(E)$ in both cases. Since $t$ was arbitrary, $L$ is $t$-capable for every $t\geq1$.
\end{proof}

We use the free presentation criterion in Lemma~\ref{lem:higher-free} and the monotonicity of the epicenters of successive orders.

\begin{proof}[Proof of Corollary~\ref{c:epicentre}]
Write $L=T\oplus A(m-1)$ by Lemma~\ref{t323}. Then $Z^*(L)=Z^*(T)\subseteq Z(T)=\gamma_c(T)=\gamma_c(L)$, which has dimension one. If $L$ is capable, Theorem~\ref{t:higher-all} gives $Z_t^*(L)=0$ for every $t\geq1$. Otherwise $Z^*(L)=\gamma_c(L)$, so $\gamma_c(L)\subseteq Z_t^*(L)$. By Corollary~\ref{c:invariants}, $L/\gamma_c(L)\cong F_c\oplus A(n-c-1)$. This quotient is $t$-capable for every $t\geq1$: for $c\geq4$ this follows from Theorem~\ref{t:higher-all}, and for $c=3$ the first chain construction in its proof applies with filiform class two. Indeed, use an abelian space with one chain of length $2+t$ and $n-c-1$ further chains of length $t+1$, acted on by the shift derivation. As in that construction, the $t$th center is the kernel of the $t$th power of the shift on the abelian space: a vector with non-zero coefficient of the acting generator has a non-zero $t$-fold bracket with the first vector of the long chain and subsequent acting generators. The quotient has one chain of length two and the remaining chains of length one, giving $F_3\oplus A(n-c-1)$. By the minimality of $Z_t^*(L)$ we obtain $Z_t^*(L)\subseteq\gamma_c(L)$, as required.
\end{proof}

Table~\ref{tab:capability-epicenters} summarizes the epicenters of the four explicit stem families. The same values hold after adjoining any abelian direct summand, by Corollary~\ref{c:epicentre}.
\begin{table}[htbp]
\centering\small
\caption{Capability and epicenters of the explicit stem families.}\label{tab:capability-epicenters}
\begin{tabular}{lccc}
\toprule
$T$ & $Z(T)$ & $Z_t^*(T)$ ($t\geq1$) & Capable\\
\midrule
$T_1(c)$ & $\mathbb F y_c$ & $0$ & Yes\\
$T_2(c)$ & $\mathbb F y_c$ & $0$ & Yes\\
$T_3(c,k)$ & $\mathbb F y_c$ & $\mathbb F y_c$ & No\\
$T_4(c,k)$ & $\mathbb F y_c$ & $\mathbb F y_c$ & No\\
\bottomrule
\end{tabular}
\end{table}

The almost abelian assumption in Theorem~\ref{t:higher-all} cannot be dropped, even if the characteristic of the field is restricted. 

\begin{proposition}\label{p:all-char-counterexamples}
Over every field $\mathbb{F}$ there exists a capable Lie algebra $L\in\mathcal C(n,c)$ that is not $2$-capable. The following three multiplication tables give such Lie algebras. In each table, $e_1,\ldots,e_d$ is a basis, $[e_1,e_i]=e_{i+1}$ for $2\leq i<d$, and the remaining non-zero brackets are listed below.
\begin{plist}
\item[(i)] If $\operatorname{char}\mathbb F\ne2,3$, let $L_1$ have dimension $d=9$ and the additional brackets
\begin{align*}
 [e_2,e_3]&=e_5,& [e_2,e_4]&=e_6,& [e_2,e_6]&=-e_8,\\
 [e_2,e_7]&=-e_9,& [e_3,e_4]&=e_7,& [e_3,e_5]&=e_8,\\
 [e_4,e_5]&=e_9.&&&&
\end{align*}
\item[(ii)] If $\operatorname{char}\mathbb F=3$, let $L_2$ have dimension $d=9$ and the additional brackets
\begin{align*}
 [e_2,e_3]&=e_5,&[e_2,e_4]&=e_6,&[e_2,e_5]&=-e_8,\\
 [e_2,e_6]&=-e_8+e_9,&[e_2,e_7]&=-e_9,&[e_3,e_4]&=e_7+e_8,\\
 [e_3,e_5]&=e_8+e_9,&[e_4,e_5]&=e_9.&&
\end{align*}
\item[(iii)] If $\operatorname{char}\mathbb F=2$, let $L_3$ have dimension $d=10$ and the additional brackets
\begin{align*}
 [e_2,e_3]&=e_4+e_8,&[e_2,e_4]&=e_5+e_9,&[e_2,e_5]&=e_9,\\
 [e_2,e_6]&=e_7,&[e_2,e_8]&=e_9,&[e_2,e_9]&=e_{10},\\
 [e_3,e_4]&=e_6+e_9+e_{10},&[e_3,e_5]&=e_7+e_{10},&[e_3,e_6]&=e_8,\\
 [e_3,e_7]&=e_9,&[e_4,e_7]&=e_{10},&[e_5,e_6]&=e_{10}.
\end{align*}
\end{plist}
All unlisted brackets are zero, subject to alternation. In each case $L=L_i$ belongs to $\mathcal C(d,d-1)$ and satisfies $Z^*(L)=0$ and $Z_2^*(L)=Z(L)=\mathbb F e_d\ne0$.
\end{proposition}

\begin{proof}
\emph{Membership in $\mathcal C(d,d-1)$.} Let $L$ be the Lie algebra in the applicable characteristic. The following structural observations apply once the Jacobi identity has been verified in the respective cases below. All non-zero additional brackets have index strictly greater than either input index. Consequently, the chain relations give $\gamma_i(L)=\langle e_{i+1},\ldots,e_d\rangle$ for $2\leq i<d$, and $\gamma_d(L)=0$. Commuting with $e_1$ and then with $e_2$ gives $Z(L)=\mathbb{F} e_d$; applying the same argument modulo $\mathbb{F} e_d$ gives $Z_2(L)=\langle e_{d-1},e_d\rangle$. Thus $L\in\mathcal C(d,d-1)$. Since $[e_3,e_4]\ne0$, its derived subalgebra is non-abelian, so it lies outside $\mathcal C_{\mathrm{aa}}(d,d-1)$.

For each free presentation $L=F/R$ below, put $C=F/[R,F]$ and $D=F/[R,F,F]$. The kernel of $D\to C$ is central, so the alternating bilinear bracket of arbitrary lifts defines a linear map $\beta:\Lambda^2 C\to D$, $v\wedge_{\mathbb F}w\mapsto[\widetilde v,\widetilde w]$, independent of the lifts. For $v,w,s\in C$ write $J(v,w,s)=[v,w]\wedge_{\mathbb F}s+[w,s]\wedge_{\mathbb F}v+[s,v]\wedge_{\mathbb F}w$. For the elements $y_i$ of $C$ introduced in each case, write $J_{ijk}=J(y_i,y_j,y_k)$. The Jacobi identity implies $\beta(J(v,w,s))=0$. The notation $\wedge_{\mathbb F}$ denotes the ordinary exterior product of vector spaces. 

\emph{Case (i): characteristic different from two and three.}
\emph{Capability.} Let $H$ have basis $h_1,\ldots,h_{10}$, the brackets of $L_1$ (with $e_i$ replaced by $h_i$), and the additional brackets
\[
 [h_1,h_9]=h_{10},\qquad [h_3,h_7]=-h_{10},\qquad [h_4,h_6]=h_{10}.
\]
All other brackets are zero, subject to alternation. For the multiplication table of $L_1$, the only increasing triples with a non-zero individual cyclic Jacobi term are \(\begin{gathered}(1,2,3),\,(1,2,4),\,(1,2,5),\,(1,2,6),\,(1,3,4),\\(1,3,5),\,(2,3,4)\end{gathered}\). Substitution gives zero for each cyclic sum; all other triples have three zero terms. The central corrections define an alternating form $\omega$. The triples with non-zero cocycle terms, grouped by their values, are $(1,2,7)$ with values $(-1,1,0)$; $(1,3,6)$ with values $(1,0,-1)$; $(1,4,5)$ with values $(0,-1,1)$. Each sum vanishes in the given characteristic. Thus $H$ satisfies Jacobi. If $z=\sum_i\alpha_i h_i\in Z(H)$, then $[h_1,z]=0$ gives $\alpha_2=\cdots=\alpha_9=0$, and $[z,h_2]=0$ gives $\alpha_1=0$. Thus $Z(H)=\mathbb F h_{10}$ and $H/Z(H)\cong L_1$. Hence $Z^*(L_1)=0$. 

\emph{The inclusion $Z_2^*(L_1)\subseteq Z(L_1)$.} By Lemma~\ref{lem:higher-free}(iii),
\[
 Z_2^*(L_1)\subseteq Z(L_1)=\mathbb F e_9.
\]
\emph{The reverse inclusion.} Write $L_1=F/R$, with $F$ free on $x_1,x_2$, and set $x_{i+1}=[x_1,x_i]$ for $2\leq i\leq8$. Put $C=F/[R,F]$ and $D=F/[R,F,F]$, and write $y_i$ for the image of $x_i$ in $C$. Define the central elements
\[
 p=[y_2,y_3]-y_5,\quad q=[y_3,y_4]-y_7,\quad a=[y_9,y_1],\quad b=[y_9,y_2].
\]
All deviations from the relations of $L_1$ are central in $C$. Applying $\operatorname{ad}(y_1)$ to the relations for $[y_2,y_3]$, $[y_2,y_4]$, $[y_3,y_4]$ and $[y_2,y_5]$ successively gives
\[
 [y_2,y_4]=y_6,\quad [y_2,y_5]=-q,\quad [y_3,y_5]=y_8,\quad [y_2,y_6]=-y_8.
\]
Write $[y_2,y_7]=-y_9+r$ with $r$ central. Applying the same derivation to $[y_2,y_6]$ and $[y_3,y_5]$ gives $[y_3,y_6]=-r$ and $[y_4,y_5]=y_9+r$. The Jacobi identity for $y_2,y_3,y_4$ gives $0=(-y_9+r)+r+(y_9+r)=3r$, so $r=0$. Applying the derivation to $[y_4,y_5]$, $[y_3,y_6]$, $[y_2,y_7]$, $[y_2,y_8]$, $[y_3,y_7]$ and $[y_4,y_6]$, in that order, gives
\begin{align*}
 [y_4,y_6]&=-a,&[y_3,y_7]&=a,&[y_2,y_8]&=0,\\
 [y_3,y_8]&=b,&[y_4,y_7]&=-b,&[y_5,y_6]&=b.
\end{align*}
Since $a,b$ are central, applying $\operatorname{ad}(y_1)$ to $[y_2,y_9]=-b$ gives $[y_3,y_9]=0$, and applying it to $[y_3,y_8]=b$ gives $[y_4,y_8]=0$. Direct expansion of the preceding relations yields
\begin{align*}
2a\wedge_{\mathbb F}y_1&=J_{137}-J_{146}+J(y_1,y_5,p)+J_{236},\\
3a\wedge_{\mathbb F}y_2&=J_{129}+J_{138}-J_{147}-J_{156}+2J(y_1,y_6,p)+2J_{237},\\
6b\wedge_{\mathbb F}y_1&=-J_{129}+2J_{138}-2J_{147}+J_{156}+J(y_1,y_6,p)+J_{237},\\
b\wedge_{\mathbb F}y_2&=J(y_1,y_2,a)+J_{139}-J_{148}+J(y_1,y_7,p)+J_{238}.
\end{align*}
Applying $\beta$ to the four identities and using the invertibility of two and three, we obtain
\[
 [x_9,x_i,x_j]\in[R,F,F]\qquad(i,j\in\{1,2\}).
\]
By Lemma~\ref{lem:higher-free}(ii), $e_9\in Z_2^*(L_1)$. Hence $Z_2^*(L_1)=Z(L_1)=\mathbb F e_9\ne0$, as required.

\emph{Case (ii): characteristic three.}
\emph{Capability.} Let $H$ have basis $h_1,\ldots,h_{10}$, the brackets of $L_2$ with $e_i$ replaced by $h_i$, and the additional brackets
\[
[h_2,h_9]=-h_{10},\quad [h_3,h_8]=h_{10},\quad
[h_4,h_7]=-h_{10},\quad [h_5,h_6]=h_{10}.
\]
All other brackets are zero, subject to alternation. For the multiplication table of $L_2$, the only increasing triples with a non-zero individual cyclic Jacobi term are \(\begin{gathered}(1,2,3),\,(1,2,4),\,(1,2,5),\,(1,2,6),\,(1,3,4),\\(1,3,5),\,(2,3,4)\end{gathered}\). Substitution gives zero for each cyclic sum; all other triples have three zero terms. The central corrections define an alternating form $\omega$. The triples with non-zero cocycle terms, grouped by their values, are $(1,2,8),(1,4,6),(2,3,6)$ with values $(1,0,2)$; $(1,3,7)$ with values $(2,0,1)$; $(2,3,5)$ with values $(0,1,2)$; $(2,4,5)$ with values $(2,1,0)$. Each sum vanishes in the given characteristic. Thus $H$ satisfies Jacobi. If $z=\sum_i\alpha_i h_i\in Z(H)$, then $[h_1,z]=0$ gives $\alpha_2=\cdots=\alpha_8=0$, while $[z,h_2]=\alpha_1h_3+\alpha_9h_{10}=0$ gives $\alpha_1=\alpha_9=0$. Thus $Z(H)=\mathbb F h_{10}$ and $H/Z(H)\cong L_2$. Hence $Z^*(L_2)=0$.

\emph{The inclusion $Z_2^*(L_2)\subseteq Z(L_2)$.} By Lemma~\ref{lem:higher-free}(iii),
\[
Z_2^*(L_2)\subseteq Z(L_2)=\mathbb F e_9.
\]
\emph{The reverse inclusion.} Write $L_2=F/R$, with $F$ free on $x_1,x_2$, and define $x_{i+1}=[x_1,x_i]$ for $2\leq i\leq8$. Put $C=F/[R,F]$ and $D=F/[R,F,F]$, and denote the image of $x_i$ in $C$ by $y_i$. Since $R/[R,F]\subseteq Z(C)$, the elements
\begin{align*}
p&=[y_2,y_3]-y_5,&q&=[y_2,y_5]+y_8,&r&=[y_3,y_6],\\
a&=[y_9,y_1],&b&=[y_9,y_2]
\end{align*}
are central in $C$. Applying $\operatorname{ad}(y_1)$ successively to the defining relations gives
\begin{align*}
[y_2,y_4]&=y_6,&[y_3,y_4]&=y_7+y_8-q,\\
[y_3,y_5]&=y_8+y_9,&[y_2,y_6]&=-y_8+y_9,\\
[y_2,y_7]&=-y_9-a-r,&[y_4,y_5]&=y_9-a-r.
\end{align*}
The fourth equality uses $-2=1$ in characteristic three. Applying the same derivation to $[y_4,y_5]$, $[y_3,y_6]$ and $[y_2,y_7]$, respectively, yields
\[
[y_4,y_6]=-a,\qquad [y_3,y_7]=a,\qquad [y_2,y_8]=0.
\]
The Jacobi identity for $y_2,y_3,y_4$ now gives
\begin{align*}
0&=[y_2,y_7+y_8-q]-[y_3,y_6]+[y_4,y_5+p]\\
 &=(-y_9-a-r)-r+(y_9-a-r)=-2a-3r=a.
\end{align*}
Thus $a=0$, so $[x_9,x_1,x_i]\in[R,F,F]$ for $i=1,2$.
Applying $\operatorname{ad}(y_1)$ to $[y_2,y_8]$, $[y_3,y_7]$, $[y_4,y_6]$, $[y_2,y_9]$ and $[y_3,y_8]$ gives, respectively,
\begin{align*}
[y_3,y_8]&=b,&[y_4,y_7]&=-b,&[y_5,y_6]&=b,\\
[y_3,y_9]&=0,&[y_4,y_8]&=0.
\end{align*}
Using the notation $J(v,w,s)$ and $J_{ijk}$ introduced above, direct expansion gives
\begin{align*}
J_{129}&=y_3\wedge_{\mathbb F}y_9-b\wedge_{\mathbb F}y_1,\\
J_{138}&=y_4\wedge_{\mathbb F}y_8+b\wedge_{\mathbb F}y_1+y_3\wedge_{\mathbb F}y_9,\\
J_{147}&=y_5\wedge_{\mathbb F}y_7-b\wedge_{\mathbb F}y_1+y_4\wedge_{\mathbb F}y_8,\\
J_{156}&=b\wedge_{\mathbb F}y_1+y_5\wedge_{\mathbb F}y_7.
\end{align*}
Since $4=1$ in $\mathbb F$, these imply
\[
b\wedge_{\mathbb F}y_1=-J_{129}+J_{138}-J_{147}+J_{156}.
\]
Furthermore,
\begin{align*}
J_{139}&=y_4\wedge_{\mathbb F}y_9,\\
J_{148}&=y_5\wedge_{\mathbb F}y_8+y_4\wedge_{\mathbb F}y_9,\\
J_{238}&=(y_5+p)\wedge_{\mathbb F}y_8+b\wedge_{\mathbb F}y_2.
\end{align*}
As $p$ is central, $J(y_1,y_7,p)=y_8\wedge_{\mathbb F}p$. Hence
\[
b\wedge_{\mathbb F}y_2=J_{139}-J_{148}+J(y_1,y_7,p)+J_{238}.
\]
Applying $\beta$ to the two identities for $b$ yields $[x_9,x_2,x_i]\in[R,F,F]$ for $i=1,2$. Together with the relations for $a$, Lemma~\ref{lem:higher-free}(ii) gives $e_9\in Z_2^*(L_2)$. Therefore
\[
Z_2^*(L_2)=Z(L_2)=\mathbb F e_9\ne0.
\]
Thus $L_2$ is capable but not $2$-capable.

\emph{Case (iii): characteristic two.} Write $L=L_3$. In characteristic two, alternation gives $[u,v]=[v,u]$ and $[u,u]=0$, and likewise $u\wedge_{\mathbb F}v=v\wedge_{\mathbb F}u$ and $u\wedge_{\mathbb F}u=0$ for the ordinary exterior product.

\emph{Capability.} Let $H$ have basis $h_1,\ldots,h_{11}$, with non-zero brackets
\begin{align*}
[h_1,h_i]&=h_{i+1}\quad(2\le i\le10),\\
[h_2,h_3]&=h_4+h_8,&[h_2,h_4]&=h_5+h_9,\\
[h_2,h_5]&=h_9,&[h_2,h_6]&=h_7+h_{11},\\
[h_2,h_8]&=h_9,&[h_2,h_9]&=h_{10}+h_{11},\\
[h_2,h_{10}]&=h_{11},&[h_3,h_4]&=h_6+h_9+h_{10},\\
[h_3,h_5]&=h_7+h_{10}+h_{11},&[h_3,h_6]&=h_8,\\
[h_3,h_7]&=h_9,&[h_3,h_8]&=h_{11},\\
[h_4,h_5]&=h_{11},&[h_4,h_7]&=h_{10}+h_{11},\\
[h_5,h_6]&=h_{10}+h_{11},&[h_5,h_7]&=h_{11}.
\end{align*}
All other brackets are zero, subject to alternation. For the multiplication table of $L_3$, the only increasing triples with a non-zero individual cyclic Jacobi term are \(\begin{gathered}(1,2,3),\,(1,2,4),\,(1,2,5),\,(1,2,6),\,(1,2,7),\\(1,2,8),\,(1,3,4),\,(1,3,5),\,(1,3,6),\,(1,3,7),\\(1,4,6),\,(2,3,4),\,(2,3,6),\,(2,3,7),\,(2,4,6),\\(3,4,5)\end{gathered}\). Substitution gives zero for each cyclic sum; all other triples have three zero terms. The central corrections define an alternating form $\omega$ on $L$ with value one on the ordered pairs
\[
(1,10),(2,6),(2,9),(2,10),(3,5),(3,8),(4,5),(4,7),(5,6),(5,7)
\]
and zero on the remaining increasing pairs. For $i<j<k$, the three cyclic terms of its cocycle identity are zero except for the following triples, grouped by their respective values:
\[
(1, 1, 0):\quad (1,3,5),(1,4,7),(2,3,5),(2,3,7),(2,4,7)
\]
\[
(1, 0, 1):\quad (1,2,5),(1,2,8),(1,3,7),(1,4,6),(2,4,6),(3,4,5)
\]
\[
(0, 1, 1):\quad (1,2,9),(1,3,4),(1,5,6),(2,3,4),(2,5,6)
\]
Each sum is zero in characteristic two. Repeated indices give zero by alternation. Hence $H$ satisfies Jacobi. If $z=\sum_{i=1}^{11}\alpha_i h_i\in Z(H)$, then
\[
0=[h_1,z]=\sum_{i=2}^{10}\alpha_i h_{i+1},
\]
so $\alpha_2=\cdots=\alpha_{10}=0$. Furthermore $0=[z,h_2]=\alpha_1h_3$, giving $\alpha_1=0$. Hence $Z(H)=\mathbb F h_{11}$ and $H/Z(H)\cong L$. Thus $Z^*(L)=0$.

\emph{The inclusion $Z_2^*(L)\subseteq Z(L)$.} By Lemma~\ref{lem:higher-free}(iii), capability implies that $L/Z(L)$ is $2$-capable. Consequently $Z_2^*(L)\subseteq Z(L)=\mathbb F e_{10}$.

\emph{The reverse inclusion.} Write $L=F/R$, where $F$ is free on $x_1,x_2$, and define $x_{i+1}=[x_1,x_i]$ for $2\leq i\leq9$. Put $C=F/[R,F]$, $D=F/[R,F,F]$, and let $y_i$ be the image of $x_i$ in $C$. The following elements are central in $C$:
\begin{align*}
p&=[y_2,y_3]+y_4+y_8,&q&=[y_2,y_5]+y_9,\\
r&=[y_3,y_6]+y_8,&a&=[y_{10},y_1],&b&=[y_{10},y_2].
\end{align*}
\emph{Step 1. Establishing $a=b$.} Applying the derivation $\operatorname{ad}(y_1)$ successively to $[y_2,y_3]=y_4+y_8+p$ and $[y_2,y_5]=y_9+q$ gives
\begin{align*}
[y_2,y_4]&=y_5+y_9,&[y_3,y_4]&=y_6+y_9+y_{10}+q,\\
[y_3,y_5]&=y_7+y_{10}+a,&[y_2,y_6]&=y_7+a,\\
[y_2,y_7]&=r,&[y_4,y_5]&=a+r.
\end{align*}
Indeed, applying $\operatorname{ad}(y_1)$ to $[y_2,y_6]$ gives $[y_3,y_6]+[y_2,y_7]=y_8$, and applying $\operatorname{ad}(y_1)$ to $[y_3,y_5]$ gives $[y_4,y_5]+[y_3,y_6]=y_8+a$. Applying $\operatorname{ad}(y_1)$ to $[y_4,y_5]$, $[y_3,y_6]$ and $[y_2,y_7]$ in turn gives
\[
[y_4,y_6]=0,\qquad [y_3,y_7]=y_9,\qquad [y_2,y_8]=y_9.
\]
Put $s=[y_3,y_8]\in Z(C)$. Applying the same derivation to these last relations yields
\[
[y_2,y_9]=y_{10}+s,\quad [y_4,y_7]=y_{10}+s,\quad [y_5,y_6]=y_{10}+s.
\]
Applying $\operatorname{ad}(y_1)$ to the last two equalities gives $[y_5,y_7]+[y_4,y_8]=a$ and $[y_5,y_7]=a$, hence $[y_4,y_8]=0$. Applying $\operatorname{ad}(y_1)$ to $s$ gives $[y_3,y_9]=0$, and applying $\operatorname{ad}(y_1)$ to $[y_2,y_9]$ gives $b=a$. The Jacobi identity for $y_2,y_3,y_4$ now yields
\begin{align*}
0&=[y_4+y_8+p,y_4]+[y_6+y_9+y_{10}+q,y_2]+[y_5+y_9,y_3]\\
 &=0+(y_7+a)+(y_{10}+s)+b+(y_7+y_{10}+a)=s+b.
\end{align*}
Thus $s=b=a$.

\emph{Step 2. Establishing $\beta(a\wedge_{\mathbb F} y_2)=0$.} Since $[y_5,y_7]=a$ is central, $[y_6,y_7]+[y_5,y_8]=0$. The Jacobi identity for $y_2,y_3,y_5$ gives
\begin{align*}
0&=[y_4+y_8+p,y_5]+[y_7+y_{10}+a,y_2]+[y_9+q,y_3]\\
 &=a+r+[y_5,y_8]+r+a=[y_5,y_8].
\end{align*}
Hence $[y_5,y_8]=[y_6,y_7]=0$. Applying $\operatorname{ad}(y_1)$ to $[y_6,y_7]=0$ gives $[y_6,y_8]=0$; applying $\operatorname{ad}(y_1)$ to $[y_5,y_8]=0$ gives $[y_5,y_9]=0$, and applying $\operatorname{ad}(y_1)$ to the latter gives $[y_6,y_9]=[y_5,y_{10}]$.

Using the notation $J$ introduced above, we obtain
\begin{align*}
J(y_1,y_4,a)&=y_5\wedge_{\mathbb F} a,&J(y_1,y_4,r)&=y_5\wedge_{\mathbb F} r,\\
J(y_1,y_6,q)&=y_7\wedge_{\mathbb F} q,\\
J_{1,5,10}&=y_6\wedge_{\mathbb F} y_{10}+[y_5,y_{10}]\wedge_{\mathbb F} y_1+a\wedge_{\mathbb F} y_5,\\
J_{169}&=y_7\wedge_{\mathbb F} y_9+[y_6,y_9]\wedge_{\mathbb F} y_1+y_{10}\wedge_{\mathbb F} y_6,\\
J_{257}&=(y_9+q)\wedge_{\mathbb F} y_7+a\wedge_{\mathbb F} y_2+r\wedge_{\mathbb F} y_5.
\end{align*}
Adding these identities in characteristic two gives
\begin{align*}
a\wedge_{\mathbb F} y_2={}&J(y_1,y_4,a)+J(y_1,y_4,r)+J_{1,5,10}\\
 &+J_{169}+J(y_1,y_6,q)+J_{257}.
\end{align*}
Applying $\beta$ gives $\beta(a\wedge_{\mathbb F} y_2)=0$.

\emph{Step 3. Establishing $\beta(a\wedge_{\mathbb F} y_1)=0$.} Similarly,
\begin{align*}
J_{138}&=y_4\wedge_{\mathbb F} y_8+a\wedge_{\mathbb F} y_1+y_9\wedge_{\mathbb F} y_3,\\
J_{238}&=(y_4+y_8+p)\wedge_{\mathbb F} y_8+a\wedge_{\mathbb F} y_2+y_9\wedge_{\mathbb F} y_3,\\
J(y_1,y_7,p)&=y_8\wedge_{\mathbb F} p.
\end{align*}
Their sum is $a\wedge_{\mathbb F} y_1+a\wedge_{\mathbb F} y_2$. Applying the map $\beta:\Lambda^2 C\to D$ defined above, which annihilates every $J(u,v,w)$ by Jacobi, and using $\beta(a\wedge_{\mathbb F} y_2)=0$ gives $\beta(a\wedge_{\mathbb F} y_1)=0$. Since $a=b$, we conclude that
\[
[x_{10},x_i,x_j]\in[R,F,F],\qquad i,j\in\{1,2\}.
\]
Lemma~\ref{lem:higher-free}(ii) gives $e_{10}\in Z_2^*(L)$. Combining the two inclusions proves
\[
Z^*(L)=0,\qquad Z_2^*(L)=Z(L)=\mathbb F e_{10}\ne0.
\]
Thus $L$ is capable but not $2$-capable.
\end{proof}

In particular, none of these examples is $t$-capable for any $t\geq2$: every $t$-capable Lie algebra with $t\geq2$ is $2$-capable, since $E/Z_t(E)\cong (E/Z_{t-2}(E))/Z_2(E/Z_{t-2}(E))$. Their presentations and identities are valid over arbitrary extensions of the corresponding prime fields (and over fields of characteristic zero in the first case).

\subsection{Schur multipliers}
In this subsection, we determine the Schur multipliers of the four stem families $S_1(I), S_2(I), S_3(I,k)$ and $S_4(I,k)$ classified in Theorem~\ref{t:general-structure}, thereby proving Theorem~\ref{t:mult-main}. We then obtain explicit formulas for the representatives of Theorem~\ref{t:filiform-classification} and establish upper bounds for the general families. For comparison, we first recall a known bound in terms of coclass.

\begin{proposition}[Coclass bound]\label{p:coclass-known}
Let $L$ be a finite-dimensional nilpotent Lie algebra over a field of characteristic different from two, of dimension $n$, class $c\geq2$ and coclass $r=n-c$. Put $b=\dim\gamma_2(L)$. Then
\[
 \dim\mathcal M(L)\leq\binom r2+br+1.
\]
In particular, for $L\in\mathcal L(n,c)$ this gives $\dim\mathcal M(L)\leq\binom r2+r(c-1)+1$.
\end{proposition}
\begin{proof}
The first inequality is \cite[Proposition~2.10]{MaxDerived}; substituting $b=c-1$ gives the second.
\end{proof}

Note that, in characteristic different from two, this bound holds for the entire class $\mathcal L(n,c)$, without imposing the additional condition on the second center that defines $\mathcal C(n,c)$.

We use Lemma~\ref{l:ce-multiplier} to prove the relative multiplier formulas.

\begin{proof}[Proof of Theorem~\ref{t:mult-main}]
\begin{plist}
\item[(i)] The first identity is immediate from $S_1(I)=I$.
\item[(ii)] Write $S=S_2(I)=I+\mathbb{F} z$ ($I\cap \mathbb{F} z=0$), where $[y,z]=v$, $[x,z]=0$ and $[\gamma_2(I),z]=0$. Put $D=\gamma_2(I)$ and define a linear functional $f:I\to \mathbb{F}$ by $f(y)=1$, $f(x)=0$ and $f(D)=0$, so that $[a,z]=f(a)v$ for all $a\in I$. Under the direct sum decompositions of vector spaces
\[
 \Lambda^2 S=\Lambda^2 I\oplus(I\wedge_{\mathbb{F}} \mathbb{F} z),\qquad
 \Lambda^3 S=\Lambda^3 I\oplus(\Lambda^2 I\wedge_{\mathbb{F}} \mathbb{F} z),
\]
using the boundary maps defined in Section~\ref{sec:prelim}, we have $\operatorname{im} d_3^S=\operatorname{im} d_3^I+\operatorname{im} g$, where $g:\Lambda^2 I\to\Lambda^2 S$ is defined by
\[
 g(a\wedge_{\mathbb{F}} b)=d_3^S(a\wedge_{\mathbb{F}} b\wedge_{\mathbb{F}} z)
 =[a,b]\wedge_{\mathbb{F}} z-f(a)\,v\wedge_{\mathbb{F}} b+f(b)\,v\wedge_{\mathbb{F}} a.
\]
Let $\pi:\Lambda^2 S\to I\wedge_{\mathbb{F}} \mathbb{F} z$ be the projection along $\Lambda^2 I$. Then $\pi(g(\omega))=d_2^I(\omega)\wedge_{\mathbb{F}} z$ for all $\omega\in\Lambda^2 I$, so $\pi(\operatorname{im} g)=D\wedge_{\mathbb{F}} \mathbb{F} z$ has dimension $\dim D=c-1$, and $\ker(\pi\circ g)=\ker d_2^I$.

We claim that $g(\ker d_2^I)\subseteq\operatorname{im} d_3^I$. Using $I=\mathbb F x\oplus\mathbb F y\oplus D$, we have the direct sum decomposition of vector spaces
\[ \Lambda^2 I=\mathbb F(x\wedge_{\mathbb F}y)\oplus(x\wedge_{\mathbb F}D)\oplus(y\wedge_{\mathbb F}D)\oplus\Lambda^2D. \] Since the image of $[x,y]$ spans $D/\gamma_3(I)$ while all brackets of elements from the remaining three subspaces lie in $\gamma_3(I)$, every element $\omega\in\ker d_2^I$ has zero coefficient on $x\wedge_{\mathbb{F}} y$. Because $f(x)=0$ and $f(D)=0$, the last two terms in the formula for $g$ lie in $v\wedge_{\mathbb{F}} D$ on the remaining three subspaces. The first term sums to $d_2^I(\omega)\wedge_{\mathbb{F}} z=0$. Hence $g(\omega)\in v\wedge_{\mathbb{F}} D$. Since $v\in Z(I)$, for all $a,b\in I$ we have
\[
 d_3^I(v\wedge_{\mathbb{F}} a\wedge_{\mathbb{F}} b)=[v,a]\wedge_{\mathbb{F}} b-[v,b]\wedge_{\mathbb{F}} a+[a,b]\wedge_{\mathbb{F}} v=-v\wedge_{\mathbb{F}}[a,b],
\]
whence $v\wedge_{\mathbb{F}} D\subseteq\operatorname{im} d_3^I$. This proves the claim. Because $\operatorname{im} d_3^I\subseteq\Lambda^2 I=\ker\pi$, it follows that
\[
 \operatorname{im} g\cap\operatorname{im} d_3^I=g(\ker d_2^I),
\]
and the restriction of $\pi$ to $\operatorname{im} d_3^I+\operatorname{im} g$ has kernel precisely $\operatorname{im} d_3^I$: indeed, if $u+g(\omega)$ lies in the kernel, with $u\in\operatorname{im} d_3^I$, then $\omega\in\ker d_2^I$ and the claim applies. Thus the first isomorphism theorem gives $\dim\bigl((\operatorname{im} d_3^I+\operatorname{im} g)/\operatorname{im} d_3^I\bigr)=\dim(\pi(\operatorname{im} g))=c-1$. Hence $\operatorname{rank} d_3^S=\operatorname{rank} d_3^I+c-1$. Since $\dim S=c+2$ and $\dim I=c+1$, we have $\binom{\dim S}{2}-\binom{\dim I}{2}=c+1$, while $\dim\gamma_2(S)=\dim\gamma_2(I)=c-1$. Applying Lemma~\ref{l:ce-multiplier}(ii) to $S$ and $I$ and subtracting the two identities, we obtain
\[
 \dim\mathcal M(S_2(I))=\dim\mathcal M(I)+(c+1)-(c-1)=\dim\mathcal M(I)+2.
\]

\item[(iii)] Let $S$ be either $S_3(I,k)$ or $S_4(I,k)$, and put $N=\mathbb{F} v=Z(S)=\gamma_c(S)\subseteq\gamma_2(S)$. By Theorem~\ref{t312}, $S$ is non-capable, so $Z^*(S)\ne0$. Since $\dim Z(S)=1$ and $Z^*(S)\subseteq Z(S)$, we obtain $Z^*(S)=N$. In the exact sequence of non-abelian exterior squares induced by the projection $S\to S/N$ (see \cite{Ellis,MultiplierResults}), the kernel of $S\wedge S\to(S/N)\wedge(S/N)$ is generated by $\{v\wedge l:l\in S\}$, which are all zero because $v\in Z^*(S)=Z^\wedge(S)$ implies $v\wedge l=0$ for every $l\in S$. Thus $S\wedge S\cong(S/N)\wedge(S/N)$ over $\mathbb{F}$. From the short exact sequences $0\to\mathcal M(U)\to U\wedge U\to\gamma_2(U)\to 0$ for $U=S$ and $U=S/N$, and the fact that $\dim\gamma_2(S/N)=\dim(\gamma_2(S)/N)=\dim\gamma_2(S)-1$, we obtain
\[
 \dim\mathcal M(S)=\dim\mathcal M(S/N)-1.
\]
By the normalized presentations, $S/N\cong M\oplus A(q)$, where $q=2k$ for $S_3(I,k)$ and $q=2k+1$ for $S_4(I,k)$. Since $M=I/Z(I)$ has maximal class $c-1\geq2$, we have $\dim(M/\gamma_2(M))=2$. Applying Lemma~\ref{l:ce-multiplier}(iii), in the form of \eqref{eq:mult-direct}, gives
\[
 \dim\mathcal M(S)=\dim\mathcal M(M)+2q+\binom q2-1.
\]
Setting $q=2k$ proves (iii).
\item[(iv)] For $S=S_4(I,k)$, we have $S/N\cong M\oplus A(2k+1)$. The preceding computation gives
\begin{align*} \dim\mathcal M(S)&=\dim\mathcal M(M)+2(2k+1)+\binom{2k+1}{2}-1\\ & =\dim\mathcal M(M)+4k+1+\binom{2k+1}{2}. \end{align*}
\item[(v)] For $L=T\oplus A(h)$ with $s=\dim T$ and $h=\dim Z(L)-1$, we have $\dim(T/\gamma_2(T))=s-(c-1)=s-c+1$, so Lemma~\ref{l:ce-multiplier}(iii) gives the asserted direct sum formula via \eqref{eq:mult-direct}.
\end{plist}
Every step holds over arbitrary fields.
\end{proof}

\begin{remark}\label{r:mult-epicenter}
For a one-dimensional central ideal $N=\mathbb F v\subseteq\gamma_2(U)$, the natural map $U\wedge U\to(U/N)\wedge(U/N)$ has kernel $N\wedge U$ (the image of the natural map from the exterior product of $N$ and $U$ into $U\wedge U$), contained in $\mathcal M(U)$. Consequently,
\[
 \dim(N\wedge U)=\dim\mathcal M(U)-\dim\mathcal M(U/N)+1.
\]
In particular, $N\subseteq Z^*(U)$ if and only if $\dim\mathcal M(U/N)=\dim\mathcal M(U)+1$. For the stem families, take $N=Z(U)$. For $M=I/Z(I)$, the normalized presentations give $S_1(I)/N\cong M$ and $S_2(I)/N\cong M\oplus A(1)$. By Lemma~\ref{l:ce-multiplier}(iii), $\dim\mathcal M(S_2(I)/N)=\dim\mathcal M(M)+2$. The formulas just proved show that the difference $\dim\mathcal M(U/N)-\dim\mathcal M(U)$ equals $\dim\mathcal M(I/Z(I))-\dim\mathcal M(I)$ for both $S_1(I)$ and $S_2(I)$, and equals $1$ for $S_3(I,k)$ and $S_4(I,k)$. Thus the first two families have the same epicenter criterion as $I$, while the last two have epicenter $N$.
\end{remark}

The cohomology of standard filiform Lie algebras has been studied in \cite{Vergne,FialowskiMillionschikov,NikolayevskyTsartsaflis}. In particular, the second Betti number of $F_d\cong\mathfrak m_0(d)$ over the field with two elements is $\lfloor(d+1)/2\rfloor$ by \cite[Proposition~1]{NikolayevskyTsartsaflis}. We give a direct computation of second homology over an arbitrary field to establish the formula needed here without any restriction on the characteristic.

\begin{lemma}\label{l:filiform-multiplier}
For every $d\geq3$ and every field $\mathbb F$, the standard filiform Lie algebra $F_d$ satisfies $\dim\mathcal M(F_d)=\lceil d/2\rceil$.
\end{lemma}
\begin{proof}
We compute the multiplier using Lemma~\ref{l:ce-multiplier}(i). In this computation $d_q=d_q^{F_d}$. Write $F_d=\mathbb{F} x+B$ ($\mathbb{F} x\cap B=0$), where $B=\langle e_1,\ldots,e_l\rangle$ is an abelian ideal of dimension $l=d-1\geq2$ and $[x,e_i]=e_{i+1}$ for $1\leq i<l$, $[x,e_l]=0$. Let $D=(\operatorname{ad}x)|_B:B\to B$, so that $\ker D=\mathbb{F} e_l$. Under the direct sum decompositions of vector spaces
\[
 \Lambda^2 F_d=(x\wedge_{\mathbb{F}} B)\oplus\Lambda^2 B,\qquad
 \Lambda^3 F_d=(x\wedge_{\mathbb{F}}\Lambda^2 B)\oplus\Lambda^3 B,
\]
we have $d_2(x\wedge_{\mathbb{F}} b)=D(b)$ and $d_2(\Lambda^2 B)=0$, whence $\ker d_2=(x\wedge_{\mathbb{F}}\ker D)\oplus\Lambda^2 B$. Similarly, $d_3(\Lambda^3 B)=0$, and for $1\leq i<j\leq l$ we have
\[
 d_3(x\wedge_{\mathbb{F}} e_i\wedge_{\mathbb{F}} e_j)=[x,e_i]\wedge_{\mathbb{F}} e_j-[x,e_j]\wedge_{\mathbb{F}} e_i+[e_i,e_j]\wedge_{\mathbb{F}} x
 =e_{i+1}\wedge_{\mathbb{F}} e_j+e_i\wedge_{\mathbb{F}} e_{j+1},
\]
with the convention $e_{l+1}=0$. Hence $\operatorname{im} d_3=\operatorname{im} D_2\subseteq\Lambda^2 B$, where $D_2:\Lambda^2 B\to\Lambda^2 B$ is the linear map $D_2(e_i\wedge_{\mathbb{F}} e_j)=e_{i+1}\wedge_{\mathbb{F}} e_j+e_i\wedge_{\mathbb{F}} e_{j+1}$. Since $\dim(x\wedge_{\mathbb{F}}\ker D)=1$, Lemma~\ref{l:ce-multiplier}(i) gives
\[
 \dim\mathcal M(F_d)=\dim(\ker d_2/\operatorname{im} d_3)=1+\dim(\Lambda^2 B/\operatorname{im} D_2).
\]

As a direct sum of vector spaces, decompose $\Lambda^2 B=\bigoplus_{s=3}^{2l-1} V_s$ by weight, where $V_s$ is spanned by the basis wedges $e_i\wedge_{\mathbb{F}} e_j$ with $1\leq i<j\leq l$ and $i+j=s$. Clearly $D_2(V_{s-1})\subseteq V_s$ (setting $V_2=0$), so $\Lambda^2 B/\operatorname{im} D_2\cong\bigoplus_{s=3}^{2l-1} V_s/D_2(V_{s-1})$. We compute $\dim(V_s/D_2(V_{s-1}))$ for each weight $s$:
\begin{plist}
\item[(1)] Suppose $3\leq s\leq l+1$ is even, say $s=2a$ ($a\geq2$). Then $V_{2a}$ has basis $e_i\wedge_{\mathbb{F}} e_{2a-i}$ ($1\leq i\leq a-1$), and $V_{2a-1}$ has basis $e_i\wedge_{\mathbb{F}} e_{2a-1-i}$ ($1\leq i\leq a-1$). Because $e_a\wedge_{\mathbb{F}} e_a=0$ in $\Lambda^2 B$ (over every field), we have $D_2(e_{a-1}\wedge_{\mathbb{F}} e_a)=e_{a-1}\wedge_{\mathbb{F}} e_{a+1}$, and for $1\leq i\leq a-2$,
\[
 D_2(e_i\wedge_{\mathbb{F}} e_{2a-1-i})=e_{i+1}\wedge_{\mathbb{F}} e_{2a-1-i}+e_i\wedge_{\mathbb{F}} e_{2a-i}.
\]
By downward induction on $i$ from $a-1$ to $1$, every basis vector of $V_{2a}$ lies in $D_2(V_{2a-1})$, so $V_{2a}/D_2(V_{2a-1})=0$.
\item[(2)] Suppose $3\leq s\leq l+1$ is odd, say $s=2a+1$ ($a\geq1$). Then $V_{2a+1}$ has dimension $a$, with basis $e_i\wedge_{\mathbb{F}} e_{2a+1-i}$ ($1\leq i\leq a$), while $V_{2a}$ has dimension $a-1$, with basis $e_i\wedge_{\mathbb{F}} e_{2a-i}$ ($1\leq i\leq a-1$). For $1\leq i\leq a-1$,
\[
 D_2(e_i\wedge_{\mathbb{F}} e_{2a-i})=e_{i+1}\wedge_{\mathbb{F}} e_{2a-i}+e_i\wedge_{\mathbb{F}} e_{2a+1-i}.
\]
These $a-1$ vectors are linearly independent over every field (their coordinate matrix relative to the ordered basis of $V_{2a+1}$ is bidiagonal with $1$'s on the main diagonal and subdiagonal), so $\dim(V_{2a+1}/D_2(V_{2a}))=a-(a-1)=1$.
\item[(3)] Suppose $l+2\leq s\leq 2l-1$. Then $V_s$ has basis $e_i\wedge_{\mathbb{F}} e_{s-i}$ for $s-l\leq i\leq\lfloor(s-1)/2\rfloor$. Since $1\leq s-l-1\leq l-2$, the wedge $e_{s-l-1}\wedge_{\mathbb{F}} e_l$ belongs to $V_{s-1}$ and satisfies $D_2(e_{s-l-1}\wedge_{\mathbb{F}} e_l)=e_{s-l}\wedge_{\mathbb{F}} e_l$ (as $e_{l+1}=0$). For each $s-l\leq i<\lfloor(s-1)/2\rfloor$, we have $1\leq i<s-1-i<l$, so $e_i\wedge_{\mathbb{F}} e_{s-1-i}\in V_{s-1}$ and
\[
 D_2(e_i\wedge_{\mathbb{F}} e_{s-1-i})=e_{i+1}\wedge_{\mathbb{F}} e_{s-1-i}+e_i\wedge_{\mathbb{F}} e_{s-i}.
\]
The first computation shows that $e_{s-l}\wedge_{\mathbb{F}} e_l\in D_2(V_{s-1})$. For $s-l\leq i<\lfloor(s-1)/2\rfloor$ the second gives
\[
 e_{i+1}\wedge_{\mathbb{F}} e_{s-i-1}=D_2(e_i\wedge_{\mathbb{F}} e_{s-1-i})-e_i\wedge_{\mathbb{F}} e_{s-i}.
\]
Hence, by upward induction on $i$ from $s-l$ to $\lfloor(s-1)/2\rfloor$, every basis vector of $V_s$ lies in $D_2(V_{s-1})$, so $V_s/D_2(V_{s-1})=0$.
\end{plist}
The number of odd integers $s$ satisfying $3\leq s\leq l+1$ is $\lfloor l/2\rfloor=\lfloor(d-1)/2\rfloor$. Hence $\dim(\Lambda^2 B/\operatorname{im} D_2)=\lfloor(d-1)/2\rfloor$, and adding the one-dimensional summand $x\wedge_{\mathbb{F}}\ker D$ yields
\begin{equation}\label{eq:filiform-h2}
 \dim\mathcal M(F_d)=1+\lfloor(d-1)/2\rfloor=\lceil d/2\rceil.
\end{equation}
\end{proof}

\begin{proof}[Proof of Corollary~\ref{c:mult-explicit}]
Now take $I=F_{c+1}$ and $M=F_c$ in Theorem~\ref{t:mult-main}. The four assertions follow in order:
\begin{plist}
\item[(i)] Substitute $d=c+1$ into \eqref{eq:filiform-h2} and apply Theorem~\ref{t:mult-main}(i).
\item[(ii)] Use (i) and add two by Theorem~\ref{t:mult-main}(ii).
\item[(iii)] Substitute $d=c$ into \eqref{eq:filiform-h2} and apply Theorem~\ref{t:mult-main}(iii).
\item[(iv)] Use the same substitution in Theorem~\ref{t:mult-main}(iv).
\end{plist}
\end{proof}

The multiplier bounds follow from those for maximal class Lie algebras.

\begin{proposition}\label{p:mult-family-bounds}
For $d\geq3$, put
\[
 B_{\mathbb{F}}(d)=\begin{cases}\lceil d/2\rceil,&\operatorname{char}\mathbb{F}\ne2,\\ d-1,&\operatorname{char}\mathbb{F}=2.\end{cases}
\]
For the four stem families in Theorem~\ref{t:general-structure}, we have:
\begin{enumerate}
\item[(i)] $\dim\mathcal M(S_1(I))\leq B_{\mathbb{F}}(c+1)$.
\item[(ii)] $\dim\mathcal M(S_2(I))\leq B_{\mathbb{F}}(c+1)+2$.
\item[(iii)] $\dim\mathcal M(S_3(I,k))\leq B_{\mathbb{F}}(c)+4k+\binom{2k}{2}-1$.
\item[(iv)] $\dim\mathcal M(S_4(I,k))\leq B_{\mathbb{F}}(c)+4k+1+\binom{2k+1}{2}$.
\end{enumerate}
For $L=T\oplus A(h)$, add $h(s-c+1)+\binom h2$ to the relevant bound, where $s=\dim T$. All four bounds are sharp when $\operatorname{char}\mathbb{F}\ne2$, for every admissible $c,k,h$.
\end{proposition}
\begin{proof}
For a maximal class Lie algebra $I$ of dimension $d\geq3$ over a field of characteristic different from two, \cite[Corollary~2.5]{MaxDerived} gives $\dim\mathcal M(I)\leq\lceil d/2\rceil$. Over an arbitrary field (in particular when $\operatorname{char}\mathbb{F}=2$), we verify $\dim\mathcal M(I)\leq d-1$ by induction on $d\geq3$. For $d=3$, $I\cong H(1)=F_3$ has $\dim\mathcal M(I)=2=d-1$ by Example~\ref{ex:ce-heisenberg} (also \eqref{eq:filiform-h2}). For $d>3$, let $N=Z(I)=\gamma_{d-1}(I)=\mathbb{F} v$. Since $N=\gamma_{d-1}(I)\subseteq\gamma_2(I)$, we have $\dim(I/N)=d-1$ and $\operatorname{cl}(I/N)=d-2$: indeed, $\gamma_{d-2}(I)$ has dimension two and is not contained in $N$, whereas $\gamma_{d-1}(I/N)=0$. Thus $I/N$ has maximal class, and the induction hypothesis applies. Let $\theta:I\wedge I\twoheadrightarrow (I/N)\wedge(I/N)$ be the natural surjection. Its kernel is spanned by $v\wedge u$ for $u\in I$, where $\wedge$ denotes the non-abelian exterior product. For $a,b\in I$, the exterior square identity gives
\[
 v\wedge[a,b]=[v,a]\wedge b-[v,b]\wedge a=0.
\]
Thus the linear map
\[
 \varphi:I/\gamma_2(I)\longrightarrow\ker\theta,\qquad
 u+\gamma_2(I)\longmapsto v\wedge u
\]
is well defined and surjective. Since $\dim(I/\gamma_2(I))=2$, we have $\dim\ker\theta\leq2$. The exact sequences $0\to\mathcal M(U)\to U\wedge U\to\gamma_2(U)\to0$, for $U=I,I/N$, and the equality $\dim\gamma_2(I/N)=\dim\gamma_2(I)-1$ give
\begin{align*}
 \dim\mathcal M(I)&=\dim\mathcal M(I/N)+\dim\ker\theta-1\\
 &\leq\dim\mathcal M(I/N)+1\leq d-1,
\end{align*}
by the induction hypothesis.

Put $M=I/Z(I)$. Since $\dim I=c+1$ and $\dim M=c$, both are maximal class factors to which the preceding bounds apply. By Theorem~\ref{t:mult-main}:
\begin{enumerate}
\item[(i)] $\dim\mathcal M(S_1(I))=\dim\mathcal M(I)\leq B_{\mathbb F}(c+1)$.
\item[(ii)] $\dim\mathcal M(S_2(I))=\dim\mathcal M(I)+2\leq B_{\mathbb F}(c+1)+2$.
\item[(iii)] $\dim\mathcal M(S_3(I,k))=\dim\mathcal M(M)+4k+\binom{2k}{2}-1$, giving the asserted bound.
\item[(iv)] $\dim\mathcal M(S_4(I,k))=\dim\mathcal M(M)+4k+1+\binom{2k+1}{2}$, giving the asserted bound.
\end{enumerate}
Lemma~\ref{l:ce-multiplier}(iii), via \eqref{eq:mult-direct}, gives the bounds for $L=T\oplus A(h)$, since $\dim(T/\gamma_2(T))=s-c+1$.

When $\operatorname{char}\mathbb F\ne2$, choose $I=F_{c+1}$, so that $M\cong F_c$. By \eqref{eq:filiform-h2}, these attain $B_{\mathbb F}(c+1)$ and $B_{\mathbb F}(c)$ simultaneously. The family constructions in Theorem~\ref{t:general-structure} allow this choice for every admissible $c,k,h$. Substitution into (i)--(iv) gives equality in each stem bound, and the exact direct sum formula preserves equality after adjoining $A(h)$. No sharpness assertion is made here for characteristic two.
\end{proof}

\begin{remark}\label{r:bound-comparison} Suppose $\operatorname{char}\mathbb{F}\ne2$. For the four stem families, the coclass bound in Proposition~\ref{p:coclass-known} gives, respectively,
\[
 c,\qquad 2c,\qquad \binom{2k}{2}+(2k+1)c,\qquad \binom{2k+1}{2}+(2k+2)c.
\]
Subtracting the corresponding bounds in Proposition~\ref{p:mult-family-bounds} gives
\begin{align*}
 &c-\lceil(c+1)/2\rceil,\qquad 2c-\lceil(c+1)/2\rceil-2,\\
 &(2k+1)c-\lceil c/2\rceil-4k+1,\\
 &(2k+2)c-\lceil c/2\rceil-4k-1.
\end{align*}
Denote these differences by $\Delta_1,\ldots,\Delta_4$, respectively. For $c\geq3$, we have $\Delta_1\geq1$ and $\Delta_2=\Delta_1+c-2\geq2$. Moreover,
\begin{align*}
 \Delta_3&=2k(c-2)+\lfloor c/2\rfloor+1\geq4,\\
 \Delta_4&=2k(c-2)+c+\lfloor c/2\rfloor-1\geq5
\end{align*}
for $k\geq1$. Hence all four differences are strictly positive. Thus the bounds in Proposition~\ref{p:mult-family-bounds} strictly improve the general coclass estimate on these stem families and eliminate the mixed term $ck$ appearing in the general coclass bound. In class three, the exact multiplier calculations complement the results in \cite{FunctorsDim2}.
\end{remark}

\section{Computational verification}\label{sec:computations}
The structural classification and multiplier formulas are illustrated by finite-field catalog data and explicit Lie algebra constructions obtained using GAP 4.16.1 \cite{GAP414}, LieAlgDB 2.3.1 \cite{LieAlgDB}, and Sophus 1.27 \cite{Sophus}. These computations complement the theoretical results, whose proofs do not depend on the catalog.

\subsection{Catalog classification and enumeration}\label{subsec:comp-scope}\label{subsec:comp-identification}\label{subsec:comp-eight}
The catalog enumeration covers dimensions four to six over $\mathbb{F}_p$, $p\in\{2,3,5,7\}$, and dimension eight over $\mathbb{F}_2$. We retain the members of $\mathcal C(n,c)$ and identify their maximal class factors in dimension $c+1$. Identification uses LieAlgDB names, additional Sophus checks over $\mathbb{F}_2$ (through dimension six) and $\mathbb{F}_3$ (through dimension five), and explicit isomorphism matrices in dimension eight. The eligible catalog entries are selected independently of the theoretical models. The matching checks exclude duplicate model identifiers and verify equality of the two sets of identifiers, establishing a one-to-one correspondence within the tested catalogs. No exhaustive enumeration is claimed outside these dimensions and fields.

Table~\ref{tab:comp-count} records the number of isomorphism types in $\mathcal C(n,c)$ and its almost abelian subclass $\mathcal C_{\mathrm{aa}}(n,c)$, together with the numbers of maximal class factors, stem types and capable types. Here a maximal class factor means a representative $I$ of dimension $c+1$ over the indicated field, as in Theorem~\ref{t:general-structure}. The counts of stem and capable types refer to the full class $\mathcal C(n,c)$, not just its almost abelian subclass.

For fixed $\mathbb{F}$ and $c$, let $a_c$ be the number of isomorphism types of maximal class Lie algebras of dimension $c+1$ over $\mathbb{F}$. Theorem~\ref{t:general-structure} and Corollary~\ref{c:general-nonstem} give $a_c(n-c)$ isomorphism types in $\mathcal C(n,c)$ and $a_c$ stem types. Proposition~\ref{p:enumeration} gives $n-c$ isomorphism types in $\mathcal C_{\mathrm{aa}}(n,c)$, of which $\min\{2,n-c\}$ are capable. The resulting enumeration comprises 29 combinations of characteristic, dimension and class.

The counts in Table~\ref{tab:comp-count} agree with Theorem~\ref{t:general-structure}, Corollary~\ref{c:general-nonstem}, and Proposition~\ref{p:enumeration}. For instance, over $\mathbb{F}_3$, there are two maximal class isomorphism types of dimension five. Hence, for $n=6$ and $c=4$, Corollary~\ref{c:general-nonstem} gives $2(6-4)=4$ isomorphism types in $\mathcal C(6,4)$, whereas Proposition~\ref{p:enumeration} gives $6-4=2$ types in $\mathcal C_{\mathrm{aa}}(6,4)$. Exactly two of the four Lie algebras are stem, and all four are capable, including the $\min\{2,6-4\}=2$ almost abelian types. Altogether, the census over $\mathbb{F}_3$ yields 17 isomorphism types, including 10 almost abelian types, 12 stem types and 14 capable types. Across the fields and dimensions considered, there are 177 catalog entries, including 55 almost abelian types, 120 stem types and 142 capable types.

\begingroup\small\setlength{\tabcolsep}{3pt}\renewcommand{\arraystretch}{1.05}
\setlength{\LTpre}{3pt}\setlength{\LTpost}{3pt}
\begin{longtable}{@{}cccccccc@{}}
\caption{Enumeration of isomorphism types and capable Lie algebras over finite fields.}\label{tab:comp-count}\\
\toprule \shortstack{Characteristic\\of $\mathbb{F}$} & \shortstack{Dimension\\of $L$} & \shortstack{Nilpotency\\class} & \shortstack{Maximal\\class factors} & $\mathcal C(n,c)$ & $\mathcal C_{\mathrm{aa}}(n,c)$ & \shortstack{Stem\\types} & \shortstack{Capable\\types}\\ \midrule\endfirsthead
\toprule \shortstack{Characteristic\\of $\mathbb{F}$} & \shortstack{Dimension\\of $L$} & \shortstack{Nilpotency\\class} & \shortstack{Maximal\\class factors} & $\mathcal C(n,c)$ & $\mathcal C_{\mathrm{aa}}(n,c)$ & \shortstack{Stem\\types} & \shortstack{Capable\\types}\\ \midrule\endhead
\bottomrule\endfoot
2 & 4 & 3 & 1 & 1 & 1 & 1 & 1 \\
2 & 5 & 3 & 1 & 2 & 2 & 1 & 2 \\
2 & 5 & 4 & 2 & 2 & 1 & 2 & 2 \\
2 & 6 & 3 & 1 & 3 & 3 & 1 & 2 \\
2 & 6 & 4 & 2 & 4 & 2 & 2 & 4 \\
2 & 6 & 5 & 6 & 6 & 1 & 6 & 6 \\
2 & 8 & 3 & 1 & 5 & 5 & 1 & 2 \\
2 & 8 & 4 & 2 & 8 & 4 & 2 & 4 \\
2 & 8 & 5 & 6 & 18 & 3 & 6 & 12 \\
2 & 8 & 6 & 15 & 30 & 2 & 15 & 30 \\
2 & 8 & 7 & 47 & 47 & 1 & 47 & 35 \\ \addlinespace[2pt]
3 & 4 & 3 & 1 & 1 & 1 & 1 & 1 \\
3 & 5 & 3 & 1 & 2 & 2 & 1 & 2 \\
3 & 5 & 4 & 2 & 2 & 1 & 2 & 2 \\
3 & 6 & 3 & 1 & 3 & 3 & 1 & 2 \\
3 & 6 & 4 & 2 & 4 & 2 & 2 & 4 \\
3 & 6 & 5 & 5 & 5 & 1 & 5 & 3 \\ \addlinespace[2pt]
5 & 4 & 3 & 1 & 1 & 1 & 1 & 1 \\
5 & 5 & 3 & 1 & 2 & 2 & 1 & 2 \\
5 & 5 & 4 & 2 & 2 & 1 & 2 & 2 \\
5 & 6 & 3 & 1 & 3 & 3 & 1 & 2 \\
5 & 6 & 4 & 2 & 4 & 2 & 2 & 4 \\
5 & 6 & 5 & 5 & 5 & 1 & 5 & 3 \\ \addlinespace[2pt]
7 & 4 & 3 & 1 & 1 & 1 & 1 & 1 \\
7 & 5 & 3 & 1 & 2 & 2 & 1 & 2 \\
7 & 5 & 4 & 2 & 2 & 1 & 2 & 2 \\
7 & 6 & 3 & 1 & 3 & 3 & 1 & 2 \\
7 & 6 & 4 & 2 & 4 & 2 & 2 & 4 \\
7 & 6 & 5 & 5 & 5 & 1 & 5 & 3 \\
\end{longtable}\endgroup

Table~\ref{tab:comp-all} gives the complete list of 177 catalog entries. Here $c$ is the nilpotency class, and $j$ identifies entry $j$ of dimension $n=\dim L$ over the indicated field in LieAlgDB. We write $L_{n,j}$ for this entry. The Name column gives the catalog name without its field and parameter arguments; a dash indicates that only a catalog index is available. The full names, including their arguments, are retained in the supplementary data. The column $I$ identifies a maximal class ideal of dimension $c+1$. The structure column expresses each entry in the families of Theorems~\ref{t:general-structure} and~\ref{t:filiform-classification}, including any non-zero abelian direct summand $A(h)$.

The structural identifications use the theoretical classification, whereas the center, second center, Schur multiplier and epicenters are computed from the multiplication tables. Stemness is tested by inclusion of the center in the derived subalgebra, and capability by vanishing of the epicenter. Since $Z^*(L)=Z_1^*(L)=Z^\wedge(L)$, only the epicenter is listed at order one. Orders one and two are included for all 177 Lie algebras; orders three through five are considered for dimensions four to six in Table~\ref{tab:comp-higher-summary}. In dimension eight, invertible bracket-preserving matrices certify the structural identifications.

Of the 69 entries in dimensions four to six, 49 are stem and 59 are capable. For example, over each tested field, $L_{6,10}\cong T_3(3,1)$ has a Schur multiplier of dimension six and a non-zero exterior center. Of the 108 entries in dimension eight, 71 are stem and 83 are capable. In particular, for $(n,c)=(8,5)$ over $\mathbb{F}_2$, six maximal class ideals yield 18 isomorphism types, including three almost abelian, six stem, and twelve capable types. In class seven, 35 of the 47 maximal class Lie algebras are capable, so maximal class alone does not guarantee capability.

\Needspace{7\baselineskip}
\begingroup\small\setlength{\tabcolsep}{1.5pt}\renewcommand{\arraystretch}{1.02}
\setlength{\LTpre}{3pt}\setlength{\LTpost}{3pt}
\setlength{\LTcapwidth}{\linewidth}
\begin{longtable}{@{}cccc lll rrr cccc@{}}
\caption{Catalog identification, structural classification, and invariants of the 177 Lie algebras.}\label{tab:comp-all}\\
\toprule
$\operatorname{char}\mathbb{F}$ & $\dim L$ & $c$ & $j$ & Name & $I$ & Structure of $L$ & \shortstack{$\dim$\\$Z(L)$} & \shortstack{$\dim$\\$Z_2(L)$} & \shortstack{$\dim$\\$\mathcal M(L)$} & Stem & \shortstack{$\dim$\\$Z^*(L)$} & \shortstack{$\dim$\\$Z_2^*(L)$} & Capable\\
\midrule
\endfirsthead
\multicolumn{14}{@{}l}{\small Table \thetable\ (continued)}\\
\toprule
$\operatorname{char}\mathbb{F}$ & $\dim L$ & $c$ & $j$ & Name & $I$ & Structure of $L$ & \shortstack{$\dim$\\$Z(L)$} & \shortstack{$\dim$\\$Z_2(L)$} & \shortstack{$\dim$\\$\mathcal M(L)$} & Stem & \shortstack{$\dim$\\$Z^*(L)$} & \shortstack{$\dim$\\$Z_2^*(L)$} & Capable\\
\midrule
\endhead
\midrule
\multicolumn{14}{r@{}}{\footnotesize Continued on the next page}\\
\endfoot
\bottomrule
\endlastfoot
2 & 4 & 3 & 3 & L4\_7 & $L_{4,3}$ & $T_1(3)$ & 1 & 2 & 2 & Yes & 0 & 0 & Yes \\
\addlinespace[3pt]
2 & 5 & 3 & 3 & N5\_3 & $L_{4,3}$ & $T_1(3)\oplus A(1)$ & 2 & 3 & 4 & No & 0 & 0 & Yes \\
2 & 5 & 3 & 5 & N5\_5 & $L_{4,3}$ & $T_2(3)$ & 1 & 3 & 4 & Yes & 0 & 0 & Yes \\
\addlinespace[3pt]
2 & 5 & 4 & 6 & N5\_6 & $L_{5,6}$ & $S_1(L_{5,6})$ & 1 & 2 & 3 & Yes & 0 & 0 & Yes \\
2 & 5 & 4 & 7 & N5\_7 & $L_{5,7}$ & $T_1(4)$ & 1 & 2 & 3 & Yes & 0 & 0 & Yes \\
\addlinespace[3pt]
2 & 6 & 3 & 3 & N6\_3 & $L_{4,3}$ & $T_1(3)\oplus A(2)$ & 3 & 4 & 7 & No & 0 & 0 & Yes \\
2 & 6 & 3 & 5 & N6\_5 & $L_{4,3}$ & $T_2(3)\oplus A(1)$ & 2 & 4 & 7 & No & 0 & 0 & Yes \\
2 & 6 & 3 & 10 & N6\_10 & $L_{4,3}$ & $T_3(3,1)$ & 1 & 4 & 6 & Yes & 1 & 1 & No \\
\addlinespace[3pt]
2 & 6 & 4 & 6 & N6\_6 & $L_{5,6}$ & $S_1(L_{5,6})\oplus A(1)$ & 2 & 3 & 5 & No & 0 & 0 & Yes \\
2 & 6 & 4 & 7 & N6\_7 & $L_{5,7}$ & $T_1(4)\oplus A(1)$ & 2 & 3 & 5 & No & 0 & 0 & Yes \\
2 & 6 & 4 & 11 & N6\_11 & $L_{5,6}$ & $S_2(L_{5,6})$ & 1 & 3 & 5 & Yes & 0 & 0 & Yes \\
2 & 6 & 4 & 12 & N6\_12 & $L_{5,7}$ & $T_2(4)$ & 1 & 3 & 5 & Yes & 0 & 0 & Yes \\
\addlinespace[3pt]
2 & 6 & 5 & 14 & N6\_14 & $L_{6,14}$ & $S_1(L_{6,14})$ & 1 & 2 & 3 & Yes & 0 & 0 & Yes \\
2 & 6 & 5 & 15 & N6\_15 & $L_{6,15}$ & $S_1(L_{6,15})$ & 1 & 2 & 3 & Yes & 0 & 0 & Yes \\
2 & 6 & 5 & 16 & N6\_16 & $L_{6,16}$ & $S_1(L_{6,16})$ & 1 & 2 & 3 & Yes & 0 & 0 & Yes \\
2 & 6 & 5 & 17 & N6\_17 & $L_{6,17}$ & $S_1(L_{6,17})$ & 1 & 2 & 3 & Yes & 0 & 0 & Yes \\
2 & 6 & 5 & 18 & N6\_18 & $L_{6,18}$ & $T_1(5)$ & 1 & 2 & 3 & Yes & 0 & 0 & Yes \\
2 & 6 & 5 & 30 & N6\_30 & $L_{6,30}$ & $S_1(L_{6,30})$ & 1 & 2 & 3 & Yes & 0 & 0 & Yes \\
\addlinespace[3pt]
3 & 4 & 3 & 3 & L4\_7 & $L_{4,3}$ & $T_1(3)$ & 1 & 2 & 2 & Yes & 0 & 0 & Yes \\
\addlinespace[3pt]
3 & 5 & 3 & 3 & N5\_3 & $L_{4,3}$ & $T_1(3)\oplus A(1)$ & 2 & 3 & 4 & No & 0 & 0 & Yes \\
3 & 5 & 3 & 5 & N5\_5 & $L_{4,3}$ & $T_2(3)$ & 1 & 3 & 4 & Yes & 0 & 0 & Yes \\
\addlinespace[3pt]
3 & 5 & 4 & 6 & N5\_6 & $L_{5,6}$ & $S_1(L_{5,6})$ & 1 & 2 & 3 & Yes & 0 & 0 & Yes \\
3 & 5 & 4 & 7 & N5\_7 & $L_{5,7}$ & $T_1(4)$ & 1 & 2 & 3 & Yes & 0 & 0 & Yes \\
\addlinespace[3pt]
3 & 6 & 3 & 3 & N6\_3 & $L_{4,3}$ & $T_1(3)\oplus A(2)$ & 3 & 4 & 7 & No & 0 & 0 & Yes \\
3 & 6 & 3 & 5 & N6\_5 & $L_{4,3}$ & $T_2(3)\oplus A(1)$ & 2 & 4 & 7 & No & 0 & 0 & Yes \\
3 & 6 & 3 & 10 & N6\_10 & $L_{4,3}$ & $T_3(3,1)$ & 1 & 4 & 6 & Yes & 1 & 1 & No \\
\addlinespace[3pt]
3 & 6 & 4 & 6 & N6\_6 & $L_{5,6}$ & $S_1(L_{5,6})\oplus A(1)$ & 2 & 3 & 5 & No & 0 & 0 & Yes \\
3 & 6 & 4 & 7 & N6\_7 & $L_{5,7}$ & $T_1(4)\oplus A(1)$ & 2 & 3 & 5 & No & 0 & 0 & Yes \\
3 & 6 & 4 & 11 & N6\_11 & $L_{5,6}$ & $S_2(L_{5,6})$ & 1 & 3 & 5 & Yes & 0 & 0 & Yes \\
3 & 6 & 4 & 12 & N6\_12 & $L_{5,7}$ & $T_2(4)$ & 1 & 3 & 5 & Yes & 0 & 0 & Yes \\
\addlinespace[3pt]
3 & 6 & 5 & 14 & N6\_14 & $L_{6,14}$ & $S_1(L_{6,14})$ & 1 & 2 & 2 & Yes & 1 & 1 & No \\
3 & 6 & 5 & 15 & N6\_15 & $L_{6,15}$ & $S_1(L_{6,15})$ & 1 & 2 & 3 & Yes & 0 & 0 & Yes \\
3 & 6 & 5 & 16 & N6\_16 & $L_{6,16}$ & $S_1(L_{6,16})$ & 1 & 2 & 2 & Yes & 1 & 1 & No \\
3 & 6 & 5 & 17 & N6\_17 & $L_{6,17}$ & $S_1(L_{6,17})$ & 1 & 2 & 3 & Yes & 0 & 0 & Yes \\
3 & 6 & 5 & 18 & N6\_18 & $L_{6,18}$ & $T_1(5)$ & 1 & 2 & 3 & Yes & 0 & 0 & Yes \\
\addlinespace[3pt]
5 & 4 & 3 & 3 & L4\_7 & $L_{4,3}$ & $T_1(3)$ & 1 & 2 & 2 & Yes & 0 & 0 & Yes \\
\addlinespace[3pt]
5 & 5 & 3 & 3 & N5\_3 & $L_{4,3}$ & $T_1(3)\oplus A(1)$ & 2 & 3 & 4 & No & 0 & 0 & Yes \\
5 & 5 & 3 & 5 & N5\_5 & $L_{4,3}$ & $T_2(3)$ & 1 & 3 & 4 & Yes & 0 & 0 & Yes \\
\addlinespace[3pt]
5 & 5 & 4 & 6 & N5\_6 & $L_{5,6}$ & $S_1(L_{5,6})$ & 1 & 2 & 3 & Yes & 0 & 0 & Yes \\
5 & 5 & 4 & 7 & N5\_7 & $L_{5,7}$ & $T_1(4)$ & 1 & 2 & 3 & Yes & 0 & 0 & Yes \\
\addlinespace[3pt]
5 & 6 & 3 & 3 & N6\_3 & $L_{4,3}$ & $T_1(3)\oplus A(2)$ & 3 & 4 & 7 & No & 0 & 0 & Yes \\
5 & 6 & 3 & 5 & N6\_5 & $L_{4,3}$ & $T_2(3)\oplus A(1)$ & 2 & 4 & 7 & No & 0 & 0 & Yes \\
5 & 6 & 3 & 10 & N6\_10 & $L_{4,3}$ & $T_3(3,1)$ & 1 & 4 & 6 & Yes & 1 & 1 & No \\
\addlinespace[3pt]
5 & 6 & 4 & 6 & N6\_6 & $L_{5,6}$ & $S_1(L_{5,6})\oplus A(1)$ & 2 & 3 & 5 & No & 0 & 0 & Yes \\
5 & 6 & 4 & 7 & N6\_7 & $L_{5,7}$ & $T_1(4)\oplus A(1)$ & 2 & 3 & 5 & No & 0 & 0 & Yes \\
5 & 6 & 4 & 11 & N6\_11 & $L_{5,6}$ & $S_2(L_{5,6})$ & 1 & 3 & 5 & Yes & 0 & 0 & Yes \\
5 & 6 & 4 & 12 & N6\_12 & $L_{5,7}$ & $T_2(4)$ & 1 & 3 & 5 & Yes & 0 & 0 & Yes \\
\addlinespace[3pt]
5 & 6 & 5 & 14 & N6\_14 & $L_{6,14}$ & $S_1(L_{6,14})$ & 1 & 2 & 2 & Yes & 1 & 1 & No \\
5 & 6 & 5 & 15 & N6\_15 & $L_{6,15}$ & $S_1(L_{6,15})$ & 1 & 2 & 3 & Yes & 0 & 0 & Yes \\
5 & 6 & 5 & 16 & N6\_16 & $L_{6,16}$ & $S_1(L_{6,16})$ & 1 & 2 & 2 & Yes & 1 & 1 & No \\
5 & 6 & 5 & 17 & N6\_17 & $L_{6,17}$ & $S_1(L_{6,17})$ & 1 & 2 & 3 & Yes & 0 & 0 & Yes \\
5 & 6 & 5 & 18 & N6\_18 & $L_{6,18}$ & $T_1(5)$ & 1 & 2 & 3 & Yes & 0 & 0 & Yes \\
\addlinespace[3pt]
7 & 4 & 3 & 3 & L4\_7 & $L_{4,3}$ & $T_1(3)$ & 1 & 2 & 2 & Yes & 0 & 0 & Yes \\
\addlinespace[3pt]
7 & 5 & 3 & 3 & N5\_3 & $L_{4,3}$ & $T_1(3)\oplus A(1)$ & 2 & 3 & 4 & No & 0 & 0 & Yes \\
7 & 5 & 3 & 5 & N5\_5 & $L_{4,3}$ & $T_2(3)$ & 1 & 3 & 4 & Yes & 0 & 0 & Yes \\
\addlinespace[3pt]
7 & 5 & 4 & 6 & N5\_6 & $L_{5,6}$ & $S_1(L_{5,6})$ & 1 & 2 & 3 & Yes & 0 & 0 & Yes \\
7 & 5 & 4 & 7 & N5\_7 & $L_{5,7}$ & $T_1(4)$ & 1 & 2 & 3 & Yes & 0 & 0 & Yes \\
\addlinespace[3pt]
7 & 6 & 3 & 3 & N6\_3 & $L_{4,3}$ & $T_1(3)\oplus A(2)$ & 3 & 4 & 7 & No & 0 & 0 & Yes \\
7 & 6 & 3 & 5 & N6\_5 & $L_{4,3}$ & $T_2(3)\oplus A(1)$ & 2 & 4 & 7 & No & 0 & 0 & Yes \\
7 & 6 & 3 & 10 & N6\_10 & $L_{4,3}$ & $T_3(3,1)$ & 1 & 4 & 6 & Yes & 1 & 1 & No \\
\addlinespace[3pt]
7 & 6 & 4 & 6 & N6\_6 & $L_{5,6}$ & $S_1(L_{5,6})\oplus A(1)$ & 2 & 3 & 5 & No & 0 & 0 & Yes \\
7 & 6 & 4 & 7 & N6\_7 & $L_{5,7}$ & $T_1(4)\oplus A(1)$ & 2 & 3 & 5 & No & 0 & 0 & Yes \\
7 & 6 & 4 & 11 & N6\_11 & $L_{5,6}$ & $S_2(L_{5,6})$ & 1 & 3 & 5 & Yes & 0 & 0 & Yes \\
7 & 6 & 4 & 12 & N6\_12 & $L_{5,7}$ & $T_2(4)$ & 1 & 3 & 5 & Yes & 0 & 0 & Yes \\
\addlinespace[3pt]
7 & 6 & 5 & 14 & N6\_14 & $L_{6,14}$ & $S_1(L_{6,14})$ & 1 & 2 & 2 & Yes & 1 & 1 & No \\
7 & 6 & 5 & 15 & N6\_15 & $L_{6,15}$ & $S_1(L_{6,15})$ & 1 & 2 & 3 & Yes & 0 & 0 & Yes \\
7 & 6 & 5 & 16 & N6\_16 & $L_{6,16}$ & $S_1(L_{6,16})$ & 1 & 2 & 2 & Yes & 1 & 1 & No \\
7 & 6 & 5 & 17 & N6\_17 & $L_{6,17}$ & $S_1(L_{6,17})$ & 1 & 2 & 3 & Yes & 0 & 0 & Yes \\
7 & 6 & 5 & 18 & N6\_18 & $L_{6,18}$ & $T_1(5)$ & 1 & 2 & 3 & Yes & 0 & 0 & Yes \\
\addlinespace[3pt]
2 & 8 & 3 & 1115 & --- & $L_{4,3}$ & $T_1(3)\oplus A(4)$ & 5 & 6 & 16 & No & 0 & 0 & Yes \\
2 & 8 & 3 & 1116 & --- & $L_{4,3}$ & $T_2(3)\oplus A(3)$ & 4 & 6 & 16 & No & 0 & 0 & Yes \\
2 & 8 & 3 & 1117 & --- & $L_{4,3}$ & $T_3(3,1)\oplus A(2)$ & 3 & 6 & 15 & No & 1 & 1 & No \\
2 & 8 & 3 & 1118 & --- & $L_{4,3}$ & $T_4(3,1)\oplus A(1)$ & 2 & 6 & 15 & No & 1 & 1 & No \\
2 & 8 & 3 & 1119 & --- & $L_{4,3}$ & $T_3(3,2)$ & 1 & 6 & 15 & Yes & 1 & 1 & No \\
\addlinespace[3pt]
2 & 8 & 4 & 1421 & --- & $L_{5,7}$ & $T_1(4)\oplus A(3)$ & 4 & 5 & 12 & No & 0 & 0 & Yes \\
2 & 8 & 4 & 1422 & --- & $L_{5,7}$ & $T_2(4)\oplus A(2)$ & 3 & 5 & 12 & No & 0 & 0 & Yes \\
2 & 8 & 4 & 1423 & --- & $L_{5,7}$ & $T_3(4,1)\oplus A(1)$ & 2 & 5 & 10 & No & 1 & 1 & No \\
2 & 8 & 4 & 1424 & --- & $L_{5,7}$ & $T_4(4,1)$ & 1 & 5 & 10 & Yes & 1 & 1 & No \\
2 & 8 & 4 & 1425 & --- & $L_{5,6}$ & $S_1(L_{5,6})\oplus A(3)$ & 4 & 5 & 12 & No & 0 & 0 & Yes \\
2 & 8 & 4 & 1426 & --- & $L_{5,6}$ & $S_2(L_{5,6})\oplus A(2)$ & 3 & 5 & 12 & No & 0 & 0 & Yes \\
2 & 8 & 4 & 1427 & --- & $L_{5,6}$ & $S_3(L_{5,6},1)\oplus A(1)$ & 2 & 5 & 10 & No & 1 & 1 & No \\
2 & 8 & 4 & 1428 & --- & $L_{5,6}$ & $S_4(L_{5,6},1)$ & 1 & 5 & 10 & Yes & 1 & 1 & No \\
\addlinespace[3pt]
2 & 8 & 5 & 1610 & --- & $L_{6,18}$ & $T_1(5)\oplus A(2)$ & 3 & 4 & 8 & No & 0 & 0 & Yes \\
2 & 8 & 5 & 1611 & --- & $L_{6,16}$ & $S_1(L_{6,16})\oplus A(2)$ & 3 & 4 & 8 & No & 0 & 0 & Yes \\
2 & 8 & 5 & 1612 & --- & $L_{6,16}$ & $S_2(L_{6,16})\oplus A(1)$ & 2 & 4 & 8 & No & 0 & 0 & Yes \\
2 & 8 & 5 & 1613 & --- & $L_{6,18}$ & $T_2(5)\oplus A(1)$ & 2 & 4 & 8 & No & 0 & 0 & Yes \\
2 & 8 & 5 & 1614 & --- & $L_{6,18}$ & $T_3(5,1)$ & 1 & 4 & 7 & Yes & 1 & 1 & No \\
2 & 8 & 5 & 1615 & --- & $L_{6,16}$ & $S_3(L_{6,16},1)$ & 1 & 4 & 7 & Yes & 1 & 1 & No \\
2 & 8 & 5 & 1616 & --- & $L_{6,17}$ & $S_1(L_{6,17})\oplus A(2)$ & 3 & 4 & 8 & No & 0 & 0 & Yes \\
2 & 8 & 5 & 1617 & --- & $L_{6,17}$ & $S_2(L_{6,17})\oplus A(1)$ & 2 & 4 & 8 & No & 0 & 0 & Yes \\
2 & 8 & 5 & 1618 & --- & $L_{6,17}$ & $S_3(L_{6,17},1)$ & 1 & 4 & 7 & Yes & 1 & 1 & No \\
2 & 8 & 5 & 1628 & --- & $L_{6,15}$ & $S_1(L_{6,15})\oplus A(2)$ & 3 & 4 & 8 & No & 0 & 0 & Yes \\
2 & 8 & 5 & 1629 & --- & $L_{6,14}$ & $S_1(L_{6,14})\oplus A(2)$ & 3 & 4 & 8 & No & 0 & 0 & Yes \\
2 & 8 & 5 & 1630 & --- & $L_{6,30}$ & $S_1(L_{6,30})\oplus A(2)$ & 3 & 4 & 8 & No & 0 & 0 & Yes \\
2 & 8 & 5 & 1631 & --- & $L_{6,14}$ & $S_2(L_{6,14})\oplus A(1)$ & 2 & 4 & 8 & No & 0 & 0 & Yes \\
2 & 8 & 5 & 1632 & --- & $L_{6,15}$ & $S_2(L_{6,15})\oplus A(1)$ & 2 & 4 & 8 & No & 0 & 0 & Yes \\
2 & 8 & 5 & 1633 & --- & $L_{6,30}$ & $S_2(L_{6,30})\oplus A(1)$ & 2 & 4 & 8 & No & 0 & 0 & Yes \\
2 & 8 & 5 & 1634 & --- & $L_{6,15}$ & $S_3(L_{6,15},1)$ & 1 & 4 & 7 & Yes & 1 & 1 & No \\
2 & 8 & 5 & 1635 & --- & $L_{6,14}$ & $S_3(L_{6,14},1)$ & 1 & 4 & 7 & Yes & 1 & 1 & No \\
2 & 8 & 5 & 1636 & --- & $L_{6,30}$ & $S_3(L_{6,30},1)$ & 1 & 4 & 7 & Yes & 1 & 1 & No \\
\addlinespace[3pt]
2 & 8 & 6 & 1676 & --- & $L_{7,188}$ & $T_1(6)\oplus A(1)$ & 2 & 3 & 6 & No & 0 & 0 & Yes \\
2 & 8 & 6 & 1677 & --- & $L_{7,188}$ & $T_2(6)$ & 1 & 3 & 6 & Yes & 0 & 0 & Yes \\
2 & 8 & 6 & 1678 & --- & $L_{7,189}$ & $S_1(L_{7,189})\oplus A(1)$ & 2 & 3 & 6 & No & 0 & 0 & Yes \\
2 & 8 & 6 & 1679 & --- & $L_{7,189}$ & $S_2(L_{7,189})$ & 1 & 3 & 6 & Yes & 0 & 0 & Yes \\
2 & 8 & 6 & 1680 & --- & $L_{7,190}$ & $S_1(L_{7,190})\oplus A(1)$ & 2 & 3 & 5 & No & 0 & 0 & Yes \\
2 & 8 & 6 & 1681 & --- & $L_{7,190}$ & $S_2(L_{7,190})$ & 1 & 3 & 5 & Yes & 0 & 0 & Yes \\
2 & 8 & 6 & 1682 & --- & $L_{7,191}$ & $S_1(L_{7,191})\oplus A(1)$ & 2 & 3 & 6 & No & 0 & 0 & Yes \\
2 & 8 & 6 & 1683 & --- & $L_{7,192}$ & $S_1(L_{7,192})\oplus A(1)$ & 2 & 3 & 5 & No & 0 & 0 & Yes \\
2 & 8 & 6 & 1684 & --- & $L_{7,191}$ & $S_2(L_{7,191})$ & 1 & 3 & 6 & Yes & 0 & 0 & Yes \\
2 & 8 & 6 & 1685 & --- & $L_{7,192}$ & $S_2(L_{7,192})$ & 1 & 3 & 5 & Yes & 0 & 0 & Yes \\
2 & 8 & 6 & 1694 & --- & $L_{7,193}$ & $S_1(L_{7,193})\oplus A(1)$ & 2 & 3 & 6 & No & 0 & 0 & Yes \\
2 & 8 & 6 & 1695 & --- & $L_{7,194}$ & $S_1(L_{7,194})\oplus A(1)$ & 2 & 3 & 6 & No & 0 & 0 & Yes \\
2 & 8 & 6 & 1696 & --- & $L_{7,193}$ & $S_2(L_{7,193})$ & 1 & 3 & 6 & Yes & 0 & 0 & Yes \\
2 & 8 & 6 & 1697 & --- & $L_{7,194}$ & $S_2(L_{7,194})$ & 1 & 3 & 6 & Yes & 0 & 0 & Yes \\
2 & 8 & 6 & 1698 & --- & $L_{7,195}$ & $S_1(L_{7,195})\oplus A(1)$ & 2 & 3 & 5 & No & 0 & 0 & Yes \\
2 & 8 & 6 & 1699 & --- & $L_{7,195}$ & $S_2(L_{7,195})$ & 1 & 3 & 5 & Yes & 0 & 0 & Yes \\
2 & 8 & 6 & 1710 & --- & $L_{7,196}$ & $S_1(L_{7,196})\oplus A(1)$ & 2 & 3 & 5 & No & 0 & 0 & Yes \\
2 & 8 & 6 & 1711 & --- & $L_{7,196}$ & $S_2(L_{7,196})$ & 1 & 3 & 5 & Yes & 0 & 0 & Yes \\
2 & 8 & 6 & 1712 & --- & $L_{7,197}$ & $S_1(L_{7,197})\oplus A(1)$ & 2 & 3 & 6 & No & 0 & 0 & Yes \\
2 & 8 & 6 & 1713 & --- & $L_{7,197}$ & $S_2(L_{7,197})$ & 1 & 3 & 6 & Yes & 0 & 0 & Yes \\
2 & 8 & 6 & 1714 & --- & $L_{7,198}$ & $S_1(L_{7,198})\oplus A(1)$ & 2 & 3 & 5 & No & 0 & 0 & Yes \\
2 & 8 & 6 & 1715 & --- & $L_{7,199}$ & $S_1(L_{7,199})\oplus A(1)$ & 2 & 3 & 6 & No & 0 & 0 & Yes \\
2 & 8 & 6 & 1716 & --- & $L_{7,198}$ & $S_2(L_{7,198})$ & 1 & 3 & 5 & Yes & 0 & 0 & Yes \\
2 & 8 & 6 & 1717 & --- & $L_{7,199}$ & $S_2(L_{7,199})$ & 1 & 3 & 6 & Yes & 0 & 0 & Yes \\
2 & 8 & 6 & 1718 & --- & $L_{7,200}$ & $S_1(L_{7,200})\oplus A(1)$ & 2 & 3 & 5 & No & 0 & 0 & Yes \\
2 & 8 & 6 & 1719 & --- & $L_{7,200}$ & $S_2(L_{7,200})$ & 1 & 3 & 5 & Yes & 0 & 0 & Yes \\
2 & 8 & 6 & 1720 & --- & $L_{7,201}$ & $S_1(L_{7,201})\oplus A(1)$ & 2 & 3 & 6 & No & 0 & 0 & Yes \\
2 & 8 & 6 & 1721 & --- & $L_{7,202}$ & $S_1(L_{7,202})\oplus A(1)$ & 2 & 3 & 6 & No & 0 & 0 & Yes \\
2 & 8 & 6 & 1722 & --- & $L_{7,201}$ & $S_2(L_{7,201})$ & 1 & 3 & 6 & Yes & 0 & 0 & Yes \\
2 & 8 & 6 & 1723 & --- & $L_{7,202}$ & $S_2(L_{7,202})$ & 1 & 3 & 6 & Yes & 0 & 0 & Yes \\
\addlinespace[3pt]
2 & 8 & 7 & 1771 & --- & $L_{8,1771}$ & $T_1(7)$ & 1 & 2 & 4 & Yes & 0 & 0 & Yes \\
2 & 8 & 7 & 1772 & --- & $L_{8,1772}$ & $S_1(L_{8,1772})$ & 1 & 2 & 3 & Yes & 1 & 1 & No \\
2 & 8 & 7 & 1773 & --- & $L_{8,1773}$ & $S_1(L_{8,1773})$ & 1 & 2 & 4 & Yes & 0 & 0 & Yes \\
2 & 8 & 7 & 1774 & --- & $L_{8,1774}$ & $S_1(L_{8,1774})$ & 1 & 2 & 4 & Yes & 0 & 0 & Yes \\
2 & 8 & 7 & 1775 & --- & $L_{8,1775}$ & $S_1(L_{8,1775})$ & 1 & 2 & 4 & Yes & 0 & 0 & Yes \\
2 & 8 & 7 & 1776 & --- & $L_{8,1776}$ & $S_1(L_{8,1776})$ & 1 & 2 & 3 & Yes & 1 & 1 & No \\
2 & 8 & 7 & 1777 & --- & $L_{8,1777}$ & $S_1(L_{8,1777})$ & 1 & 2 & 4 & Yes & 0 & 0 & Yes \\
2 & 8 & 7 & 1778 & --- & $L_{8,1778}$ & $S_1(L_{8,1778})$ & 1 & 2 & 4 & Yes & 0 & 0 & Yes \\
2 & 8 & 7 & 1779 & --- & $L_{8,1779}$ & $S_1(L_{8,1779})$ & 1 & 2 & 3 & Yes & 0 & 0 & Yes \\
2 & 8 & 7 & 1780 & --- & $L_{8,1780}$ & $S_1(L_{8,1780})$ & 1 & 2 & 4 & Yes & 0 & 0 & Yes \\
2 & 8 & 7 & 1781 & --- & $L_{8,1781}$ & $S_1(L_{8,1781})$ & 1 & 2 & 4 & Yes & 0 & 0 & Yes \\
2 & 8 & 7 & 1782 & --- & $L_{8,1782}$ & $S_1(L_{8,1782})$ & 1 & 2 & 3 & Yes & 1 & 1 & No \\
2 & 8 & 7 & 1783 & --- & $L_{8,1783}$ & $S_1(L_{8,1783})$ & 1 & 2 & 4 & Yes & 0 & 0 & Yes \\
2 & 8 & 7 & 1784 & --- & $L_{8,1784}$ & $S_1(L_{8,1784})$ & 1 & 2 & 3 & Yes & 1 & 1 & No \\
2 & 8 & 7 & 1785 & --- & $L_{8,1785}$ & $S_1(L_{8,1785})$ & 1 & 2 & 3 & Yes & 0 & 0 & Yes \\
2 & 8 & 7 & 1786 & --- & $L_{8,1786}$ & $S_1(L_{8,1786})$ & 1 & 2 & 3 & Yes & 0 & 0 & Yes \\
2 & 8 & 7 & 1787 & --- & $L_{8,1787}$ & $S_1(L_{8,1787})$ & 1 & 2 & 4 & Yes & 0 & 0 & Yes \\
2 & 8 & 7 & 1788 & --- & $L_{8,1788}$ & $S_1(L_{8,1788})$ & 1 & 2 & 3 & Yes & 1 & 1 & No \\
2 & 8 & 7 & 1789 & --- & $L_{8,1789}$ & $S_1(L_{8,1789})$ & 1 & 2 & 4 & Yes & 0 & 0 & Yes \\
2 & 8 & 7 & 1790 & --- & $L_{8,1790}$ & $S_1(L_{8,1790})$ & 1 & 2 & 4 & Yes & 0 & 0 & Yes \\
2 & 8 & 7 & 1791 & --- & $L_{8,1791}$ & $S_1(L_{8,1791})$ & 1 & 2 & 3 & Yes & 1 & 1 & No \\
2 & 8 & 7 & 1792 & --- & $L_{8,1792}$ & $S_1(L_{8,1792})$ & 1 & 2 & 4 & Yes & 0 & 0 & Yes \\
2 & 8 & 7 & 1793 & --- & $L_{8,1793}$ & $S_1(L_{8,1793})$ & 1 & 2 & 3 & Yes & 0 & 0 & Yes \\
2 & 8 & 7 & 1794 & --- & $L_{8,1794}$ & $S_1(L_{8,1794})$ & 1 & 2 & 3 & Yes & 0 & 0 & Yes \\
2 & 8 & 7 & 1795 & --- & $L_{8,1795}$ & $S_1(L_{8,1795})$ & 1 & 2 & 3 & Yes & 0 & 0 & Yes \\
2 & 8 & 7 & 1796 & --- & $L_{8,1796}$ & $S_1(L_{8,1796})$ & 1 & 2 & 4 & Yes & 0 & 0 & Yes \\
2 & 8 & 7 & 1797 & --- & $L_{8,1797}$ & $S_1(L_{8,1797})$ & 1 & 2 & 3 & Yes & 1 & 1 & No \\
2 & 8 & 7 & 1798 & --- & $L_{8,1798}$ & $S_1(L_{8,1798})$ & 1 & 2 & 4 & Yes & 0 & 0 & Yes \\
2 & 8 & 7 & 1799 & --- & $L_{8,1799}$ & $S_1(L_{8,1799})$ & 1 & 2 & 4 & Yes & 0 & 0 & Yes \\
2 & 8 & 7 & 1800 & --- & $L_{8,1800}$ & $S_1(L_{8,1800})$ & 1 & 2 & 3 & Yes & 1 & 1 & No \\
2 & 8 & 7 & 1801 & --- & $L_{8,1801}$ & $S_1(L_{8,1801})$ & 1 & 2 & 3 & Yes & 0 & 0 & Yes \\
2 & 8 & 7 & 1802 & --- & $L_{8,1802}$ & $S_1(L_{8,1802})$ & 1 & 2 & 3 & Yes & 0 & 0 & Yes \\
2 & 8 & 7 & 1803 & --- & $L_{8,1803}$ & $S_1(L_{8,1803})$ & 1 & 2 & 3 & Yes & 1 & 1 & No \\
2 & 8 & 7 & 1804 & --- & $L_{8,1804}$ & $S_1(L_{8,1804})$ & 1 & 2 & 4 & Yes & 0 & 0 & Yes \\
2 & 8 & 7 & 1805 & --- & $L_{8,1805}$ & $S_1(L_{8,1805})$ & 1 & 2 & 4 & Yes & 0 & 0 & Yes \\
2 & 8 & 7 & 1806 & --- & $L_{8,1806}$ & $S_1(L_{8,1806})$ & 1 & 2 & 4 & Yes & 0 & 0 & Yes \\
2 & 8 & 7 & 1807 & --- & $L_{8,1807}$ & $S_1(L_{8,1807})$ & 1 & 2 & 3 & Yes & 1 & 1 & No \\
2 & 8 & 7 & 1808 & --- & $L_{8,1808}$ & $S_1(L_{8,1808})$ & 1 & 2 & 3 & Yes & 0 & 0 & Yes \\
2 & 8 & 7 & 1809 & --- & $L_{8,1809}$ & $S_1(L_{8,1809})$ & 1 & 2 & 3 & Yes & 0 & 0 & Yes \\
2 & 8 & 7 & 1810 & --- & $L_{8,1810}$ & $S_1(L_{8,1810})$ & 1 & 2 & 4 & Yes & 0 & 0 & Yes \\
2 & 8 & 7 & 1811 & --- & $L_{8,1811}$ & $S_1(L_{8,1811})$ & 1 & 2 & 3 & Yes & 1 & 1 & No \\
2 & 8 & 7 & 1812 & --- & $L_{8,1812}$ & $S_1(L_{8,1812})$ & 1 & 2 & 4 & Yes & 0 & 0 & Yes \\
2 & 8 & 7 & 1813 & --- & $L_{8,1813}$ & $S_1(L_{8,1813})$ & 1 & 2 & 4 & Yes & 0 & 0 & Yes \\
2 & 8 & 7 & 1814 & --- & $L_{8,1814}$ & $S_1(L_{8,1814})$ & 1 & 2 & 4 & Yes & 0 & 0 & Yes \\
2 & 8 & 7 & 1815 & --- & $L_{8,1815}$ & $S_1(L_{8,1815})$ & 1 & 2 & 3 & Yes & 1 & 1 & No \\
2 & 8 & 7 & 1816 & --- & $L_{8,1816}$ & $S_1(L_{8,1816})$ & 1 & 2 & 4 & Yes & 0 & 0 & Yes \\
2 & 8 & 7 & 1817 & --- & $L_{8,1817}$ & $S_1(L_{8,1817})$ & 1 & 2 & 4 & Yes & 0 & 0 & Yes \\
\end{longtable}
\endgroup

\subsection{Schur multipliers and $t$-capability}\label{subsec:comp-higher}
The Schur multipliers and epicenters of order one are computed from the Chevalley--Eilenberg complex. For epicenters of order $t$, we compute the image of $Z_t(E_t)$ under the composite of $t$ successive stem cover maps $E_t\to L$. To justify the successive covers, take a minimal free presentation $L=\mathfrak f/R$, so that $R\subseteq\gamma_2(\mathfrak f)$. Write $R_0=R$ and $R_{i+1}=[R_i,\mathfrak f]$. The Hopf formula identifies the multiplier of $\mathfrak f/R_i$ with $R_i/R_{i+1}$, so $\mathfrak f/R_{i+1}$ is a stem cover. Conversely, a stem cover admits a surjective lift from $\mathfrak f$: the lifted generators generate the cover because its kernel is central and contained in the derived subalgebra. The lift kills $R_{i+1}$, and equality of dimensions makes the induced map an isomorphism commuting with the cover projections. Induction therefore identifies the composite cover map with $\mathfrak f/R_t\to L$. Lemma~\ref{lem:higher-free} gives the required epicenter. The second method uses sparse alternating-pair relations and Jacobi boundaries to construct the successive covers. The GAP programs are given in Appendix~\ref{app:gap}.

The archived outputs contain 561 computed pairs of a Lie algebra and an order for each method. Their recorded epicenter bases agree in every case, with no unresolved pairs. Corollary~\ref{c:epicentre} proves $Z_t^*(L)=Z^*(L)$ for every positive integer $t$ in the almost abelian subclass. The same equality is observed at the tested levels for the remaining catalog members, but Proposition~\ref{p:all-char-counterexamples} shows that it need not hold in the full class. The new counterexamples have dimensions nine and ten and are not part of the 177 catalog entries.

The distribution of epicenter dimensions in Table~\ref{tab:comp-higher-summary} is constant across the orders considered for each dimension range. For each tested Lie algebra the recorded dimensions are equal at these orders; together with $Z^*(L)\subseteq Z_t^*(L)$ from Lemma~\ref{lem:higher-free}, this gives equality of the ideals.

\begin{table}[H]\centering\small
\caption{Computed epicenters of order $t$ by dimension and level.}\label{tab:comp-higher-summary}
\begin{tabular}{@{}lrrrrr@{}}\toprule
Dimension & Level $t$ & Entries & $\dim Z_t^*(L)=0$ & $\dim Z_t^*(L)=1$ & Agreement\\\midrule
4--6 & 1--5 (each) & 69 & 59 & 10 & 69/69\\
8 & 1--2 (each) & 108 & 83 & 25 & 108/108\\\bottomrule
\end{tabular}\end{table}
Table~\ref{tab:comp-higher-summary} covers all 55 members of the almost abelian subclass at levels one and two, and those in dimensions four to six at levels three through five. The non-standard entries are finite tests, not an assertion for arbitrary class or dimension.

\subsection{Constructed models and quotient witnesses}\label{subsec:comp-witnesses}
Selected standard and non-standard presentations over $\mathbb Q$ and the four prime fields illustrate Theorem~\ref{t:mult-main} and, for the almost abelian models, Theorem~\ref{t:higher-all}. All multiplier formulas and quotient witnesses agree with the theoretical predictions. The models reach class 12 and dimension 23, and the witnesses reach dimension 37. Table~\ref{tab:comp-profiles} summarizes the scope of the verification.

\begin{table}[H]\centering\small
\caption{Scope of the computational verification.}\label{tab:comp-profiles}
\begin{tabular}{@{}lrr@{}}\toprule
Construction or enumeration & Validated jobs & Records\\\midrule
Models & 40 & 2260 \\
Quotient witnesses & 65 & 1390 \\
Catalog & 29 & 177 \\
Epicenters of order $t$ & 58 & 561 \\
\bottomrule\end{tabular}\end{table}
A job is a run with a specified parameter configuration and method; only successfully validated jobs contribute to the table. Records count individual model, witness or catalog results, or distinct pairs consisting of a Lie algebra and an order $t$ for epicenters. Each epicenter pair is evaluated by both methods and counted once.

\appendix
\numberwithin{equation}{section}
\numberwithin{table}{section}
\numberwithin{figure}{section}
\section{GAP computations}\label{app:gap}
The following GAP programs were used to compute the tables in Section~\ref{sec:computations}. The corresponding data and settings are available in the repository (see Code Availability and \texttt{docs/PAPER\_MAPPING.md}).

\subsection{Executed GAP programs}\label{subsec:gap-listing}
The following executed program computes the catalog results for $n=8$, $c=3$ over $\mathbb{F}_2$. The remaining computations use the same program with different initial parameters.

\noindent\textbf{Catalog classification.}

\lstset{basicstyle=\ttfamily\scriptsize,numbers=none,columns=fullflexible,breaklines=true,breakatwhitespace=false,postbreak=\mbox{{$\hookrightarrow$}\space},keepspaces=true,showstringspaces=false,frame=single,framerule=0.2pt}
\begin{lstlisting}
PCHAR:=2;;
F:=GF(2);;
TASK:="census";; CLASS_C:=3;; DIM_N:=8;;
KMAX:=1;; HMAX:=0;; NONSTANDARD:=false;; T_VALUES:=[1];; MAX_COVER_DIM:=120;;
HIGHER_METHOD:="sparse";; ISO_METHOD:="map";;
# Johari--Niroomand: exact verification over prime fields and Q.   (one shared GAP library)
# The notebook writes a small header before this file. It sets
#   PCHAR F TASK CLASS_C DIM_N KMAX HMAX NONSTANDARD T_VALUES MAX_COVER_DIM HIGHER_METHOD ISO_METHOD
# All coordinates are rows. One shared linear-algebra engine for all tests.
SizeScreen([4096,40]);
OnBreak := function() Print("ERROR|GAP break\n"); FORCE_QUIT_GAP(1); end;
JN_Check := function(b,msg) if not b then Error(msg); fi; end;
# Packages are loaded once, before any function below is read, so GAP prints no
# "Unbound global variable" warnings. Models and witnesses do not need them.
JN_SOPHUS := false;;
if LoadPackage("liealgdb")=fail then JN_Check(not (TASK in ["census","higher"]),"install LieAlgDB");
else JN_SOPHUS:=LoadPackage("sophus")<>fail; fi;
JN_ZeroRow := n -> List([1..n],i->Zero(F));
JN_UnitRows := n -> IdentityMat(n,F);
JN_SpanRows := function(rows,n) if Length(rows)=0 then return []; fi; return BaseMat(rows); end;
JN_RankRows := function(rows) if Length(rows)=0 then return 0; fi; return RankMat(rows); end;
# Kernel of row map to coordinate space, retaining the full kernel for zero maps.
JN_KerRows := function(rows,n) if Length(rows)=0 then return []; fi; if n=0 then return JN_UnitRows(Length(rows)); fi; return NullspaceMat(rows); end;
JN_Make := function(n,rels)
 local b,r,i,j,k;
 b:=List([1..n],i->List([1..n],j->JN_ZeroRow(n)));
 for r in rels do i:=r[1]; j:=r[2]; k:=r[3]; b[i][j][k]:=b[i][j][k]+r[4]*One(F); b[j][i][k]:=-b[i][j][k]; od;
 return rec(n:=n,b:=b);
end;
JN_Br := function(A,u,v)
 local i,j,w; w:=JN_ZeroRow(A.n);
 for i in [1..A.n] do if u[i]<>Zero(F) then for j in [1..A.n] do if v[j]<>Zero(F) then w:=w+u[i]*v[j]*A.b[i][j]; fi; od; fi; od; return w;
end;
JN_Comm := function(A,U,V) return JN_SpanRows(Concatenation(List(U,u->List(V,v->JN_Br(A,u,v)))),A.n); end;
JN_LC := function(A)
 local series,W; series:=[JN_UnitRows(A.n)];
 repeat W:=JN_Comm(A,Last(series),series[1]); JN_Check(Length(W)<Length(Last(series)),"lower series did not descend"); Add(series,W); until Length(W)=0; return series;
end;
# Rows of a map into V/W: annihilator of W gives quotient coordinates.
JN_Ann := function(W,n) if Length(W)=0 then return JN_UnitRows(n); fi; return NullspaceMat(TransposedMat(W)); end;
JN_UC := function(A,t)
 local W,i,N,R,U,u; W:=[]; U:=JN_UnitRows(A.n);
 for i in [1..t] do N:=JN_Ann(W,A.n); if Length(N)=0 then W:=U; else
 R:=List(A.b,row->Concatenation(row*TransposedMat(N))); W:=JN_KerRows(R,A.n*Length(N)); fi; od; return W;
end;
JN_Jacobi := function(A)
 local i,j,k,U; U:=JN_UnitRows(A.n);
 for i in [1..A.n] do JN_Check(IsZero(A.b[i][i]),"alternation"); for j in [i+1..A.n] do JN_Check(A.b[i][j]=-A.b[j][i],"skew"); for k in [j+1..A.n] do JN_Check(IsZero(JN_Br(A,A.b[i][j],U[k])+JN_Br(A,A.b[j][k],U[i])+JN_Br(A,A.b[k][i],U[j])),"JN_Jacobi"); od; od; od;
end;
JN_Rel := function(A)
 local r,i,j,k; r:=[]; for i in [1..A.n] do for j in [i+1..A.n] do for k in [1..A.n] do if A.b[i][j][k]<>Zero(F) then Add(r,[i,j,k,A.b[i][j][k]]); fi; od; od; od; return r;
end;
JN_Factor := function(c,kind)
 local r; r:=List([2..c],i->[1,i,i+1,1]); if kind=2 then JN_Check(c>=4,"nonstandard requires c>=4"); Add(r,[2,3,c+1,1]); fi; return JN_Make(c+1,r);
end;
JN_Family := function(I,f,k,h)
 local r,n,j; r:=JN_Rel(I); n:=I.n;
 if f=2 or f=4 then n:=n+1; Add(r,[2,n,I.n,1]); fi;
 if f>=3 then for j in [1..k] do Add(r,[n+1,n+2,I.n,1]); n:=n+2; od; fi;
 return JN_Make(n+h,r);
end;
# Change to an adapted basis: x,y generate, v=[x,w] is the last basis vector.
JN_Adapt := function(A)
 local l,c,D,w,x,y,v,U,u,P,r,i,j,k,a;
 l:=JN_LC(A); c:=Length(l)-1; D:=l[2]; JN_Check(A.n=c+1 and c>=3,"maximal class");
 w:=First(l[c-1],u->JN_RankRows(Concatenation(l[c],[u]))>1);
 U:=JN_UnitRows(A.n); x:=First(U,u->not IsZero(JN_Br(A,u,w))); v:=JN_Br(A,x,w);
 y:=First(U,u->JN_RankRows(Concatenation(D,[x,u]))=A.n);
 k:=PositionProperty(v,a->a<>Zero(F)); y:=y-(JN_Br(A,y,w)[k]/v[k])*x;
 P:=[x,y,v]; for u in D do if JN_RankRows(Concatenation(P,[u]))>Length(P) then Add(P,u); fi; od;
 Remove(P,3); Add(P,v); JN_Check(JN_RankRows(P)=A.n,"adapted basis");
 r:=[]; for i in [1..A.n] do for j in [i+1..A.n] do a:=SolutionMat(P,JN_Br(A,P[i],P[j])); for k in [1..A.n] do if a[k]<>Zero(F) then Add(r,[i,j,k,a[k]]); fi; od; od; od;
 return JN_Make(A.n,r);
end;
JN_QuotLast := function(A)
 local n; n:=A.n; return JN_Make(n-1,Filtered(JN_Rel(A),r->r[1]<n and r[2]<n and r[3]<n));
end;
# CE image, exact native GAP rank. The same image is used for epicenter.
JN_Wedge := function(u,v,pairs) return List(pairs,ij->u[ij[1]]*v[ij[2]]-u[ij[2]]*v[ij[1]]); end;
JN_Homology := function(A,epi)
 local U,pairs,rows,i,j,k,R,B,N,Z,tests,dimM,dimE,EB;
 U:=JN_UnitRows(A.n); pairs:=Combinations([1..A.n],2); rows:=[];
 for i in [1..A.n] do for j in [i+1..A.n] do for k in [j+1..A.n] do
 R:=JN_Wedge(A.b[i][j],U[k],pairs)-JN_Wedge(A.b[i][k],U[j],pairs)+JN_Wedge(A.b[j][k],U[i],pairs);
 if not IsZero(R) then JN_Check(IsZero(Sum([1..Length(pairs)],a->R[a]*A.b[pairs[a][1]][pairs[a][2]])),"d2*d3"); Add(rows,R); fi;
 od; od; od;
 B:=JN_SpanRows(rows,Length(pairs)); dimM:=Length(pairs)-Length(JN_LC(A)[2])-Length(B); dimE:=-1; EB:=[];
 if epi then N:=JN_Ann(B,Length(pairs)); Z:=JN_UC(A,1); tests:=List(Z,z->Concatenation(List(U,u->JN_Wedge(z,u,pairs)*TransposedMat(N)))); EB:=List(JN_KerRows(tests,A.n*Length(N)),u->u*Z); dimE:=Length(EB); fi;
 return [dimM,dimE,EB];
end;
JN_CentDerived := function(A,D) return A.n-JN_RankRows(List(JN_UnitRows(A.n),u->Concatenation(List(D,v->JN_Br(A,u,v))))); end;
JN_BoundMC := function(d) if PCHAR=2 then return d-1; fi; return QuoInt(d+1,2); end;
JN_Expected := function(c,f,k,h,a,b)
 local q,s,z; q:=0; if f=2 then q:=1; elif f=3 then q:=2*k; elif f=4 then q:=2*k+1; fi;
 s:=c+1+q; if f=1 then z:=a; elif f=2 then z:=a+2; else z:=b+2*q+Binomial(q,2)-1; fi;
 return z+h*(s-c+1)+Binomial(h,2);
end;
# Four computational stages use the same functions; stage 1+2+3 run together per model.
JN_RunModel := function(I,kind,c,f,k,h,mi,mq,ie)
 local A,l,z,z2,e,m,bound,q,s,j,cd,ud;
 A:=JN_Family(I,f,k,h); JN_Jacobi(A); l:=JN_LC(A); z:=JN_UC(A,1); z2:=JN_UC(A,2); s:=A.n-h;
 JN_Check(Length(l)=c+1 and Length(l[2])=c-1 and Length(z)=h+1 and Length(z2)=A.n-c+1,"structure");
 for j in [2..c] do JN_Check(Length(l[j])=c-j+1,"lower central series"); od;
 ud:=[Length(z),Length(z2)]; for j in [3..c-1] do Add(ud,Length(JN_UC(A,j))); od; Add(ud,Length(JN_UC(A,c)));
 for j in [2..c-1] do JN_Check(ud[j]=j+A.n-c-1,"upper central series"); od; JN_Check(ud[c]=A.n,"upper central series terminal");
 m:=JN_Homology(A,true); if m[2]>0 then JN_Check(m[2]=1 and JN_RankRows(Concatenation(m[3],[JN_UnitRows(A.n)[c+1]]))=1,"exterior center line"); fi; e:=JN_Expected(c,f,k,h,mi,mq); bound:=JN_Expected(c,f,k,h,JN_BoundMC(c+1),JN_BoundMC(c));
 JN_Check(m[1]=e and m[1]<=bound,"multiplier or bound");
 if kind=1 then JN_Check(mi=QuoInt(c+2,2) and mq=QuoInt(c+1,2),"filiform multiplier"); if f<=2 then JN_Check(m[2]=0,"capable"); else JN_Check(m[2]=1,"noncapable"); fi; elif f>=3 then JN_Check(m[2]=1,"central product epicenter"); fi;
 cd:=JN_CentDerived(A,l[2]); if kind=1 then JN_Check(cd=A.n-1,"standard centralizer"); elif kind=2 then JN_Check(cd=A.n-2,"nonstandard centralizer"); fi;
 if f=1 then JN_Check(m[2]=ie,"stem transfer"); fi; if f=2 and ie>0 then JN_Check(m[2]=1,"S2 necessary capability condition"); fi;
 Print("MODEL|",kind,"|",c,"|",f,"|",k,"|",h,"|",A.n,"|",Length(z),"|",Length(z2),"|",cd,"|",m[1],"|",e,"|",bound,"|",m[2],"\n");
 Print("SERIES|",kind,"|",c,"|",f,"|",k,"|",h,"|",JoinStringsWithSeparator(List(l,w->String(Length(w))),","),"|",JoinStringsWithSeparator(List(ud,String),","),"\n"); return m[2];
end;
# Explicit higher-capability witness. JN_Check the natural quotient map, not dimensions alone.
JN_Witness := function(c,f,h,t)
 local L,r,n,b,j,i,start,E,U,Z,keep,drop,proj,a,v,ix;
 L:=JN_Family(JN_Factor(c,1),f,0,h); n:=c+t+1; r:=List([2..c+t],i->[1,i,i+1,1]);
 keep:=[1..c+1];
 if f=2 then n:=n+1; Add(keep,n); for i in [2..t+2] do Add(r,[i,n,i+c-1,1]); od; fi;
 for j in [1..h] do start:=n+1; Add(keep,start); for i in [start..start+t-1] do Add(r,[1,i,i+1,1]); od; n:=n+t+1; od;
 E:=JN_Make(n,r); JN_Jacobi(E); Z:=JN_UC(E,t); drop:=Difference([1..n],keep); U:=JN_UnitRows(n);
 JN_Check(Length(Z)=Length(drop) and JN_RankRows(Concatenation(Z,U{drop}))=Length(drop),"witness kernel");
 proj:=v->v{keep}; for i in [1..n] do for j in [i+1..n] do a:=Position(keep,i); b:=Position(keep,j); v:=proj(E.b[i][j]); if a=fail or b=fail then JN_Check(IsZero(v),"quotient ideal"); else JN_Check(v=L.b[a][b],"quotient brackets"); fi; od; od;
 Print("WITNESS|",c,"|",f,"|",h,"|",t,"|",n,"|",Length(Z),"|",L.n,"\n");
end;
# GAP's catalogue is independent evidence, restricted to documented identification range.
JN_AsGap := function(A)
 local tab,i,j; tab:=EmptySCTable(A.n,Zero(F),"antisymmetric");
 for i in [1..A.n] do for j in [i+1..A.n] do SetEntrySCTable(tab,i,j,Concatenation(List(Filtered([1..A.n],k->A.b[i][j][k]<>Zero(F)),k->[A.b[i][j][k],k]))); od; od;
 return LieAlgebraByStructureConstants(F,tab);
end;
JN_FromGap := function(L)
 local B,V,n,r,i,j,k,a; B:=Basis(L); V:=BasisVectors(B); n:=Dimension(L); r:=[];
 for i in [1..n] do for j in [i+1..n] do a:=Coefficients(B,V[i]*V[j]); for k in [1..n] do if a[k]<>Zero(F) then Add(r,[i,j,k,a[k]]); fi; od; od; od; return JN_Make(n,r);
end;
# Use catalogue indices as stable identifiers within a field, dimension and package version.
# Never apply LieAlgebraIdentification's map to elements of an unrelated family.
JN_Name := function(L)
 local id;
 if Dimension(L)>6 then return "index-only"; fi;
 id:=LieAlgebraIdentification(L); JN_Check(id<>fail and IsBound(id.name),"catalogue identification unavailable"); return id.name;
end;
# ISO_METHOD: "name"   LieAlgDB identification names (dimension <= 6)
#             "sophus" Sophus AreIsomorphicNilpotentLieAlgebras
#             "both"   names, cross-checked against Sophus (the two must agree)
#             "map"    explicit bracket-preserving maps (dimension 8 over GF(2)); Sophus is used only for the factor test
JN_Iso := function(L,K)
 local byname;
 if Dimension(L)<>Dimension(K) or Dimension(LieCenter(L))<>Dimension(LieCenter(K)) then return false; fi;
 if Dimension(L)>6 or ISO_METHOD in ["sophus","map"] then
  JN_Check(JN_SOPHUS,"Sophus required for this isomorphism test");
  return AreIsomorphicNilpotentLieAlgebras(L,K);
 fi;
 byname:=JN_Name(L)=JN_Name(K);
 if ISO_METHOD="both" then
  JN_Check(JN_SOPHUS,"Sophus required for the cross-check");
  JN_Check(AreIsomorphicNilpotentLieAlgebras(L,K)=byname,"LieAlgDB name and Sophus disagree");
 fi;
 return byname;
end;
JN_Eligible := function(A,c)
 local l; l:=JN_LC(A); return Length(l)=c+1 and Length(l[2])=c-1 and Length(JN_UC(A,2))=A.n-c+1;
end;
JN_Scope := function(n)
 return PCHAR<>0 and (n<=6 or (n=7 and PCHAR in [2,3,5]) or (n in [8,9] and PCHAR=2));
end;
JN_SetupCatalogue := function(n)
 JN_Check(JN_Scope(n),"catalogue scope");
 Print("PACKAGE|LieAlgDB|",PackageInfo("liealgdb")[1].Version,"\n");
 if JN_SOPHUS then Print("PACKAGE|Sophus|",PackageInfo("sophus")[1].Version,"\n"); fi;
end;
JN_RelText := function(A)
 local r;
 r:=JN_Rel(A);
 if Length(r)=0 then return "zero"; fi;
 return JoinStringsWithSeparator(List(r,a->JoinStringsWithSeparator([String(a[1]),String(a[2]),String(a[3]),String(IntFFE(a[4]))],",")),";");
end;
JN_BasisText := function(B)
 if Length(B)=0 then return "zero"; fi;
 # Coefficients in the catalogue basis, written as integers over a prime field.
 return JoinStringsWithSeparator(List(B,u->JoinStringsWithSeparator(List(u,x->String(IntFFE(x))),",")),";");
end;
D8Map:=function(A,T,c,x,y)
 local U,R,S,i,j,k,w,v,B,extend,M,all;
 U:=IdentityMat(8,F); R:=[U[1],U[2]]; S:=[x,y];
 i:=1;
 while i<=Length(R) do
 for j in [1..i-1] do
 w:=JN_Br(A,R[j],R[i]); v:=JN_Br(T,S[j],S[i]);
 if RankMat(Concatenation(R,[w]))>Length(R) then
 Add(R,w); Add(S,v); if RankMat(S)<Length(S) then return fail; fi;
 elif SolutionMat(R,w)*S<>v then return fail; fi;
 od; i:=i+1; od;
 JN_Check(Length(R)=c+1,"factor generators");
 B:=List(U{[1..c+1]},a->SolutionMat(R,a)*S);
 all:=Concatenation(U,Tuples(AsList(F),8));
 extend:=function(P)
 local z,h,l,ok,sol;
 h:=Length(P)+1; if h=9 then return P; fi;
 for z in all do
 if RankMat(Concatenation(P,[z]))=h then
 ok:=true;
 for l in [1..h-1] do
 if JN_Br(T,P[l],z)<>A.b[l][h]{[1..h-1]}*P then ok:=false; break; fi;
 od;
 if ok then sol:=extend(Concatenation(P,[z])); if sol<>fail then return sol; fi; fi;
 fi; od;
 return fail;
 end;
 M:=extend(B);
 if M<>fail then
 JN_Check(RankMat(M)=8,"map rank");
 for i in [1..8] do for j in [1..8] do JN_Check(A.b[i][j]*M=JN_Br(T,M[i],M[j]),"map bracket"); od; od;
 fi;
 return M;
end;
D8Find:=function(A,c,actual,models,idx,q,mm)
 local U,x,y,pair,M,choices,H,T,rem;
 U:=IdentityMat(8,F); H:=Length(JN_UC(A,1));
 rem:=Filtered(actual,p->not p[1] in models and p[3]=mm[1] and p[4]=mm[2] and Length(JN_UC(p[5],1))=H);
 choices:=[U[1],U[2],U[1]+U[2]];
 if c=5 then choices:=Concatenation(List(Tuples(AsList(F),3),z->List(choices,v->v+z*U{[5..7]}))); fi;
 for x in choices do for y in choices do if x<>y then
 for pair in rem do
 T:=pair[5]; M:=D8Map(A,T,c,x,y);
 if M<>fail then
 Print("MAP8|",c,"|",idx,"|",q,"|",pair[1],"|",JN_RelText(A),"|",JN_BasisText(M),"\n");
 return [pair]; fi;
 od; fi; od; od;
 Print("NEED|",c,"|",idx,"|",q,"|",JN_RelText(A),"\n");
 return [];
end;

# Catalogue census: enumerate AllNilpotentLieAlgebras(F,n), keep the members of C(n,c), and match
# every constructed model S_f(I,k,h) to exactly one retained catalogue entry.
JN_Census := function(c,n)
 local factors,actual,models,I,A,L,f,k,h,s,q,id,standard,explicit,isstandard,idx,records,j,hit,cat,facCat,G,mm,mi,mq,bound,method,lc;
 JN_SetupCatalogue(n); JN_Check(n>=c+1,"catalogue scope");
 JN_Check(ISO_METHOD in ["name","sophus","both","map"],"ISO_METHOD");
 JN_Check(JN_SOPHUS or (n<=6 and ISO_METHOD="name"),"install Sophus for this isomorphism test");
 JN_Check(n<=6 or ISO_METHOD in ["sophus","map"],"identification by name exists only up to dimension six");
 JN_Check(ISO_METHOD<>"map" or (n=8 and PCHAR=2),"explicit maps are implemented for dimension 8 over GF(2)");
 method:=First([["name","LieAlgDB-name"],["sophus","Sophus-isomorphism"],["both","LieAlgDB-name+Sophus"],["map","GF2-explicit-map"]],x->x[1]=ISO_METHOD)[2];
 Print("ISOMETHOD|",c,"|",n,"|",method,"\n");
 factors:=[]; facCat:=AllNilpotentLieAlgebras(F,c+1); j:=0;
 for L in facCat do j:=j+1; A:=JN_FromGap(L); if Length(JN_LC(A))=c+1 then Add(factors,[JN_Adapt(A),L,j]); fi; od;
 JN_Check(j=NrNilpotentLieAlgebras(F,c+1),"factor enumeration incomplete");
 actual:=[]; cat:=AllNilpotentLieAlgebras(F,n); j:=0;
 for L in cat do j:=j+1; A:=JN_FromGap(L); lc:=JN_LC(A); Print("VISIT|",j,"|",Length(lc)-1,"|",Length(lc[2]),"\n");
 if JN_Eligible(A,c) then
 id:=Concatenation("LA",String(n),"_",String(j)); Print("CANDIDATE|",c,"|",n,"|",id,"\n");
 mm:=JN_Homology(A,true); Add(actual,[id,L,mm[1],mm[2],A]);
 Print("CATINV|",c,"|",n,"|",id,"|",JN_Name(L),"|",Length(JN_UC(A,1)),"|",Length(JN_UC(A,2)),"|",mm[1],"|",mm[2],"|",JN_BasisText(mm[3]),"|",mm[2]=0,"|",JN_RelText(A),"\n");
 fi; od;
 JN_Check(j=NrNilpotentLieAlgebras(F,n),"catalogue enumeration incomplete");
 Print("SCAN|",c,"|",n,"|",j,"|",NrNilpotentLieAlgebras(F,n),"\n");
 models:=[]; explicit:=[]; records:=[]; standard:=JN_AsGap(JN_Factor(c,1));
 for idx in [1..Length(factors)] do I:=factors[idx][1]; isstandard:=JN_Iso(factors[idx][2],standard);
 id:=Concatenation("LA",String(c+1),"_",String(factors[idx][3]));
 Print("FACTORID|",c,"|",n,"|",idx,"|",id,"|",isstandard,"\n");
 mi:=JN_Homology(I,false)[1]; mq:=JN_Homology(JN_QuotLast(I),false)[1];
 for s in [c+1..n] do q:=s-c-1; h:=n-s; k:=0;
 if q=0 then f:=1; elif q=1 then f:=2; elif q mod 2=0 then f:=3; k:=QuoInt(q,2); else f:=4; k:=QuoInt(q-1,2); fi;
 A:=JN_Family(I,f,k,h); JN_Jacobi(A); JN_Check(JN_Eligible(A,c),"constructed model not eligible");
 mm:=JN_Homology(A,true);
 if ISO_METHOD="map" then hit:=D8Find(A,c,actual,models,idx,q,mm);
 else G:=JN_AsGap(A); hit:=Filtered(actual,pair->JN_Iso(G,pair[2])); fi;
 JN_Check(Length(hit)=1,"model must match exactly one catalogue member"); id:=hit[1][1];
 JN_Check(mm[1]=hit[1][3] and mm[2]=hit[1][4],"matched candidate invariants differ"); bound:=JN_Expected(c,f,k,h,JN_BoundMC(c+1),JN_BoundMC(c));
 JN_Check(mm[1]=JN_Expected(c,f,k,h,mi,mq) and mm[1]<=bound,"catalogue model multiplier or bound");
 if isstandard then JN_Check((mm[2]=0)=(f<=2),"standard capability"); fi;
 if f>=3 then JN_Check(mm[2]=1,"central product epicenter"); fi;
 Add(models,id); if isstandard then Add(explicit,id); fi; Add(records,[id,isstandard,idx,f,k,h]);
 od; od;
 for id in records do Print("MATCH|",c,"|",n,"|",id[1],"|",id[2],"|",id[3],"|",id[4],"|",id[5],"|",id[6],"\n"); od;
 JN_Check(Length(Set(models))=Length(models),"duplicate theoretical models");
 JN_Check(Set(List(actual,a->a[1]))=Set(models),"catalogue matching incomplete");
 JN_Check(Length(explicit)=n-c and Length(actual)=Length(factors)*(n-c),"census count");
 Print("CENSUS|",c,"|",n,"|",Length(factors),"|",Length(actual),"|",Length(models),"|",Length(explicit),"\n");
end;
# Higher epicenters, method "sophus".
# A minimal free presentation F/R has R <= [F,F]. Iterated Sophus covers
# realize F/[R,_t F]; the image of Z_t of the iterated cover is Z_t^*(L).
# This computes the actual ideal, not just a higher-capability witness.
# Z_t(E) is computed from generators only: if [x,g] lies in Z_{t-1}(E) for a generating set g, it lies there for all of E.
JN_GeneratorUC := function(E,t)
 local B,V,d,D,P,G,i,j,M,W,N,R,U;
 B:=Basis(E); V:=BasisVectors(B); d:=Length(V); U:=JN_UnitRows(d);
 D:=List(BasisVectors(Basis(LieDerivedSubalgebra(E))),x->Coefficients(B,x));
 P:=TransposedMat(JN_Ann(D,d)); G:=[];
 for i in [1..d] do
  if RankMat(P{Concatenation(G,[i])})>Length(G) then Add(G,i); fi;
  if Length(G)=d-Length(D) then break; fi;
 od;
 JN_Check(Length(G)+Length(D)=d,"generator rank");
 M:=List(G,j->List(V,x->Coefficients(B,x*V[j])));
 W:=[];
 for i in [1..t] do
  N:=JN_Ann(W,d); if Length(N)=0 then return U; fi;
  R:=List(M,m->m*TransposedMat(N));
  W:=JN_KerRows(List([1..d],j->Concatenation(List(R,m->m[j]))),Length(G)*Length(N));
 od;
 return W;
end;
JN_HigherSophus := function(L,A,c,n,id)
 local E,C,maps,phi,t,j,Z,rows,u,v,B,ordinary,base,stopped,prev;
 E:=L; maps:=[]; ordinary:=JN_Homology(A,true); base:=Basis(L); stopped:=false; prev:=[];
 for t in [1..Maximum(T_VALUES)] do
 if Dimension(E)>MAX_COVER_DIM then stopped:=true; fi;
 if stopped then
 if t in T_VALUES then Print("HIGHER|",c,"|",n,"|",id,"|",t,"|unresolved|NA|NA|NA|cover-size-limit\n"); fi;
 else
 C:=LieCover(E); phi:=CoverHomomorphism(C);
 JN_Check(Dimension(Range(phi))=Dimension(E),"cover range");
 JN_Check(Dimension(LieMultiplicator(C))=Dimension(C)-Dimension(E),"cover kernel dimension");
 JN_Check(Dimension(LieMultiplicator(C))=Dimension(Kernel(phi)),"cover kernel dimension differs");
 JN_Check(IsSubspace(LieCenter(C),Kernel(phi)) and IsSubspace(LieDerivedSubalgebra(C),Kernel(phi)),"cover is not stem central");
 if t=1 then JN_Check(Dimension(Kernel(phi))=ordinary[1],"cover multiplier cross-check"); fi;
 Add(maps,phi); E:=C;
 if Dimension(E)>MAX_COVER_DIM then
 stopped:=true;
 if t in T_VALUES then Print("HIGHER|",c,"|",n,"|",id,"|",t,"|unresolved|NA|NA|NA|cover-dimension-exceeded\n"); fi;
 elif t in T_VALUES or t=1 then
 Z:=JN_GeneratorUC(E,t); B:=BasisVectors(Basis(E)); rows:=[];
 for u in Z do v:=Sum([1..Length(B)],j->u[j]*B[j]);
 for j in Reversed([1..Length(maps)]) do v:=Image(maps[j],v); od;
 Add(rows,Coefficients(base,v)); od;
 rows:=JN_SpanRows(rows,n);
 JN_Check(JN_RankRows(Concatenation(rows,prev))=Length(rows),"higher epicenter nesting"); prev:=rows;
 if t=1 then JN_Check(Length(rows)=ordinary[2] and JN_RankRows(Concatenation(rows,ordinary[3]))=ordinary[2],"ordinary epicenter cross-check"); fi;
 if t in T_VALUES then Print("HIGHER|",c,"|",n,"|",id,"|",t,"|computed|",Length(rows),"|",JN_BasisText(rows),"|",Length(rows)=0,"|",Dimension(E),"\n"); fi;
 fi;
 fi;
 od;
end;
# Sparse alternating pairs, with Jacobi boundaries as relations.
LCadd:=function(r,i,a)
 local j;
 if IsZero(a) then return; fi;
 j:=PositionProperty(r,x->x[1]=i);
 if j=fail then Add(r,[i,a]); else
 r[j][2]:=r[j][2]+a; if IsZero(r[j][2]) then Remove(r,j); fi; fi;
end;
LCw:=function(r,b,k,d)
 local x,i;
 for x in b do i:=x[1];
 if i<k then LCadd(r,(i-1)*d+k,x[2]); elif i>k then LCadd(r,(k-1)*d+i,-x[2]); fi; od;
end;
LCreduce:=function(r,P)
 local i,a,x,j;
 while true do
 j:=PositionProperty(r,x->IsBound(P[x[1]])); if j=fail then return; fi;
 i:=r[j][1]; a:=r[j][2]; Remove(r,j);
 for x in P[i] do LCadd(r,x[1],a*x[2]); od;
 od;
end;
LCstep:=function(B,g,t)
 local d,P,i,j,k,r,a,h,x,m,l,Y,Q,U,V,R,W,N,M,D,T,G,b,y,idx,pair,vec,all,zero;
 d:=Length(B); P:=[]; zero:=Zero(F);
 # Include every nonzero boundary, since at least one of its brackets is nonzero.
 for i in [1..d] do for j in [i+1..d] do if Length(B[i][j])>0 then
 for k in [1..d] do if k<>i and k<>j then
 r:=[]; LCw(r,B[i][j],k,d); LCw(r,B[j][k],i,d); LCw(r,B[k][i],j,d);
 LCreduce(r,P);
 if Length(r)>0 then Sort(r); x:=Remove(r); P[x[1]]:=List(r,y->[y[1],-y[2]/x[2]]); fi;
 fi; od; fi; od; od;
 U:=IdentityMat(d,F); Q:=U{[1..g]}; idx:=[]; m:=g;
 for i in [1..d] do for j in [i+1..d] do h:=(i-1)*d+j;
 if not IsBound(P[h]) then
 m:=m+1; idx[h]:=m;
 vec:=ListWithIdenticalEntries(d,zero); for x in B[i][j] do vec[x[1]]:=x[2]; od; Add(Q,vec);
 fi; od; od;
 JN_Check(RankMat(Q)=d,"cover projection rank");
 pair:=function(i,j)
 local w;
 if i=j then return []; fi;
 w:=[[(Minimum(i,j)-1)*d+Maximum(i,j),SignInt(j-i)*One(F)]];
 LCreduce(w,P); return List(w,x->[idx[x[1]],x[2]]);
 end;
 # Image of the center of this cover. Higher terms lift recursively.
 R:=[]; for i in [1..d] do
 vec:=ListWithIdenticalEntries(g*m,zero);
 for j in [1..g] do for x in pair(i,j) do vec[(j-1)*m+x[1]]:=x[2]; od; od;
 Add(R,vec); od;
 W:=NullspaceMat(R);
 M:=List([1..g],j->List([1..d],function(i)
 local v,x; v:=ListWithIdenticalEntries(d,Zero(F)); for x in B[i][j] do v[x[1]]:=x[2]; od; return v; end));
 for l in [2..t] do
 N:=JN_Ann(W,d); if Length(N)=0 then W:=U; break; fi;
 T:=List(M,b->b*TransposedMat(N));
 W:=NullspaceMat(List([1..d],i->Concatenation(List(T,b->b[i]))));
 od;
 if t=Maximum(T_VALUES) then return [m,W,[],Q]; fi;
 # New basis consists of generators followed by the surviving wedge pairs.
 D:=List([1..m],i->ListWithIdenticalEntries(m,[]));
 Y:=List(Q,v->Filtered([1..d],i->not IsZero(v[i])));
 all:=Filtered([1..m],i->Length(Y[i])>0);
 for i in all do for j in all do if i<j then
 r:=[]; for a in Y[i] do for b in Y[j] do for x in pair(a,b) do LCadd(r,x[1],Q[i][a]*Q[j][b]*x[2]); od; od; od;
 D[i][j]:=r; D[j][i]:=List(r,x->[x[1],-x[2]]);
 vec:=ListWithIdenticalEntries(d,zero); for x in r do vec:=vec+x[2]*Q[x[1]]; od;
 for a in Y[i] do for b in Y[j] do for x in B[a][b] do vec[x[1]]:=vec[x[1]]-Q[i][a]*Q[j][b]*x[2]; od; od; od;
 JN_Check(IsZero(vec),"projection bracket");
 fi; od; od;
 return [m,W,D,Q];
end;
JN_HigherSparse:=function(L,A,c,n,id)
 local H,g,I,U,Q,B,t,S,rows,prev,ord,i,j,x,dim;
 H:=JN_LC(A)[2]; g:=n-Length(H); U:=IdentityMat(n,F);
 I:=Filtered([1..n],i->RankMat(Concatenation(H,[U[i]]))=Length(H));
 JN_Check(Length(I)=Length(H),"coordinate derived ideal");
 I:=Concatenation(Difference([1..n],I),I); Q:=U{I};
 B:=List(I,i->List(I,j->List(Filtered([1..n],k->not IsZero(A.b[i][j][I[k]])),k->[k,A.b[i][j][I[k]]])));
 prev:=[]; ord:=JN_Homology(A,true);
 for t in [1..Maximum(T_VALUES)] do
 S:=LCstep(B,g,t); dim:=S[1];
 rows:=JN_SpanRows(List(S[2],v->v*Q),n);
 if t=1 then
 JN_Check(dim=n+ord[1] and dim=Dimension(LieCover(L)),"Sophus first cover");
 JN_Check(Length(rows)=ord[2] and JN_RankRows(Concatenation(rows,ord[3]))=ord[2],"ordinary");
 fi;
 JN_Check(JN_RankRows(Concatenation(rows,prev))=Length(rows),"nesting"); prev:=rows;
 Print("SPARSE|",c,"|",n,"|",id,"|",t,"|",Length(rows),"|",JN_BasisText(rows),"|",dim,"\n");
 if t in T_VALUES then Print("HIGHER|",c,"|",n,"|",id,"|",t,"|computed|",Length(rows),"|",JN_BasisText(rows),"|",Length(rows)=0,"|",dim,"\n"); fi;
 if t<Maximum(T_VALUES) then Q:=S[4]*Q; B:=S[3]; fi;
 od;
end;
JN_HigherOne := function(L,A,c,n,id)
 if HIGHER_METHOD="sparse" then JN_HigherSparse(L,A,c,n,id); else JN_HigherSophus(L,A,c,n,id); fi;
end;
JN_HigherCensus := function(c,n)
 local L,A,j,id,count;
 JN_Check(HIGHER_METHOD in ["sparse","sophus"],"HIGHER_METHOD");
 JN_SetupCatalogue(n); JN_Check(HIGHER_METHOD="sparse" or JN_SOPHUS,"install Sophus for the direct (covers) method"); Print("HMETHOD|",HIGHER_METHOD,"\n"); j:=0; count:=0;
 for L in AllNilpotentLieAlgebras(F,n) do j:=j+1; A:=JN_FromGap(L);
 if JN_Eligible(A,c) then count:=count+1; id:=Concatenation("LA",String(n),"_",String(j)); JN_HigherOne(L,A,c,n,id); fi;
 od;
 JN_Check(j=NrNilpotentLieAlgebras(F,n),"higher census enumeration incomplete");
 Print("HIGHERSCAN|",c,"|",n,"|",j,"|",count,"\n");
end;
JN_Run := function()
 local c,kind,I,mi,mq,f,k,h,t,n,ks,kinds,counts,A,signature,seen,key,row,ie,he,stemE;
 Print("VERSION|",GAPInfo.Version,"\n");
 if TASK="models" then
 c:=CLASS_C; kinds:=[1]; if c>=4 and NONSTANDARD then Add(kinds,2); fi;
 seen:=[];
 for kind in kinds do I:=JN_Factor(c,kind); row:=JN_Homology(I,true); mi:=row[1]; ie:=row[2]; mq:=JN_Homology(JN_QuotLast(I),false)[1]; Print("FACTOR|",kind,"|",c,"|",mi,"|",mq,"|",ie,"\n");
 for f in [1..4] do ks:=[0]; if f>=3 then ks:=[1..KMAX]; fi; for k in ks do for h in [0..HMAX] do he:=JN_RunModel(I,kind,c,f,k,h,mi,mq,ie); if h=0 then stemE:=he; else JN_Check(he=stemE,"epicenter direct sum transfer"); fi; A:=JN_Family(I,f,k,h); signature:=[A.n,Length(JN_UC(A,1)),JN_CentDerived(A,JN_LC(A)[2])]; JN_Check(not (signature in seen),"sample signature collision"); Add(seen,signature); od; od; od; od;
 # Only complete dimension slices within the selected parameter rectangle are counted as n-c per factor.
 for n in [c+1..c+1+Minimum(HMAX,2*KMAX+1)] do counts:=Length(Filtered(seen,a->a[1]=n)); JN_Check(counts=Length(kinds)*(n-c),"sample enumeration"); Print("COUNT|",c,"|",n,"|",Length(kinds),"|",counts,"\n"); od;
 elif TASK="witness" then for f in [1,2] do for h in [0..HMAX] do for t in T_VALUES do JN_Witness(CLASS_C,f,h,t); od; od; od;
 elif TASK="census" then JN_Census(CLASS_C,DIM_N); elif TASK="higher" then JN_HigherCensus(CLASS_C,DIM_N); else Error("Unknown task"); fi;
 Print("COMPLETE\n");
end;
JN_Run(); QUIT_GAP(0);

\end{lstlisting}

\subsection{Other computational settings}\label{subsec:gap-parameters}
The following settings select the other computations using the program above.

\Needspace{8\baselineskip}
\noindent\textbf{Constructed models.}

\begin{lstlisting}
PCHAR:=2;;
F:=GF(2);;
TASK:="models";; CLASS_C:=3;; DIM_N:=0;;
KMAX:=3;; HMAX:=3;; NONSTANDARD:=true;; T_VALUES:=[1];; MAX_COVER_DIM:=120;;
HIGHER_METHOD:="sparse";; ISO_METHOD:="name";;
\end{lstlisting}

\Needspace{8\baselineskip}
\noindent\textbf{Quotient witnesses.}

\begin{lstlisting}
PCHAR:=2;;
F:=GF(2);;
TASK:="witness";; CLASS_C:=3;; DIM_N:=0;;
KMAX:=1;; HMAX:=3;; NONSTANDARD:=false;; T_VALUES:=[1, 2, 3, 5];; MAX_COVER_DIM:=120;;
HIGHER_METHOD:="sparse";; ISO_METHOD:="name";;
\end{lstlisting}

\Needspace{8\baselineskip}
\noindent\textbf{Successive covers using Sophus.}

\begin{lstlisting}
PCHAR:=2;;
F:=GF(2);;
TASK:="higher";; CLASS_C:=3;; DIM_N:=8;;
KMAX:=1;; HMAX:=0;; NONSTANDARD:=false;; T_VALUES:=[1, 2];; MAX_COVER_DIM:=120;;
HIGHER_METHOD:="sophus";; ISO_METHOD:="name";;
\end{lstlisting}

\Needspace{8\baselineskip}
\noindent\textbf{Sparse computation.}

\begin{lstlisting}
PCHAR:=2;;
F:=GF(2);;
TASK:="higher";; CLASS_C:=3;; DIM_N:=8;;
KMAX:=1;; HMAX:=0;; NONSTANDARD:=false;; T_VALUES:=[1, 2];; MAX_COVER_DIM:=120;;
HIGHER_METHOD:="sparse";; ISO_METHOD:="name";;
\end{lstlisting}

\section*{Author contributions}
All authors contributed to the theoretical results and manuscript preparation. Farangis Johari performed the GAP computations.\par\smallskip

\section*{Funding}
This research did not receive any specific grant from funding agencies in the public, commercial, or not-for-profit sectors.\par\smallskip

\section*{Declaration of competing interests}
The authors declare no competing interests.\par\smallskip

\section*{Data availability}
All computational data supporting the results in Section~\ref{sec:computations} are publicly available in the GitHub repository given below.\par\smallskip

\section*{Code availability}
The GAP programs are provided in Appendix~\ref{app:gap}. The complete code and computational data are available at \url{https://github.com/Fara-2023/Nilpotent-Lie-Algebras-of-Class-c}.\par\enlargethispage{3\baselineskip}
\end{document}